\documentclass[11pt,reqno]{amsart}
\usepackage[letterpaper,margin=1in,footskip=0.25in]{geometry}
\usepackage{tikz-cd}
\usepackage[all]{xy}
\usepackage{mathrsfs}
\PassOptionsToPackage{pdfusetitle,colorlinks,pagebackref,bookmarksdepth=3,linktoc=all}{hyperref}
\usepackage{bookmark}
\hypersetup{citecolor=[HTML]{2E7E2A},linkcolor=[HTML]{800006},urlcolor=[HTML]{8A0087}}
\usepackage[hyphenbreaks]{breakurl}

\usepackage{tabularx}
\usepackage{amssymb}
\usetikzlibrary{decorations.markings,calc}

\newtheorem{theorem}{Theorem}[section]
\newtheorem{lemma}[theorem]{Lemma}
\newtheorem{proposition}[theorem]{Proposition}

\newtheorem{assumption}[theorem]{Assumption}

\theoremstyle{definition}

\theoremstyle{remark}
\newtheorem{remark}[theorem]{Remark}

\DeclareMathOperator{\tr}{tr}

\def\BC{\mathbb C}
\def\BN{\mathbb N}
\def\BZ{\mathbb Z}

\def\CA{\mathcal A}
\def\CM{\mathcal M}

\def\la{\langle}
\def\ra{\rangle}

\def\al{\alpha}

\def\bT{\mathbb T}

\def\ot{\otimes}
\def\cF{\mathcal F}
\def\bk{\mathbf k}
\def\bn{\mathbf n}

\def\embed{\hookrightarrow}
\def\id{\mathrm{id}}
\def\cB{\mathcal B}

\def\be{\begin{equation}}

\def\ee{\end{equation}}

\newcommand{\blem}{\begin{lemma}}
\newcommand{\elem}{\end{lemma}}
\newcommand{\brem}{\begin{remark}}
\newcommand{\erem}{\end{remark}}

\newcommand{\graybackground}{
    \fill[gray!25] (-0.6,-0.6) rectangle (0.6,0.6);
}

\tikzset{
    skeinline/.style={ultra thick, black, line cap=round, smooth}
}

\def\crossingdiagram{%
\begin{tikzpicture}[baseline={(0,-0.1)}] 
    \graybackground
    
    \clip (-0.6,-0.6) rectangle (0.6,0.6);
    
    \draw[skeinline] (-0.5,0.5) -- (-0.1,0.1);
    
    \draw[skeinline] (-0.5,-0.5) -- (0.5,0.5);
    
    \draw[skeinline] (0.1, -0.1) -- (0.5,-0.5);
\end{tikzpicture}
}

\def\vertsmoothingdiagram{%
\begin{tikzpicture}[baseline={(0,-0.1)}]
    \graybackground
    
    \clip (-0.6,-0.6) rectangle (0.6,0.6);
    
    \draw[skeinline] (-0.5,0.5) to[out=-60,in=60] (-0.5,-0.5);
    
    \draw[skeinline] (0.5,0.5) to[out=-120,in=120] (0.5,-0.5);
\end{tikzpicture}
}

\def\horizsmoothingdiagram{%
\begin{tikzpicture}[baseline={(0,-0.1)}]
    \graybackground
    
    \clip (-0.6,-0.6) rectangle (0.6,0.6);
    
    \draw[skeinline] (-0.5,0.5) to[out=-30,in=210] (0.5,0.5);
    
    \draw[skeinline] (-0.5,-0.5) to[out=30,in=150] (0.5,-0.5);
\end{tikzpicture}
}

\def\unknotdiagram{%
\begin{tikzpicture}[baseline={(0,-0.1)}]
    \graybackground
    \draw[skeinline] (0,0) circle (0.33);
\end{tikzpicture}
}

\def\emptydiagram{%
\begin{tikzpicture}[baseline={(0,-0.1)}]
    \graybackground
\end{tikzpicture}
}

\def\boundarycapPP{%
\begin{tikzpicture}[baseline={(0,-0.1)}]
    \graybackground
    \draw[->] (0,-0.6) -- (0,0.6);
    \draw[skeinline] (0,0.3) to[out=180,in=180,distance=0.5cm] (0,-0.3);
    \node[right, scale=0.8] at (0, 0.3) {};
    \node[right, scale=0.8] at (0,-0.3) {};
\end{tikzpicture}
}

\title{Presentation of Skein Algebras}
\author{Luis Kim}
\address{School of Mathematics, Georgia Institute of Technology, Atlanta, GA 30332, USA}
\email{\href{mailto:lkim308@gatech.edu}{lkim308@gatech.edu}}

\author{Thang Le}
\address{School of Mathematics, Georgia Institute of Technology, Atlanta, GA 30332, USA}
\email{\href{mailto:letu@math.gatech.edu}{letu@math.gatech.edu}}

\author{Xiaoming Yu}
\address{School of Mathematics, Georgia Institute of Technology, Atlanta, GA 30332, USA}
\email{\href{mailto:xyu432@gatech.edu}{xyu432@gatech.edu}}

\hypersetup{pdfauthor={Luis Kim, Thang Le, and Xiaoming Yu}}

\begin{document}

	\begin{abstract}
		We give an algorithm which calculates a finite presentation of the Kauffman bracket skein algebra of any oriented surface of finite type, and of several of its versions: the Muller skein algebra, the Muller-Roger-Yang skein algebra, and the $SL_3$-skein algebra. For a triangulated surface, the generators correspond to the elements of the Hilbert basis of the monoid of the edge coordinates of simple diagrams, and the relations are deformations of the relations of a monomial subalgebra of a quantum torus. As illustrations we give explicit presentations in several cases, some of which were not known before.

	\end{abstract}

	\maketitle

\def\XL{{\bT(Q;\Lambda)}}
\def\bbe{{\mathbf e}}
\def\bu{{\mathbf u}}
\def\bv{{\mathbf v}}
\def\bx{{\mathbf x}}
\def\ba{{\mathbf a}}
\def\by{{\mathbf y}}
\def\bz{{\mathbf z}}

\section{Introduction}

\subsection{Presentations of skein algebras} The Kauffman bracket skein algebra $\mathscr{S}(\Sigma)$ of an oriented surface $\Sigma$, introduced by Przytycki \cite{Przy91} and Turaev \cite{Tur88}, is a quantization of the $SL_2(\BC)$-character variety of $\Sigma$, see \cite{PS00}, and it plays an important role in low-dimensional topology and quantum algebra. The problem of finding a presentation of $\mathscr{S}(\Sigma)$ by generators and relations is Problem 1.92(J) of \cite{Kir97}. Explicit presentations are known only for a few surfaces: for the sphere with at most four punctures and the torus with at most two punctures \cite{BP00}, for the sphere with five punctures \cite{CL26,Chen25}, for planar surfaces when $q+q^{-1}$ is invertible in the ground ring \cite{Chen24}, and for the surfaces of genus $2$ with at most one puncture \cite{Chen26}. The methods used there depend on the surface.

In this paper we give an algorithm which calculates a finite presentation of each of the following versions of the skein algebra:
\begin{itemize}
\item the Kauffman bracket skein algebra (Sections \ref{sec-KB} and \ref{sec-closed}),
\item the Muller-Roger-Yang (MRY) skein algebra, including the special cases of the Muller skein algebra and the Roger-Yang skein algebra,
(Sections \ref{sec-Muller} and \ref{sec-MRY}, and Subsection \ref{ss-RY}),
\item the $SL_3$-skein algebra of a surface without boundary
(Section \ref{sec-SL3}).
\end{itemize}
In the first two cases the surface is an arbitrary surface of finite type for which the corresponding skein algebra is defined, and in the last case it is an arbitrary surface of finite type without boundary. The ground ring $R$ is the universal one, namely
$R=\BZ[q^{\pm 1}]$ for the Kauffman bracket skein algebra,
$R=\BZ[q^{\pm 1/2}]$ for the MRY skein algebra, and
$R=\BZ[q^{\pm 1/3}]$ for the $SL_3$-skein algebra. By universality, the same presentation is valid over any other ground ring.

The method is the same for all surfaces, and the only choice involved is that of an ideal triangulation. For a surface which has no ideal triangulation, we first remove a point to get a surface with an ideal triangulation, and then describe the additional relations which come from filling in the point.

For the Kauffman bracket skein algebra and the Muller skein algebra the algorithm is implemented in a computer program, written in Python, which calculates the products of basis elements and the relations of the presentation, see Subsection \ref{ss-conv}. The relations of the $SL_3$-skein algebra of the sphere with three punctures were also calculated by a computer, see Subsection \ref{ss-SL3S03}. The algorithm is fast: on a personal computer, for each of the surfaces $S_{0,n}$ with $n \le 6$, $S_{1,n}$ with $n \le 4$, and $S_{2,1}$, the calculation of the generators and all the relations of the Kauffman bracket skein algebra takes less than 15 seconds. For $S_{3,1}$ it takes less than 7 minutes, and gives a presentation with 87 generators and 6205 relations.

The method also works for the stated skein algebra of \cite{Le18}. However, for a connected surface the stated skein algebra is different from the ordinary Kauffman bracket skein algebra only when the surface has non-empty boundary, and in this case a simpler presentation of the stated skein algebra is given in \cite{Kor23}. For this reason we do not consider the stated skein algebra here.

\subsection{The main results} 
First let us describe the result for the Kauffman bracket skein algebra $\mathscr{S}(\Sigma)$ of a triangulable punctured surface $\Sigma$.

Fix an ideal triangulation $\Delta$ of $\Sigma$ with edges $c_1, \dots, c_r$. The isotopy classes of simple diagrams on $\Sigma$ form a free $R$-basis of $\mathscr{S}(\Sigma)$. A simple diagram $\al$ is determined by its edge coordinates $\varkappa(\al)\in \BN^r$, which are the geometric intersection numbers of $\al$ with the edges. The set $\Lambda \subset \BN^r$ of the edge coordinates of all simple diagrams is a finitely generated submonoid, described by the triangle inequalities and parity conditions. Let $\bbe_1, \dots, \bbe_s$ be the Hilbert basis of $\Lambda$, i.e. its unique minimal generating set, and let $\al_i$ be the simple diagram with $\varkappa(\al_i) = \bbe_i$. The degree $d_i$ of $\al_i$ is the sum of the coordinates of $\bbe_i$. The degree of a non-commutative polynomial in $\al_1, \dots, \al_s$ is defined so that the degree of $\al_i$ is $d_i$.

The relations among $\bbe_1, \dots, \bbe_s$ are described by kernel pairs, which are the pairs $(\bu, \bv)$ of elements of $\BN^s$ such that $\sum_i u_i \bbe_i = \sum_i v_i \bbe_i$. There is a finite set $\{(\bu_1, \bv_1), \dots, (\bu_t, \bv_t)\}$ of kernel pairs generating all of them, for example the one given by a Markov basis of the toric ideal of $\Lambda$. Let $P$ be the antisymmetric integer $s\times s$ matrix defined by $P_{ij} = \la \bbe_i, \bbe_j \ra_Q$, where $Q$ is the face matrix of $\Delta$ and $\la \cdot, \cdot \ra_Q$ is the bilinear form defined by $Q$, see Section \ref{sec-alg}. For $\mathbf m \in \BN^s$ let $[\al^{\mathbf m}] = q^{-\frac 12 \sum_{i<j} P_{ij} m_i m_j} \al_1^{m_1} \dots \al_s^{m_s}$.

\begin{theorem}[See Theorems \ref{t-pres} and \ref{t-C-skein}] \label{t-intro}
The $R$-algebra $\mathscr{S}(\Sigma)$ is generated by $\al_1, \dots, \al_s$ subject to the $\binom s2 + t$ relations
\begin{align}
\al_i \al_j - q^{P_{ij}} \al_j \al_i &= F_{ij}(\al_1, \dots, \al_s), \quad 1 \le i < j \le s, \label{e-intro1}\\
[\al^{\bu_k}] - [\al^{\bv_k}] &= G_k(\al_1, \dots, \al_s), \quad 1 \le k \le t, \label{e-intro2}
\end{align}
where $F_{ij}$ is a non-commutative polynomial of degree less than $d_i+d_j$, and $G_k$ is a non-commutative polynomial of degree less than the degree of $[\al^{\bu_k}]$. There is an algorithm which calculates the polynomials $F_{ij}$ and $G_k$.
\end{theorem}

We call \eqref{e-intro1} the {\em pair relation} of $(\al_i, \al_j)$, and \eqref{e-intro2} the {\em lattice relation} of the kernel pair $(\bu_k, \bv_k)$. If the diagrams $\al_i$ and $\al_j$ are disjoint, then the pair relation is simply $\al_i \al_j = \al_j \al_i$; such a pair relation is called {\em trivial}. Although half-integer powers of $q$ appear in the definition of $[\al^{\mathbf m}]$, the relations \eqref{e-intro1} and \eqref{e-intro2} are defined over $\BZ[q^{\pm 1}]$, and they give a presentation of the Kauffman bracket skein algebra over $\BZ[q^{\pm 1}]$, see Remark \ref{r-Zq}.

The same statement holds for the Muller skein algebra and the Muller-Roger-Yang skein algebra, where now $\al_i$ is a simple diagram multiplied by a power of $q^{1/2}$, see Theorems \ref{t-C-M} and \ref{t-C-R}. It also holds for the $SL_3$-skein algebra of a punctured surface, where $q^{1/2}$ is replaced by $\hat q = q^{1/18}$ and $\al_i$ is a web, see Theorem \ref{t-C-SL3}; the presentation is defined over $\BZ[q^{\pm 1/3}]$, see Remark \ref{r-Zq3}. For a closed surface $S_g$ of genus $g \ge 1$ we show that $\mathscr{S}(S_g)$ is the quotient of the skein algebra of the surface $S_{g,1}$ with one puncture by finitely many additional relations, which come from sliding a strand over the puncture; see Theorem \ref{t-closed}. A similar result holds for the $SL_3$-skein algebra of $S_g$, see Theorem \ref{t-SL3closed}.

The idea of the proof is the following. The number of intersection points with the edges of $\Delta$ defines a filtration of $\mathscr{S}(\Sigma)$. Using the quantum trace map of \cite{BW11,LY22} we show that the associated graded algebra is the monomial subalgebra of the quantum torus of $\Delta$ spanned by the monomials with exponents in $\Lambda$. A presentation of this monomial algebra is given by the Hilbert basis of $\Lambda$ and a generating set of kernel pairs: its relations are \eqref{e-intro1} and \eqref{e-intro2} with $F_{ij}=0$ and $G_k=0$. A general algebraic result, Theorem \ref{t-pres}, then lifts this presentation to a presentation of the filtered algebra. The Hilbert basis and the Markov basis can be calculated by programs such as Normaliz \cite{Normaliz} and 4ti2 \cite{4ti2}, and the polynomials $F_{ij}$ and $G_k$ are calculated from the products of basis elements.

The Kauffman bracket skein algebra is the Muller skein algebra of a surface without boundary, and the Muller skein algebra is the Muller-Roger-Yang skein algebra of a surface without circle boundary components. Thus, logically, it would be enough to treat the Muller-Roger-Yang skein algebra. However, the Kauffman bracket skein algebra is the best known of the three, and its treatment is the simplest: there is no height order, the basis does not have to be normalized, and the quantum trace is that of Bonahon and Wong \cite{BW11}. For this reason we present it first and in full, in Section \ref{sec-KB}, and then explain in Sections \ref{sec-Muller} and \ref{sec-MRY} what has to be changed in the two more general cases.

\subsection{Examples} In Section \ref{sec-ex} we illustrate the method. For each of the surfaces $S_{g,n}$ of genus $g$ with $n$ punctures, where
\[ (g,n) = (1,1), \ (1,3), \ (2,1), \ (2,0),\]
we give a finite presentation of the Kauffman bracket skein algebra, using our algorithm and a computer program. The presentation depends on the choice of the triangulation; we choose a triangulation with the smallest number of generators. The symmetries of the triangulation reduce the number of relations which have to be calculated. For the closed surface $S_2 = S_{2,0}$ the relations coming from filling in the puncture of $S_{2,1}$ are described, but are not written explicitly (Subsection \ref{ss-S2}). We also give presentations of the Muller skein algebra of the torus with one boundary component and one puncture on the boundary (Subsection \ref{ss-S111}), and of the $SL_3$-skein algebra of the sphere with three punctures (Subsection \ref{ss-SL3S03}). For $S_{0,4}$, $S_{0,5}$, $S_{0,6}$, $S_{1,2}$, and $S_{1,4}$ we only give the numbers of generators and relations of the presentation and compare them with the known presentations (Subsection \ref{ss-other}); the relations were calculated by the computer program, in less than one minute for each surface, but are not listed here.

For $S_{1,1}$ and $S_{0,4}$ we recover the presentations of Bullock and Przytycki \cite{BP00}, and for $S_{1,2}$ our presentation has the same generators and the same number of relations as the presentation of \cite{BP00}. Presentations of the skein algebras of $S_{0,5}$, of $S_{2,1}$, and of the closed surface $S_2$ of genus $2$ were also known: for $S_{0,5}$ over a field \cite{CL26} and over $R$ \cite{Chen25}, and for $S_{2,1}$ and $S_2$ over $R$ \cite{Chen26}. Here we obtain presentations of these algebras, over the same ring $R$, from a general method which applies to all surfaces. In each of the three cases our presentation has $15$ generators, the same number as the known ones. For $S_{0,5}$ the numbers of relations are also the same. For $S_{2,1}$ our presentation has $129$ relations, which are obtained from $28$ relations by the symmetries of the triangulation, while by our count the presentation of \cite{Chen26} has $132$ relations, which are obtained from $42$ relations by the symmetries used there. For $S_2$, with an optimal choice of the triangulations, our presentation has $145$ relations, and the one of \cite{Chen26} has $148$.

To our knowledge the presentations of the skein algebra of $S_{1,3}$, of the Muller skein algebra of the torus with one boundary component and one puncture on the boundary, and of the $SL_3$-skein algebra of the sphere with three punctures are new.

\subsection{Organization of the paper} In Section \ref{sec-alg} we recall quantum tori and their monomial subalgebras, and prove the presentation theorem for filtered algebras. In Sections \ref{sec-KB}, \ref{sec-Muller}, and \ref{sec-MRY} we show that this theorem applies to the Kauffman bracket skein algebra, the Muller skein algebra, and the Muller-Roger-Yang skein algebra, respectively, each case generalizing the previous one. In Section \ref{sec-closed} we treat closed surfaces, and in Section \ref{sec-SL3} the $SL_3$-skein algebra. Section \ref{sec-ex} contains all the examples and the description of the computer program.

\subsection{Acknowledgement} The authors would like to thank G. Belletti and A. Sikora for helpful discussions. T.~L. is supported in part by NSF grant DMS-2506398.

The authors used the AI system Claude (Anthropic) to write and run the computer programs which calculate and check the relations of Section \ref{sec-ex}, to check the proofs and the comparison with the literature, and to polish the exposition. The authors take full responsibility for the content of the paper.

\section{Algebra results} \label{sec-alg}

We show how to get a presentation of an algebra which has a good filtration whose associated graded algebra is a monomial subalgebra of a quantum torus. This result will be applied to various versions of skein algebras.

\subsection{Notations and conventions}

In this paper, we use the following notations and conventions. 

Let $\BZ$ be the ring of integers and
$\BN$ be
the monoid of non-negative integers. Note that $0\in \BN$. The ground ring $R$ is $\BZ[q^{\pm 1/d}]$, where the positive integer $d$ depends on the section. In this section $R= \BZ[q^{\pm 1/2}]$.

 For a list $\ba =(a_1, \dots, a_k)$ of elements of a ring, and a vector $\bn= (n_1, \dots, n_k)\in \BN^k$ we define
\be 
\ba^\bn := a_1 ^{n_1} \dots a_k ^{n_k}.
\ee
If the $a_i$'s have inverses, then 
we allow $\bn\in \BZ^k$.

\def\ot{{\otimes}}
\def\CM{{\mathcal M}}
\def\CA{{\mathcal A}}

\def\Gr{{\mathsf{Gr}}}

\def\dd{{\mathsf d}}
\def\bm{{\mathbf m}}

\subsection{Filtered algebras} We recall the notion of filtered algebra. See for example \cite{MR01}.

A {\em $\BZ$-filtered $R$-algebra} is an $R$-algebra $A$
 equipped with  $R$-submodules $\{ F_k(A) \}_{k\in \BZ}$ satisfying
\be 
A = \bigcup_{k\in \BZ} F_k(A), \ \bigcap_{k\in \BZ} F_k(A) = \{0\}, \ 1 \in F_0(A), \ F_k(A) \subset F_{k+1}(A), \ F_l(A) F_k(A) \subset F_{k+l}(A).
\label{e.deffil}
\ee
If $F_k(A)=\{0\}$ for all $k<0$, then the filtration is called an {\em $\BN$-filtration} and $A$ is called an {\em $\BN$-filtered $R$-algebra}; in this case we only specify $F_k(A)$ for $k \ge 0$. A homomorphism $f: A \to A'$ of $\BZ$-filtered $R$-algebras is {\em compatible with the filtrations} if $f(F_k(A)) \subset F_k(A')$ for all $k\in \BZ$.

By definition, the associated graded algebra is
\be 
\Gr(A) = \bigoplus _{k\in \BZ} \Gr_k(A), \ \text{where} \ \Gr_k(A):= F_k(A)/F_{k-1}(A).
\ee
For an $\BN$-filtration the sum is over $k \ge 0$, with $F_{-1} (A)= \{0\}$.

By \eqref{e.deffil}, for $0\neq a \in A$ the integer $\dd(a):=\min\{k \in \BZ \mid  a\in F_k(A)\}$ exists. 
When $\dd(a)=k$ the \textit{leading term} of $a$, denoted by $\bar a$,  is defined to be the image of $a$ under the natural projection $F_k(A) \to \Gr_k(A) =F_k(A)/F_{k-1}(A)$. We use the convention $\dd(0) =-\infty$, and $\bar 0= 0$.

The product of $\Gr(A)$ is defined as follows. If one of $a,b$ is 0, then $\bar a \bar b=0$. Otherwise,  if $\dd(a)= k, \dd(b)= l$, then 
let $ \bar a \, \bar b 
$ be the image of $ab$ in $ F_{k+l}(A)/F_{k+l-1}(A)$. Then extend the product by linearity to $\Gr(A)$.

If $f: A \to A'$ is a homomorphism of $\BZ$-filtered $R$-algebras compatible with the filtrations, then the associated graded homomorphism $\Gr(f): \Gr(A) \to \Gr(A')$ is the algebra homomorphism given by $ a + F_{k-1}(A) \mapsto f(a) + F_{k-1}(A')$ for $a\in F_k(A)$. In other words, for $0 \neq a \in A$ we have $\Gr(f)(\bar a) = \overline{f(a)}$ if $\dd(f(a)) = \dd(a)$, and $\Gr(f)(\bar a) = 0$ otherwise.

\subsection{Quantum tori and monomial subalgebras} We recall the notion of quantum tori.

Let $Q$ be an antisymmetric integer $r\times r$ matrix. The {\em quantum torus associated with $Q$} is the $R$-algebra
\be 
\bT(Q) = R \la x_1^{\pm 1}, \dots, x_r^{\pm 1}\ra / ( x_i x_j = q^{ Q_{ij}} x_j x_i).
\ee

It is known that $\bT(Q)$ is a Noetherian domain, see \cite[Section 1.8]{MR01}.

Let $\bx=(x_1, \dots, x_r)$.
For $\bn = (n_1, \dots, n_r)\in \BZ^r$ define the Weyl normalized power 
\be 
[\bx^\bn] :=  q^{- \frac12 \sum_{i <j} Q_{ij} n_i n_j } \bx ^\bn =q^{-  \frac12 \sum_{i <j} Q_{ij} n_i n_j } x_1^{n_1} \dots x_r^{n_r}.
\ee

Then $\{ [\bx^ \bn] \mid \bn \in \BZ^r\}$ is a free $R$-basis of $\bT(Q)$. We have
\be 
[\bx^\bn][ \bx^ \bm] = q^{ \frac12 \la \bn, \bm\ra_Q  } [\bx^{\bn + \bm }], \quad \text{where} \ \la \bn, \bm\ra_Q  := \sum_{i,j} Q_{ij} n_i m_j.
\label{eq-prod}
\ee

The algebra $\bT(Q)$ is $\BZ$-graded by the total degree, defined by
\be 
\deg(\bx^\bn) = L_1(\bn):=n_1 + \dots + n_r.
\ee

The grading induces a  $\BZ$-filtration  $(F_k(\bT(Q)) )_{k\in \BZ}$, defined by
$$F_k(\bT(Q)):= R\text{-span} \{   \bx^\bn \mid \deg(\bx^\bn) \le k \}.$$
Since the filtration comes from a $\BZ$-grading, the associated graded algebra is canonically isomorphic to $\bT(Q)$, and will be identified with $\bT(Q)$.

\def\tbn{{\tilde \bn}}
\def\bb{{\mathbf b}}

For a submonoid $\Lambda\subset \BZ^r$, let $\bT(Q;\Lambda)$ be the $R$-span of $\{ [\bx^ \bn] \mid \bn \in \Lambda\}$. Equation \eqref{eq-prod} shows that $\bT(Q;\Lambda)$ is an $R$-subalgebra of $\bT(Q)$, called a {\em monomial subalgebra}. Clearly $\{ [\bx^ \bn] \mid \bn \in \Lambda\}$ is a free $R$-basis of $\XL$.

The monomial subalgebra $\bT_+(Q):= \bT(Q; \BN^r)$ is called the quantum space associated with $Q$.

\subsection{Presentation of monomial subalgebras} \label{ss-mono}
We now give a presentation of $\XL$ for the case when $\Lambda$ is  {\em rational} and {\em pointed}. Here $\Lambda$ is {\em rational} if it is the intersection of a subgroup of $\BZ^r$ and a finite number of half-spaces, each defined by an inequality $L \ge 0$, where $L: \BZ^r \to \BZ$ is $\BZ$-linear. The monoid $\Lambda$ is pointed if $\Lambda \cap (-\Lambda) = \{ 0\}$.

Since $\Lambda$ is a pointed rational monoid, it has a unique  Hilbert basis $H=\{\bbe _1, \dots, \bbe_s\}$, see \cite[Chapter 2]{BG09}.
 This means every $\bm\in \Lambda$ is an $\BN$-linear combination of $H$, and each $\bbe_i$ is not a sum of two non-zero elements of $\Lambda$. 
Define
\be z_i = [\bx^{\bbe_i}] \in \XL, \ i= 1, \dots, s.
\ee

Equation \eqref{eq-prod} shows that $z_1,\dots, z_s$ generate $\XL$.
\def\onto{\twoheadrightarrow}
Consider the list $\bz=(z_1,\dots, z_s)$. By \eqref{eq-prod}, we have $q$-commutation relations 
\be 
z_i z_j = q^{ P_{ij}  } z_j z_i, \quad \text{where} \ P_{ij}:= \la \bbe_i, \bbe_j   \ra_Q.
\label{e.commu}
\ee

\def\YP{{ \bT_+(P)  }}
Consider  the quantum space
\be
\bT_+(P): = R \la y_1, \dots, y_s\ra/ ( y_i y_j = q^{ P_{ij}} y_j y_i). 
\ee
There is a surjective algebra homomorphism $\Gamma: \bT_+(P) \onto \XL$ given by $\Gamma(y_i)= z_i$.

For $\bm \in \BN^s$ consider the  Weyl normalized monomial
$$[\by^\bm]:= q^{- \frac12 \sum _{1 \le i < j \le s   } P_{ij} m_i m_j} y_1^{m_1} \dots y_s^{m_s}.$$
We use the same notation for the corresponding element of the free algebra $R\la y_1, \dots, y_s\ra$.

The algebra $\YP$ is $\BZ$-graded, where the grading is given by
\be 
\deg(y_i) = d_i:=\deg (z_i) =L_1( \bbe_i).
\ee
The map $\Gamma: \YP \to \XL$ preserves the grading. Let
\be
[\bz^\bm]:= \Gamma ([\by^\bm]) =q^{- \frac12 \sum _{1 \le i < j \le s   } P_{ij} m_i m_j} z_1^{m_1} \dots z_s^{m_s}.
\ee
Consider the $\BN$-linear map
 \be 
 \gamma: \BN^s \onto \Lambda, \ \gamma(\bm) = \sum _i m_i \bbe_i.
 \ee
 A pair $(\bm,\bn)\in  \BN^s \times \BN^s$ is called a {\em kernel pair} of $\gamma$ if $\gamma(\bm)= \gamma(\bn)$. The set of kernel pairs is the intersection of the subgroup $\{ (\bm, \bn) \in \BZ^s \times \BZ^s \mid \sum_i (m_i -n_i) \bbe_i =0\}$ of $\BZ^{2s}$ and the half-spaces $m_i \ge 0$, $n_i \ge 0$. Hence the
 set of kernel pairs is a rational and pointed submonoid of $\BZ^{2s}$, and consequently has a Hilbert basis.

 The relation between  $\Gamma$ and $\gamma$ is given by the following.
 
\blem \label{r-Gamma}
(a)  For $\bm \in \BN^s$ we have
\be [\bz^\bm] =\Gamma ([\by^\bm])= [\bx^{\gamma (\bm)  }].
\label{e.Gg}
\ee

(b) $ \Gamma ([\by^\bm])= \Gamma ([\by^{\bm'}])$ if and only if $(\bm, \bm')$ is a kernel pair.
\elem 
\begin{proof}
  (a)   The first identity is the definition of $[\bz^\bm]$. From \eqref{eq-prod} and $\la \bn, \bn \ra_Q=0$ we have $[\bx^{\bn}]^m = [\bx^{m \bn}]$ for $m\in \BN$. In particular $z_i^{m_i} = [\bx^{m_i \bbe_i}]$. Using \eqref{eq-prod} repeatedly, we get
    \[
    z_1^{m_1} \dots z_s^{m_s} = q^{\frac12 \sum_{i<j} \la m_i \bbe_i, m_j \bbe_j \ra_Q} [\bx^{\gamma(\bm)}] = q^{\frac12 \sum_{i<j} P_{ij} m_i m_j} [\bx^{\gamma(\bm)}].
    \]
    Multiplying both sides by $q^{-\frac12 \sum_{i<j} P_{ij} m_i m_j}$, we get \eqref{e.Gg}.
    
    (b) follows right away from (a).
\end{proof}

A set $\mathcal{K}$ of kernel pairs is {\em generating} if for any kernel pair $(\bk, \bk')$ there is a sequence $\bk=\bk_0, \bk_1, \dots, \bk_l= \bk'$ of elements of $\BN^s$ such that for each $j=1, \dots, l$ there are $(\bu, \bv) \in \mathcal{K}$ and $\mathbf{w}\in \BN^s$ for which
\be 
\{ \bk_{j-1}, \bk_j\} = \{ \bu + \mathbf{w}, \bv + \mathbf{w} \}.
\label{e.move}
\ee
In other words, $\mathcal{K}$ is generating if the congruence on the monoid $\BN^s$ defined by $\gamma$, in which $\bk$ and $\bk'$ are equivalent if and only if $\gamma(\bk) = \gamma(\bk')$, is generated by $\mathcal{K}$.

For example, the Hilbert basis of the monoid of kernel pairs is a generating set of kernel pairs. Usually there are generating sets which are much smaller than the Hilbert basis.

Note that a set $\mathcal{K}$ of kernel pairs is generating if and only if the binomials $y_1^{u_1} \dots y_s^{u_s} - y_1^{v_1} \dots y_s^{v_s}$, with $(\bu, \bv) \in \mathcal{K}$, generate the kernel of the ring homomorphism from the polynomial ring $\BZ[y_1, \dots, y_s]$ to the monoid ring $\BZ[\Lambda]$ sending $y_i$ to $\bbe_i$. This kernel is known as the toric ideal of $\Lambda$, and a finite set of binomial generators of it can be calculated by computer algebra systems.

Fix a finite generating set $\{(\bu_1, \bv_1), \dots, (\bu_t, \bv_t)\}$ of kernel pairs.
From Lemma \ref{r-Gamma} we have
\be 
[\bz^{\bu_k  }] = [\bz^{\bv_k}], \quad k=1, \dots, t.
\label{e.latt}
\ee

\begin{proposition} \label{p-mono} (a) For each $\bn\in \Lambda$ fix $\tbn\in \BN^s$ such that $\gamma(\tbn ) = \bn$. Then the set $\{ [\bz^ \tbn] \mid \bn \in \Lambda\}$ is a free $R$-basis of $\XL$.

(b) The monomial algebra $\XL$ has presentation
\be 
\XL = R  \la y_1, \dots, y_s \ra / J,
\ee
where $J$ is the two-sided ideal generated by $y_iy_j-q^{P_{ij}}y_jy_i$ for $1 \le i < j \le s$, and $[\by^{\bu_k}]-[\by^{\bv_k}]$ for $1 \le k \le t$. Here $\{(\bu_1, \bv_1), \dots, (\bu_t, \bv_t)\}$ is an arbitrary finite generating set of kernel pairs. 
\end{proposition}
\begin{proof}
    (a). By
    \eqref{e.Gg}
    we have 
    $[\bz^ \tbn] = [\bx^\bn]$. It remains to note that  $\{ [\bx^ \bn] \mid \bn \in \Lambda\}$ is a free $R$-basis of $\XL$.
    
    (b). Denote $H=R  \la y_1, \dots, y_s \ra / J$. There is an algebra homomorphism $g:H\to \XL$ given by $y_i\mapsto z_i$ because relations \eqref{e.commu} and \eqref{e.latt} are satisfied in $\XL$. 

    For each $\bn\in \Lambda$ fix $\tbn\in \BN^s$ such that $\gamma(\tbn ) = \bn$. Define $U:=\{[\by^\tbn], \bn\in \Lambda\}$. 

    First we show that $U$ is a spanning set for $H$. Because of relation \eqref{e.commu}, every monomial in $y_1, \dots, y_s$ is equal in $H$ to a power of $q^{1/2}$ times $[\by^{\bk}]$ for some $\bk\in \mathbb{N}^s$. Hence it suffices to show that $[\by^{\bk}] = [\by^\tbn]$ in $H$, where $\bn=\gamma(\bk) \in \Lambda$. Note that $(\bk, \tbn)$ is a kernel pair of $\gamma$. As the set $\{(\bu_1, \bv_1), \dots, (\bu_t, \bv_t)\}$ is generating, it is enough to show that for all $k=1, \dots, t$ and all $\mathbf{w} \in \BN^s$ we have
    \be 
    [\by^{\bu_k + \mathbf{w}}] = [\by^{\bv_k + \mathbf{w}}] \quad \text{in} \ H.
    \label{e.uvw}
    \ee
    
    The matrix $P$ is antisymmetric, and relation \eqref{e.commu} holds in $H$. Hence, as in \eqref{eq-prod}, for $\mathbf{a}, \mathbf{b}\in \BN^s$ we have, in $H$,
    \[
    [\by^{\mathbf a}] [\by^{\mathbf b}] = q^{\frac12 \la \mathbf a, \mathbf b \ra_P} [\by^{\mathbf a + \mathbf b}], \quad \text{where} \ \la \mathbf a, \mathbf b \ra_P:= \sum_{i,j} P_{ij} a_i b_j = \la \gamma(\mathbf a), \gamma(\mathbf b) \ra_Q.
    \]
    It follows that
    \[
    [\by^{\bu_k + \mathbf{w}}]=q^{-\frac 12 \la \bu_k, \mathbf{w} \ra_P }\, [\by^{\bu_k}]\,  [\by^{\mathbf{w}}], \quad [\by^{\bv_k + \mathbf{w}}]=q^{-\frac 12 \la \bv_k, \mathbf{w} \ra_P }\, [\by^{\bv_k}]\,  [\by^{\mathbf{w}}].
    \]
    Since $\gamma(\bu_k) = \gamma(\bv_k)$, we have $\la \bu_k, \mathbf{w} \ra_P = \la \gamma(\bu_k), \gamma(\mathbf{w}) \ra_Q = \la \bv_k, \mathbf{w} \ra_P$. As $[\by^{\bu_k}] = [\by^{\bv_k}]$ in $H$, we get \eqref{e.uvw}.
    This shows $U$ is a spanning set of $H$. 

    Note that $g$ maps $U$ bijectively to the set $\{[\bz^\tbn], \bn\in \Lambda\}$, which is a free $R $-basis of $\XL$. Since $g$ maps a spanning set bijectively to a free basis, $g$ is an isomorphism.
\end{proof}

\def\bbf{{\bar f}}
\subsection{Presentation} \label{ss-pres}
Let $A$ be an $\BN$-filtered $R$-algebra, with filtration $( F_k(A) )_{k=0}^\infty$. Let $Q$ be an antisymmetric integer $r\times r$ matrix and $\Lambda\subset \BN^r$ be a rational submonoid. Since $\Lambda \subset \BN^r$, the monoid $\Lambda$ is pointed, and $L_1(\bn) >0$ for all $0 \neq \bn \in \Lambda$. We use the notations $\bbe_i, z_i, d_i, P_{ij}, \gamma$ of the previous subsection, and $\{(\bu_1, \bv_1), \dots, (\bu_t, \bv_t)\}$ is an arbitrary finite generating set of kernel pairs. In particular $d_i = L_1(\bbe_i) \ge 1$ for $i=1, \dots, s$.

In this subsection we make the following assumption.

\begin{assumption} \label{as-C}
There is an injective map $C : \Lambda \to A$ such that
\begin{enumerate}
\renewcommand{\labelenumi}{\textup{(A\arabic{enumi})}}
\renewcommand{\theenumi}{A\arabic{enumi}}
\item \label{as-C1} for all $k\in \BN$ the set
$\{ C(\bn) \mid  \bn \in \Lambda, L_1(\bn) \le k \} $ is a free $R$-basis of $F_k(A)$;
\item \label{as-C2} for all $\bn, \bm \in \Lambda$ we have
\be 
C(\bn) C(\bm) = q^{\frac12 \la \bn, \bm \ra_Q  } C(\bn + \bm) \mod F_{L_1(\bn+ \bm)-1}(A)   .
\label{e-C}
\ee
\end{enumerate}
\end{assumption}

In particular, $C(\Lambda)$ is a free $R$-basis of $A$. 

\begin{lemma} \label{l-C}
(a) We have $C(0)=1$ and $F_0(A)=R$.

(b) There is a unique $R$-linear map $\phi: \Gr(A) \to \XL$ such that for all $\bn \in \Lambda$
\be 
\phi\big( C(\bn) + F_{k-1}(A)\big) = [\bx^\bn], \quad \text{where} \ k= L_1(\bn).
\label{e-phi}
\ee
Moreover, $\phi$ is an isomorphism of graded $R$-algebras.

(c) For all $a,b\in A$ we have $\dd(ab) = \dd(a) + \dd(b)$ and $\overline{ab} = \bar a \, \bar b$.
\end{lemma}
\begin{proof}
(a). 
The only $\bn \in \Lambda$ with $L_1(\bn) \le 0$ is $\bn=0$. Hence by assumption (\ref{as-C1}), $F_0(A)$ is the free $R$-module with basis $\{C(0)\}$.
As $1\in F_0(A)$, we have $1= u\, C(0)$ for some $u\in R$. By \eqref{e-C} with $\bn=\bm=0$, and $F_{-1}(A)=\{0\}$, we have $C(0)^2 = C(0)$. Hence $C(0) = C(0) \cdot 1 = u\,  C(0)^2 = u\,  C(0) =1$, and $F_0(A)=R$.

(b). From assumption (\ref{as-C1}) it follows that for each $k\in \BN$ the classes $C(\bn) + F_{k-1}(A)$, where $\bn \in \Lambda$ and $L_1(\bn)=k$, form a free $R$-basis of $\Gr_k(A)$. On the other hand, the set $\{ [\bx^\bn] \mid \bn \in \Lambda, L_1(\bn)=k\}$ is a free $R$-basis of the degree $k$ part of $\XL$. Hence $\phi$ exists, is unique, and is an $R$-linear isomorphism preserving the gradings. Assume $\bn, \bm \in \Lambda$ with $L_1(\bn)=k$ and $L_1(\bm)=l$. By \eqref{e-C} and \eqref{eq-prod},
\begin{align*}
\phi\big( (C(\bn) + F_{k-1}(A)) (C(\bm) + F_{l-1}(A)) \big) &= \phi\big( q^{\frac12 \la \bn, \bm \ra_Q  } C(\bn + \bm) + F_{k+l-1}(A) \big)\\
&= q^{\frac12 \la \bn, \bm \ra_Q  } [\bx^{\bn + \bm}] = [\bx^\bn] [\bx^\bm].
\end{align*}
By (a) we have $\phi(1)=1$. Thus $\phi$ is an algebra homomorphism.

(c). The statement is trivial if one of $a,b$ is 0. Assume $a,b$ are non-zero, with $\dd(a)=k$ and $\dd(b)=l$. By (b), $\Gr(A)$ is isomorphic to $\XL$, which is a subalgebra of the domain $\bT(Q)$. Hence $\bar a \, \bar b \neq 0$. This means $ab \not \in F_{k+l-1}(A)$. Thus $\dd(ab) = k+l$ and $\overline{ab} = \bar a \, \bar b$.
\end{proof}

Let $a_i := C(\bbe_i)$ for $i=1, \dots, s$, and $\ba=(a_1, \dots, a_s)$. Then $\dd(a_i) = d_i$ and $\phi(\bar a_i) = z_i$.

The $a_i$'s might not be $q$-commuting, but we still use the normalization
\be 
[ \ba^\bm] := q^{-\frac12 \sum_{i < j} P_{ij} m_i m_j }  \ba^\bm
\label{e-norm}
\ee
for $\bm \in \BN^s$. By Lemma \ref{l-C} we have $\dd([\ba^\bm]) = \sum_i m_i d_i = L_1(\gamma(\bm))$ and
\be 
\phi(\overline{[\ba ^\bm]}) = [\bz^\bm] = [\bx^{\gamma(\bm)}].
\label{e-lead}
\ee
Since $\phi$ is injective, \eqref{e-lead} is equivalent to
\be 
[\ba ^\bm] = C(\gamma(\bm)) \mod F_{l-1}(A), \quad \text{where} \ l = L_1(\gamma(\bm)).
\label{e-lead2}
\ee

Let $\cB= R\la b_1, \dots, b_s\ra$ be the free $R$-algebra generated by $b_1, \dots, b_s$. Elements of $\cB$ are considered as polynomials in the non-commuting variables $b_1, \dots, b_s$. Define the degree of these polynomials so that $\deg(b_i) = d_i$. Then $\deg(b_i) = \dd(a_i) = \deg(z_i)$. For $\bm \in \BN^s$ let
\[ [\bb^\bm] := q^{-\frac12 \sum_{i < j} P_{ij} m_i m_j }  b_1^{m_1} \dots b_s^{m_s} \in \cB,\]
which has degree $\sum_i m_i d_i = L_1(\gamma(\bm))$.

\begin{lemma} \label{l-filt}
    If $a,b\in F_k(A) \setminus F_{k-1}(A)$ and $\phi(\bar a) = \phi(\bar b)$, then $a-b\in F_{k-1}(A)$.
\end{lemma} 
\begin{proof}
    Injectivity of $\phi$ gives $\overline{a}=\overline{b}$ in $\Gr_k(A)$, which means $a-b \in F_{k-1}(A)$. 
\end{proof}

\begin{lemma} \label{l-poly}
    For $a\in F_k(A)$ there exists a polynomial $F(b_1,\dots, b_s) \in \cB$ of degree $\le k$ such that
\be 
a= F(a_1, \dots, a_s).
\ee
\end{lemma}
\begin{proof}
    We use induction on $k$.
    Let $a\in F_k(A)$, where $k \ge 0$.
    By assumption (\ref{as-C1}),
    \[
    a = \sum_{\bn\in \Lambda, \ L_1(\bn)\le k} c_\bn\,  C(\bn),\quad c_\bn\in R.
    \]
 For each $\bn\in \Lambda$ fix $\tbn\in \BN^s$ such that $\gamma(\tbn ) = \bn$. Let 
    \[ a' = \sum_{\bn: L_1(\bn)=k} c_\bn [\ba^\tbn].\]
    By \eqref{e-lead2} we have $[\ba^\tbn] - C(\bn) \in F_{k-1}(A)$ if $L_1(\bn)=k$. Hence $a-a' \in F_{k-1}(A)$. If $k=0$ then $a-a'=0$, and we put $F'=0$. If $k \ge 1$ then by the induction hypothesis $a-a' = F'(a_1, \dots, a_s)$, where $F'\in \cB$ has degree $\le k-1$. Then $F= \sum_{\bn: L_1(\bn)=k} c_\bn [\bb^\tbn] + F'$ has degree $\le k$, and $a= F(a_1, \dots, a_s)$.
\end{proof}

\begin{lemma} \label{l-rel}
    (a)  For $ 1\le i < j \le s$ there is a polynomial $F_{ij}(b_1,\dots, b_s)\in \cB$ of degree $< d_i + d_j$  such that
\be 
a_i a_j - q^{P_{ij} } a_j a_i = F_{ij} (a_1, \dots, a_s).
\label{eRel1}
\ee

(b) For $ 1\le k \le t$ there exists a polynomial $G_k(b_1, \dots, b_s)\in \cB$ of degree $< \deg (\bz^{\bu_k})= L_1(\gamma (\bu_k))$ such that
\be [\ba^{\bu _k}] - [\ba^{\bv_k}] = G_k(a_1, \dots, a_s).
\label{eRel2}
\ee

\end{lemma}
\begin{proof}
    (a). By Lemma \ref{l-C}(c), both $a_ia_j$ and $q^{P_{ij}} a_j a_i$ are in $F_k(A) \setminus F_{k-1}(A)$, where $k=d_i+d_j$, and their leading terms are respectively $\overline{a_i}\, \overline{a_j}$ and $q^{P_{ij}}\overline{a_j}\, \overline{a_i}$. Note that 
    \[
    \phi(\overline{a_i}\, \overline{a_j})=z_iz_j=q^{P_{ij}}z_jz_i=\phi(q^{P_{ij}}\overline{a_j}\, \overline{a_i}).
    \]
    By Lemma \ref{l-filt} we have $a_i a_j - q^{P_{ij}} a_j a_i \in F_{k-1}(A)$. By Lemma \ref{l-poly} there is $F_{ij}$ of degree $\le k-1$ satisfying \eqref{eRel1}.

    (b). Let $l= L_1(\gamma(\bu_k))= L_1(\gamma(\bv_k))$. By \eqref{e-lead} both $[\ba^{\bu_k}]$ and $[\ba^{\bv_k}]$ are in $F_l(A) \setminus F_{l-1}(A)$, and, using \eqref{e.latt},  
    \[
    \phi(\overline{[\ba^{\bu_k}]})=[\bz^{\bu_k}]=[\bz^{\bv_k}]=\phi(\overline{[\ba^{\bv_k}]}).
    \]
    Then the result follows from Lemma \ref{l-filt} and Lemma \ref{l-poly}.
\end{proof}
\begin{theorem} \label{t-pres}
    Let $A$ be an $\BN$-filtered $R$-algebra, $Q$ be an antisymmetric integer $r\times r$ matrix, $\Lambda\subset \BN^r$ be a rational submonoid, and $C: \Lambda \to A$ be an injective map satisfying Assumption \ref{as-C}. Let $\{(\bu_1, \bv_1), \dots, (\bu_t, \bv_t)\}$ be a finite generating set of kernel pairs, and let $a_i= C(\bbe_i)$, $i=1, \dots, s$, and the polynomials $F_{ij}, G_k$ be as in Lemma \ref{l-rel}. Then the $R$-algebra $A$ has the presentation
\be 
A = R  \la b_1, \dots, b_s\ra/ \hat{J}, \quad a_i \leftrightarrow b_i,
\label{eq-rep0}
\ee
where $\hat{J}$ is the two-sided ideal generated by $b_i b_j - q^{P_{ij} } b_j b_i - F_{ij} (b_1, \dots, b_s)$ for $1 \le i < j \le s$, and $[\bb^{\bu _k}] - [\bb^{\bv_k}] -G_k(b_1, \dots, b_s)$ for $1 \le k \le t$.
\end{theorem}

\begin{proof}
    Denote the right-hand side of \eqref{eq-rep0} by $\hat A$.
    By Lemma \ref{l-rel} there is an algebra homomorphism $g: \hat A \to A$ given by $g(b_i) = a_i$. Lemma \ref{l-poly} shows that $g$ is surjective.

Recall that $\deg(b_i)=d_i=\deg(z_i)$.
We denote the image of $b_i$ in $\hat A$ again by $b_i$. Define the $\mathbb{N}$-filtration $( F_k(\hat A))_{k=0}^\infty$ of the algebra $\hat A$ by letting $F_k(\hat A)$ be the $R$-span of the monomials in $b_1, \dots, b_s$ of degree at most $k$. 
As $\dd(a_i)= d_i$, we have $g(F_k(\hat A)) \subset F_k(A)$, i.e. $g$ is compatible with the filtrations. Let $\overline{g}=\Gr(g):\Gr(\hat A)\to \Gr(A)$ be the associated graded homomorphism.

Let $\zeta_i \in \Gr_{d_i}(\hat A)$ be the class of $b_i$, and for $\bm \in \BN^s$ let $[\zeta^\bm]:= q^{-\frac12 \sum_{i<j} P_{ij} m_i m_j} \zeta_1^{m_1} \dots \zeta_s^{m_s}$, which is the class of $[\bb^\bm]$ in $\Gr_l(\hat A)$, where $l=\sum_i m_i d_i$. The $R$-module $\Gr_k(\hat A)$ is spanned by the classes of the monomials in $b_1, \dots, b_s$ of degree at most $k$. The class of a monomial of degree less than $k$ is 0, and the class of a monomial $b_{i_1} \dots b_{i_l}$ of degree exactly $k$ is $\zeta_{i_1} \dots \zeta_{i_l}$. Hence the $R$-algebra $\Gr(\hat A)$ is generated by $\zeta_1, \dots, \zeta_s$.

For $i<j$ the element $\zeta_i \zeta_j - q^{P_{ij}} \zeta_j \zeta_i$ is the class of $b_ib_j - q^{P_{ij}} b_j b_i= F_{ij}(b_1, \dots, b_s)$ in $\Gr_{d_i+d_j}(\hat A)$, which is 0 since the degree of $F_{ij}$ is less than $d_i + d_j$. Similarly, with $l= L_1(\gamma(\bu_k)) = L_1(\gamma(\bv_k))$, the element $[\zeta^{\bu_k}] - [\zeta^{\bv_k}]$ is the class of $[\bb^{\bu_k}] - [\bb^{\bv_k}] = G_k(b_1, \dots, b_s)$ in $\Gr_l(\hat A)$, which is 0 since the degree of $G_k$ is less than $l$. Thus $\zeta_1, \dots, \zeta_s$ satisfy the relations \eqref{e.commu} and \eqref{e.latt}, with $z_i$ replaced by $\zeta_i$. By Proposition \ref{p-mono} (b) there is an algebra homomorphism $\psi:\XL\to \Gr(\hat A)$ given by $\psi(z_i) = \zeta_i$. Since $\zeta_1, \dots, \zeta_s$ generate $\Gr(\hat A)$, the map $\psi$ is surjective.

Consider the algebra homomorphism
\[
h:\Gr(\hat A)\xrightarrow{\overline{g}}\Gr (A)\xrightarrow{\phi} \XL.
\]
Since $\dd(a_i)=d_i$, we have $\overline g(\zeta_i) = \bar a_i$, and hence $h(\zeta_i)=\phi(\bar a_i) = z_i$ for each $i$. Thus $h\circ \psi=\id_\XL$, as the $z_i$ generate $\XL$. It follows that $\psi$ is injective. Hence $\psi$ is an isomorphism and $h = \psi^{-1}$ is an isomorphism. Since $\phi: \Gr(A) \to \XL$ is an isomorphism, $\overline{g}$ is an isomorphism as well.

Let us show that $g$ is injective. Assume $0\neq b \in \hat A$ and $\dd(b)=k$. Then $\bar b \neq 0$, hence $\overline g(\bar b) \neq 0$. As $\overline g(\bar b)$ is the class of $g(b)$ in $\Gr_k(A)$, we have $g(b) \neq 0$. Thus $g$ is an isomorphism.
\end{proof}
\brem The proofs of Lemmas \ref{l-poly} and \ref{l-rel} are constructive. Hence if the Hilbert basis of $\Lambda$ and a finite generating set of kernel pairs are known, and we have an algorithm expressing the products $C(\bn) C(\bm)$ in terms of the basis $C(\Lambda)$ of $A$, then we have an algorithm to calculate $F_{ij}, G_k$, and hence the presentation given by Theorem~\ref{t-pres}.
\erem

\brem \label{r-f}
Suppose there is an $R$-algebra homomorphism
$f: A \to \bT(Q)$ compatible with the filtrations such that the associated graded homomorphism
$\bbf:= \Gr(f): \Gr(A) \to \bT(Q)$
maps $\Gr(A)$ isomorphically onto $\bT(Q;\Lambda)$. Here $\bT(Q)$ is equipped with the $\BZ$-filtration defined above, and $\Gr(\bT(Q))$ is identified with $\bT(Q)$. For each $\bn \in \Lambda$, with $L_1(\bn)=k$, choose $C(\bn)\in F_k(A)$ such that $\bbf( C(\bn) + F_{k-1}(A)) = [\bx^\bn]$. Then the map $C$ satisfies Assumption \ref{as-C}, and the isomorphism $\phi$ of Lemma \ref{l-C} is $\bbf$. Indeed, for each $k\in \BN$ the classes $C(\bn) + F_{k-1}(A)$, where $\bn \in \Lambda$ and $L_1(\bn)=k$, form a free $R$-basis of $\Gr_k(A)$, and induction on $k$ shows that assumption (\ref{as-C1}) holds. Since $\bbf$ is an algebra homomorphism,  \eqref{eq-prod} implies \eqref{e-C}.

In the applications the map $f$ is a quantum trace map.
\erem

\section{Kauffman bracket skein algebra} \label{sec-KB}

In this section we prove the main result on the presentation of the Kauffman bracket skein algebra of the surface $S_{g,n}$ with $n >0$. The case $n=0$, i.e. the case of closed surfaces, is treated in Section~\ref{sec-closed}.
In this section
the ground ring is $R= \BZ[q^{\pm 1/2}]$.

\subsection{Kauffman bracket skein algebra: definition} \label{ss-defKB} Let $\overline{\Sigma}$ be a closed connected oriented surface and $\mathcal{P} \subset \overline{\Sigma}$ be a finite set, whose elements are called {\em punctures}. Let $\Sigma= \overline{\Sigma} \setminus \mathcal{P}$. For the Kauffman bracket skein algebra definition, we also allow $\mathcal{P}= \emptyset$. 
A {\em framed link} in the thickened surface $\Sigma \times (0,1)$ is a closed 1-dimensional unoriented submanifold equipped with a framing, i.e. a continuous non-vanishing normal vector field. The empty set is considered as a framed link. 

The {\em Kauffman bracket skein algebra} $\mathscr{S}(\Sigma)$ is the $R$-module freely spanned by the isotopy classes of framed links in $\Sigma \times (0,1)$ modulo the Kauffman bracket skein relations




\begin{align}
    \crossingdiagram &= q \; \vertsmoothingdiagram + q^{-1} \; \horizsmoothingdiagram\, , \label{e-skein}\\
    \unknotdiagram &= (-q^2-q^{-2})\emptydiagram\, . \label{e-loop}
\end{align}
Here the diagrams represent framed links which are identical outside a small ball, in which they are as shown, and the framing is vertical, i.e. it is parallel to the factor $(0,1)$ and points in the direction of 1. The product $\al \beta$ of two framed links is the result of stacking $\al$ above $\beta$: one first isotopes $\al$ into $\Sigma \times (1/2,1)$ and $\beta$ into $\Sigma \times (0,1/2)$, and then $\al \beta = \al \cup \beta$. With this product $\mathscr{S}(\Sigma)$ is an associative $R$-algebra, whose unit is the empty link.

Every framed link is isotopic to one with vertical framing which is in general position with respect to the projection $\Sigma \times (0,1) \to \Sigma$. The image of such a link under the projection, together with the over/under-crossing information at every double point, is a {\em link diagram} on $\Sigma$. 
A link diagram is {\em simple} if it has no crossing and no trivial component, where a component is trivial if it bounds a disk in $\Sigma$. 
Let $B(\Sigma)$ be the set of all isotopy classes of simple diagrams on $\Sigma$. 

\begin{theorem}[\cite{Przy91}] \label{t-basis}
    The set $B(\Sigma)$ is a free $R$-basis of $\mathscr{S}(\Sigma)$.
\end{theorem}

\subsection{Ideal triangulation and parameterization of the basis} From now on in this section we assume that $|\mathcal{P}| >0$. In this case $\Sigma$ is called a {\em punctured surface}; thus a punctured surface is a closed connected oriented surface with a non-empty finite set of points removed. An {\em ideal arc} is the image of a proper embedding $c: (0,1) \embed \Sigma$ which can be extended to an immersion $[0,1] \to \overline{\Sigma}$. Thus the two ends of $c$ go to punctures, which might coincide. An ideal arc is {\em trivial} if its closure in $\overline{\Sigma}$ bounds a disk whose interior does not contain any puncture. Ideal arcs are considered up to isotopy in the class of ideal arcs.

The surface $\Sigma$ is {\em triangulable} if it is not the sphere with one or two punctures. The skein algebras of these two surfaces are easy to calculate and well known: $\mathscr{S}(\Sigma)=R$ for the sphere with one puncture, and $\mathscr{S}(\Sigma)$ is the polynomial algebra $R[x]$, where $x$ is the non-trivial simple loop, for the sphere with two punctures. Hence
from now on we assume that $\Sigma$ is triangulable. An {\em ideal triangulation} of $\Sigma$ is a maximal collection $\Delta=\{c_1, \dots, c_r\}$ of non-trivial ideal arcs which are pairwise disjoint and pairwise non-isotopic. The elements of $\Delta$ are called the {\em edges} of the triangulation. If $\overline{\Sigma}$ has genus $g$ and $n=|\mathcal{P}|$, i.e. $\Sigma= S_{g,n}$, then the number of edges is
\be 
r = 6g -6 + 3n.
\ee
By cutting $\Sigma$ along the edges we get a collection of $4g-4+2n$ ideal triangles, called the {\em faces} of $\Delta$. Each face $\tau$ has three sides, each of which is glued to an edge of $\Delta$, and three corners, each of which is formed by two sides of $\tau$ having a common ideal vertex. Each edge is glued to exactly two sides of faces. It might happen that two sides of a face are glued to the same edge. If the three sides of a face are glued to $c_i, c_j, c_k$, where two of $i,j,k$ might be equal, then we call $(c_i,c_j,c_k)$, in any order, a {\em triangular triple}. We use the edges to index the coordinates of $\BZ^r$: for $\bn = (n_1, \dots, n_r)\in \BZ^r$ let $\bn(c_i) = n_i$.

A link diagram $D$ is {\em in generic position with respect to $\Delta$} if $D$ is transverse to the edges and has no crossing on the edges.

For an edge $c$ and a simple diagram $\al$ the {\em geometric intersection number} $I(\al, c)$ is the minimum of $|\al' \cap c|$ over all diagrams $\al'$ isotopic to $\al$. A simple diagram $\al$ is {\em taut} (with respect to $\Delta$) if $|\al \cap c| = I(\al, c)$ for all $c\in \Delta$. Every simple diagram is isotopic to a taut one. A simple diagram $\al$ is taut if and only if it is transverse to the edges and it intersects each face in a collection of {\em corner arcs}, i.e. arcs connecting two different sides of the face. Define
\be 
\varkappa: B(\Sigma) \to \BN^r, \quad \varkappa(\al) = (I(\al, c_1), \dots, I(\al, c_r)).
\label{e-kappa}
\ee

Let $\Lambda= \Lambda(\Sigma, \Delta)\subset \BN^r$ be the set of all $\bn \in \BN^r$ such that for every triangular triple $(a,b,c)$ we have
\be 
 \bn(a) + \bn(b) + \bn(c) \in 2 \BZ \quad \text{and} \quad \bn(a) \le \bn(b) + \bn(c).
 \label{e-Lambda}
\ee
It is easy to see that
$\Lambda$ is a rational submonoid of $\BN^r$ in the sense of Subsection \ref{ss-pres}. The following is well known, see for example \cite[Section 3.2]{Mat07}.

\begin{proposition} \label{p-kappa}
    The map $\varkappa$ is a bijection from $B(\Sigma)$ onto $\Lambda$.
\end{proposition}

For $\bn \in \Lambda$ let 
$ 
C(\bn) := \varkappa^{-1}(\bn) \in B(\Sigma).
$
By Theorem \ref{t-basis} and Proposition \ref{p-kappa}, the set $\{ C(\bn) \mid \bn \in \Lambda\}$ is a free $R$-basis of $\mathscr{S}(\Sigma)$.

\def\SS{\mathscr{S}(\Sigma)  }
\subsection{Filtration} We recall a well-known filtration for the algebra $\SS$.

Recall that $L_1(\bn) = n_1 + \dots + n_r$. For $k\in \BN$ let $F_k(\mathscr{S}(\Sigma))$ be the $R$-submodule of $\mathscr{S}(\Sigma)$ spanned by all
link diagrams $D$ which are in generic position with respect to $\Delta$ and satisfy $\sum_{i=1}^r |D \cap c_i| \le k$.
 Clearly $(F_k(\SS))_{k=0}^\infty$ is an $\BN$-filtration of the algebra $\SS$: if $D$ and $D'$ are two such diagrams, then after a small isotopy the product $D D'$ is presented by the diagram $D \cup D'$. This filtration, which depends on the triangulation $\Delta$, is widely used in skein theory.

\begin{lemma} \label{l-basis} The set $B_k(\Sigma):=\{ C(\bn) \mid  \bn \in \Lambda, L_1(\bn) \le k \} $ is a free $R$-basis of $\ F_k(\mathscr{S}(\Sigma))$.

\end{lemma}
\begin{proof} If $\bn \in \Lambda$ and $L_1(\bn) \le k$, then $C(\bn)$ is presented by a taut diagram, which is in generic position with respect to $\Delta$ and intersects the edges at $L_1(\bn) \le k$ points. Hence $B_k(\Sigma)\subset F_k(\SS)$. Being a subset of a basis, $B_k(\Sigma)$ is linearly independent. It remains to show that it spans $F_k(\SS)$.

Let $D$ be a link diagram in generic position with respect to $\Delta$ such that $\sum_{i=1}^r |D \cap c_i| \le k$. Resolving all the crossings of $D$ by \eqref{e-skein} and removing the trivial components by \eqref{e-loop}, we present $D$ as an $R$-linear combination of simple diagrams, each of which is in generic position with respect to $\Delta$ and intersects the edges at no more than $k$ points. If $\al$ is one of these simple diagrams, then $L_1(\varkappa(\al)) = \sum_{i=1}^r I(\al, c_i) \le k$, hence $\al \in B_k(\Sigma)$.
\end{proof}

\newcommand{\facedef}[2]{
\begin{tikzpicture}[scale=0.8,baseline=0.28cm]
\draw[fill=gray!20!white] (0,1)--(0.6,0)--(1,1);
\draw[inner sep=0pt] (0.1,0.5)node{\vphantom{$b$}#1} (1,0.5)node{\vphantom{$b$}#2};
\draw[fill=white] (0.6,0)circle(2pt);
\end{tikzpicture}
}

\subsection{The face matrix} We recall the definition of the Chekhov-Fock quantum torus.

 The {\em face matrix} of $\Delta$ is the antisymmetric function $Q_{\Delta}: \Delta\times \Delta\to \BZ$ defined by
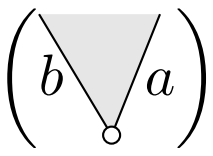

\begin{equation}\label{eq.Q}
Q_\Delta(a,b) = \#\left( \facedef{$b$}{$a$} \right)- \#\left( \facedef{$a$}{$b$} \right).
\end{equation}
Here each shaded part is a corner of an ideal triangle. Thus, the right hand side of \eqref{eq.Q} is the number of corners where $b$ is counterclockwise to $a$ minus the number of corners where $b$ is clockwise to $a$, as viewed from the puncture.
The values of $Q_\Delta$ are in $\{ 0, \pm 1, \pm 2\}$. 
Up to a sign convention, the matrix $Q_\Delta$ is the signed adjacency matrix of $\Delta$ in the terminology of \cite[Definition 4.1]{FST08}, see also \cite{GSV05,FG07}. It is also known as the matrix of the Thurston form.

Let $Q$ be the antisymmetric integer $r\times r$ matrix defined by $Q_{ij} = Q_\Delta(c_i, c_j)$. The quantum torus $\bT(Q)$ is the Chekhov-Fock algebra of $\Delta$, see \cite{BW11,LY22}:
\be 
\bT(Q) = R \la x_1^{\pm 1}, \dots, x_r^{\pm 1}\ra / ( x_i x_j = q^{Q_\Delta(c_i,c_j)} x_j x_i).
\ee

\subsection{Product of basis elements}  The following statement shows that Assumption \ref{as-C} is satisfied for $A= \mathscr{S}(\Sigma)$, with the above $\Lambda$, $Q$, and $C$.

\begin{theorem} \label{t-C-skein}
    Suppose $\Sigma$ is a triangulable punctured surface with an ideal triangulation $\Delta$. Let $\Lambda$, $C: \Lambda \to \mathscr{S}(\Sigma)$, the filtration $(F_k(\mathscr{S}(\Sigma)))_{k=0}^\infty$, and $Q$ be defined as above. 
    
    (a) For all $k\in \BN$ the set $\{ C(\bn) \mid  \bn \in \Lambda, L_1(\bn) \le k \} $ is a free $R$-basis of $F_k(\mathscr{S}(\Sigma))$.

    (b) For all $\bn, \bm \in \Lambda$ we have
\be 
C(\bn) C(\bm) = q^{\frac12 \la \bn, \bm \ra_Q  } C(\bn + \bm) \mod F_{L_1(\bn+ \bm)-1}(\mathscr{S}(\Sigma))   .
\label{e-C-skein}
\ee
\end{theorem}
\begin{proof}
    (a) is Lemma \ref{l-basis}.

    (b) By \cite{BW11}, see also \cite[Theorem 6.5 and Remark 6.9]{LY22}, where for a surface without boundary the map $\phi_\Delta$ is the quantum trace map, there is an $R$-algebra embedding, called the quantum trace map,
    \[ \tr: \mathscr{S}(\Sigma) \embed \bT(Q)\]
    such that for all $\bn \in \Lambda$ with $L_1(\bn)=k$ we have
    \be 
    \tr( C(\bn)) = [\bx^\bn] \mod F_{k-1}(\bT(Q)).
    \label{e-tr-top}
    \ee
    In particular, $\tr$ is compatible with the filtrations, and $\Gr(\tr)$ maps the free $R$-basis $\{ C(\bn) + F_{k-1}(\mathscr{S}(\Sigma)) \mid \bn \in \Lambda, L_1(\bn)=k\}$ of $\Gr_k(\mathscr{S}(\Sigma))$ bijectively onto the free $R$-basis $\{ [\bx^\bn] \mid \bn \in \Lambda, L_1(\bn)=k\}$ of the degree $k$ part of $\XL$. Hence $\Gr(\tr)$ maps $\Gr(\mathscr{S}(\Sigma))$ isomorphically onto $\XL$. By Remark \ref{r-f} we have \eqref{e-C-skein}. 
\end{proof}

By Theorem \ref{t-C-skein} we can apply Theorem \ref{t-pres} to get a presentation of the skein algebra $\mathscr{S}(\Sigma)$.

\begin{remark} \label{r-Zq}
The presentation of $\mathscr{S}(\Sigma)$ is defined over the subring $R_0 := \BZ[q^{\pm 1}]$ of $R$, and it is a presentation of the Kauffman bracket skein algebra over $R_0$. Indeed, let $\mathscr{S}_0(\Sigma)$ be the $R_0$-span of $B(\Sigma)$ in $\mathscr{S}(\Sigma)$. As the relations \eqref{e-skein} and \eqref{e-loop} have coefficients in $R_0$, the $R_0$-module $\mathscr{S}_0(\Sigma)$ is an $R_0$-subalgebra, which is the Kauffman bracket skein algebra over $R_0$, and $\mathscr{S}(\Sigma) = \mathscr{S}_0(\Sigma) \oplus q^{1/2} \mathscr{S}_0(\Sigma)$.

For $\bn, \bm \in \Lambda$ the product $C(\bn) C(\bm)$ is in $\mathscr{S}_0(\Sigma)$, and by \eqref{e-C-skein} its coefficient of the basis element $C(\bn + \bm)$ is $q^{\frac12 \la \bn, \bm \ra_Q}$. Hence $\frac12 \la \bn, \bm \ra_Q \in \BZ$. It follows that the exponents of $q$ in the normalization \eqref{e-norm} are integers, so that $[\ba^\bm] \in \mathscr{S}_0(\Sigma)$ and $[\bb^\bm] \in R_0\la b_1, \dots, b_s\ra$. The proofs of Lemmas \ref{l-poly} and \ref{l-rel} then show that the polynomials $F_{ij}$ and $G_k$ can be chosen in $R_0\la b_1, \dots, b_s\ra$. With this choice let $\hat J_0$ be the two-sided ideal of $R_0\la b_1, \dots, b_s\ra$ generated by the same elements as $\hat J$ in Theorem \ref{t-pres}. Then $\hat J = \hat J_0 \oplus q^{1/2} \hat J_0$, and the isomorphism $g: R\la b_1, \dots, b_s\ra/\hat J \to \mathscr{S}(\Sigma)$ of Theorem \ref{t-pres} is the direct sum of the $R_0$-algebra homomorphism $g_0: R_0\la b_1, \dots, b_s\ra/\hat J_0 \to \mathscr{S}_0(\Sigma)$, $g_0(b_i) = a_i$, and $q^{1/2} g_0$. Hence $g_0$ is an isomorphism.
\end{remark}

\begin{remark} \label{r-noqtrace}
The quantum trace map is not really needed for the product formula \eqref{e-C-skein}, since only its highest order term is used in the proof. Here is a direct argument. Represent $C(\bn)$ and $C(\bm)$ by taut diagrams in general position, with $C(\bn)$ above $C(\bm)$. We can assume that the two diagrams are in minimal position with respect to each other in each face of $\Delta$: two corner arcs at the same corner of a face are disjoint, and two corner arcs at different corners of a face intersect at at most one point. Then at each crossing of $C(\bn)$ with $C(\bm)$ exactly one of the two smooth resolutions replaces the two crossing corner arcs by two corner arcs, while the other one creates an arc with both end points on the same side of a face, which after an isotopy has fewer intersection points with the edges of $\Delta$. Hence there is an integer $k$ such that
$$
    C(\bn) C(\bm) = q^{k} C(\bn + \bm) \mod F_{L_1(\bn+ \bm)-1}(\mathscr{S}(\Sigma)).
$$
One can then show that $k= \frac12 \la \bn, \bm \ra_Q$, see \cite[Proposition 3.14]{FKL19}.
\end{remark}

\section{Muller skein algebra} \label{sec-Muller}

In this section we consider the Muller skein algebra.
 We follow the previous section and explain what has to be changed. In this section the ground ring is $R= \BZ[q^{\pm 1/2}]$.

\def\SMu{\mathscr{S}^M(\Sigma)  }

\subsection{Definition} We define punctured bordered surfaces and the Muller skein algebra.

Let $\overline{\Sigma}$ be a compact connected oriented surface with possibly empty boundary and $\mathcal{P} \subset \overline{\Sigma}$ be a non-empty finite set, whose elements are called {\em punctures}, such that every connected component of the boundary $\partial \overline{\Sigma}$ has at least one puncture. The surface $\Sigma= \overline{\Sigma} \setminus \mathcal{P}$ is called a {\em punctured bordered surface}. Each connected component of $\partial \Sigma$ is an open interval, called a {\em boundary edge} of $\Sigma$. Each boundary edge has the {\em positive direction}, which is the direction of the orientation of $\partial \Sigma$ induced from the orientation of $\Sigma$. In pictures, we assume $\Sigma$ has the counterclockwise orientation.

The {\em height} of a point $(z,t) \in \Sigma \times (0,1)$ is $t$. A {\em $\partial \Sigma$-tangle} is a compact 1-dimensional unoriented submanifold $\al$ of $\Sigma \times (0,1)$, equipped with a framing, such that $\partial \al = \al \cap (\partial \Sigma \times (0,1))$, the framing at each point of $\partial \al$ is vertical, and for every boundary edge $b$ the points of $\partial \al \cap (b \times (0,1))$ have distinct heights. The empty set is considered as a $\partial \Sigma$-tangle. Two $\partial \Sigma$-tangles are {\em isotopic} if they are isotopic in the class of $\partial \Sigma$-tangles. In particular, an isotopy does not change the order, given by the heights, of the end points of a $\partial \Sigma$-tangle over each boundary edge.

Every $\partial \Sigma$-tangle is isotopic to one with vertical framing which is in general position with respect to the projection $\Sigma \times (0,1) \to \Sigma$. The image $D$ of such a tangle under the projection, together with the over/under-crossing information at every double point, and the linear order on $D \cap b$, for each boundary edge $b$, given by the heights, is a {\em $\partial \Sigma$-tangle diagram}. The linear order on $D\cap b$ is called the {\em height order}. A $\partial \Sigma$-tangle diagram $D$ is {\em positively ordered}, respectively {\em negatively ordered}, if for each boundary edge $b$ the height order on $D \cap b$ is increasing, respectively decreasing, when we go along $b$ in the positive direction. $\partial \Sigma$-tangle diagrams are considered up to isotopy of $\Sigma$.

The {\em Muller skein algebra} $\SMu$ is the $R$-module freely spanned by the isotopy classes of $\partial \Sigma$-tangles modulo the Kauffman relations \eqref{e-skein} and \eqref{e-loop}, and the boundary relation

\begin{align}
    \boundarycapPP &= 0 \label{e-arcM}
\end{align}
In \eqref{e-arcM} the vertical line is a part of a boundary edge, with the arrow showing the positive direction, and the two end points of the arc are consecutive in the height order, i.e. there is no end point on the same boundary edge whose height is between the heights of these two end points. The product $\al \beta$ of two $\partial \Sigma$-tangles is the result of stacking $\al$ above $\beta$. With this product $\SMu$ is an associative $R$-algebra, whose unit is the empty tangle. The algebra $\SMu$ was introduced by Muller \cite{Mul16}. Here we use the description of \cite{Le18,LY22}, where $\SMu$ is the subalgebra of the stated skein algebra of $\Sigma$ spanned by the tangles all of whose states are positive. If $\partial \Sigma = \emptyset$, then $\SMu$ is the skein algebra $\mathscr{S}(\Sigma)$ of the previous section.

A $\partial \Sigma$-tangle diagram is {\em simple} if it has no crossing and no trivial component. Here a closed component is trivial if it bounds a disk in $\Sigma$, and an arc component is trivial if it can be homotoped relative to its end points into a boundary edge. The empty diagram is simple. Let $B(\Sigma)$ be the set of all isotopy classes of positively ordered simple $\partial \Sigma$-tangle diagrams. 

\begin{theorem}[\cite{Mul16}, see also \cite{LY22}] \label{t-basisM}
    The set $B(\Sigma)$ is a free $R$-basis of $\SMu$.
\end{theorem}

\subsection{Reflection} We recall the reflection maps for $\SMu$ and quantum tori.

By \cite[Proposition 3.3]{LY22} there is a unique $\BZ$-linear map $\omega: \SMu \to \SMu$, called the {\em reflection}, such that 
\begin{itemize}
    \item $\omega(q^{1/2}) = q^{-1/2}$, i.e. $\omega(q^{1/2} x) = q^{-1/2} \omega(x)$ for all $x\in \SMu$,
    \item $\omega$ is an anti-automorphism, i.e. $\omega(xy) = \omega(y) \omega(x)$ for all $x,y\in \SMu$, and $\omega^2=\id$, 
    \item if $D$ is a $\partial \Sigma$-tangle diagram then $\omega(D)$ is the result of switching all the crossings of $D$ and reversing the height order on each boundary edge.
\end{itemize}

By \cite[Section 6.1]{BKL}, for each positively ordered simple $\partial \Sigma$-tangle diagram $\al \in B(\Sigma)$ there is a unique integer $k$ such that the element $[\al]:= q^{k/2} \al$ is {\em reflection invariant}, i.e. $\omega ([\al])= [\al]$.

Similarly, for an antisymmetric integer $r\times r$ matrix $Q$ there is a unique $\BZ$-linear anti-automorphism $\omega: \bT(Q) \to \bT(Q)$ such that $\omega(q^{1/2}) = q^{-1/2}$ and $\omega(x_i) = x_i$ for $i=1, \dots, r$. Then $\omega^2=\id$ and 
\be 
\omega([\bx^\bn]) = [\bx^\bn] \quad \text{for all} \ \bn \in \BZ^r.
\label{e-omega-x}
\ee
In particular $\omega$ preserves the filtration of $\bT(Q)$.

\subsection{Ideal triangulation and parameterization of the basis} Ideal arcs and trivial ideal arcs in $\Sigma$ are defined as in the previous section. Note that every boundary edge is an ideal arc.

The surface $\Sigma$ is {\em triangulable} if it is not the sphere with one or two punctures, nor the disk with one or two punctures on the boundary and no puncture in the interior. The Muller skein algebras of these four surfaces are easy to calculate. For the two spheres see Section \ref{sec-KB}. By Theorem \ref{t-basisM}, for the disk with one puncture on the boundary we have $\SMu=R$, and for the disk with two punctures on the boundary $\SMu$ is the polynomial algebra $R[a]$, where $a$ is an arc connecting the two boundary edges. Hence 
from now on we assume that $\Sigma$ is triangulable. 

As in the previous section, an {\em ideal triangulation} of $\Sigma$ is a maximal collection $\Delta=\{c_1, \dots, c_r\}$ of non-trivial ideal arcs which are pairwise disjoint and pairwise non-isotopic. Every boundary edge is isotopic to an element of $\Delta$, and we will assume that $\Delta$ contains all the boundary edges. The elements of $\Delta$ are called the {\em edges} of the triangulation. An edge is a {\em boundary edge} or an {\em interior edge} according as it is in $\partial \Sigma$ or not. By cutting $\Sigma$ along the interior edges we get a collection of ideal triangles, called the {\em faces} of $\Delta$. Triangular triples of edges are defined as in the previous section. We use the edges to index the coordinates of $\BZ^r$: for $\bn = (n_1, \dots, n_r)\in \BZ^r$ let $\bn(c_i) = n_i$.

For an edge $c$ and a simple $\partial \Sigma$-tangle diagram $\al$ the {\em geometric intersection number} $I(\al, c)$ is the minimum of $|\al' \cap c|$ over all diagrams $\al'$ isotopic to $\al$. For a boundary edge $c$ the number $I(\al, c)$ is the number of end points of $\al$ on $c$. A simple diagram $\al$ is {\em taut} (with respect to $\Delta$) if $|\al \cap c| = I(\al, c)$ for all $c\in \Delta$. Every simple diagram is isotopic to a taut one. A simple diagram $\al$ is taut if and only if it is transverse to the interior edges and it intersects each face in a collection of corner arcs, i.e. arcs connecting two different sides of the face. Define
\be 
\varkappa: B(\Sigma) \to \BN^r, \quad \varkappa(\al) = (I(\al, c_1), \dots, I(\al, c_r)).
\label{e-kappaM}
\ee

Let $\Lambda= \Lambda(\Sigma, \Delta)\subset \BN^r$ be the set of all $\bn \in \BN^r$ such that for every triangular triple $(a,b,c)$ we have
\be 
 \bn(a) + \bn(b) + \bn(c) \in 2 \BZ \quad \text{and} \quad \bn(a) \le \bn(b) + \bn(c).
 \label{e-LambdaM}
\ee
It is easy to see that $\Lambda$ is a rational submonoid of $\BN^r$ in the sense of Subsection \ref{ss-pres}. The following is well known, see for example {\cite[Proposition 6.3]{LY22}}.

\begin{proposition} \label{p-kappaM}
    The map $\varkappa$ is a bijection from $B(\Sigma)$ onto $\Lambda$.
\end{proposition}

For $\bn \in \Lambda$ let $\al_\bn= \varkappa^{-1}(\bn) \in B(\Sigma)$, and define
\be 
C(\bn) := [\al_\bn] \in \SMu.
\label{e-CM}
\ee
Thus $C(\bn)$ is the positively ordered simple diagram $\al_\bn$ multiplied by a power of $q^{1/2}$, and
\be
\omega(C(\bn)) = C(\bn).
\label{e-reflM}
\ee
By Theorem \ref{t-basisM} and Proposition \ref{p-kappaM}, the set $\{ C(\bn) \mid \bn \in \Lambda\}$ is a free $R$-basis of $\SMu$.

\subsection{Filtration} For $k\in \BN$ let $F_k(\SMu)$ be the $R$-submodule of $\SMu$ spanned by all $\partial \Sigma$-tangle diagrams $D$ 
in general position with respect to the edges, i.e. transverse to the interior edges and with no crossing on the edges, such that
 $\sum_{i=1}^r |D \cap c_i| \le k$. 
 As in the previous section, $(F_k(\SMu))_{k=0}^\infty$ is an $\BN$-filtration of $\SMu$, which depends on the triangulation $\Delta$. 
 Similarly to Lemma \ref{l-basis}, one can easily prove

\begin{lemma} \label{l-basisM} The set $B_k(\Sigma):=\{ C(\bn) \mid  \bn \in \Lambda, L_1(\bn) \le k \} $ is a free $R$-basis of $\ F_k(\SMu)$.
\end{lemma}

\subsection{The face matrix} The face matrix $Q_\Delta: \Delta \times \Delta \to \BZ$ is defined by the same formula \eqref{eq.Q}. The only difference is that now $\Delta$ has boundary edges, and a boundary edge is a side of only one face. Let $Q$ be the antisymmetric integer $r\times r$ matrix defined by $Q_{ij} = Q_\Delta(c_i, c_j)$. 

\subsection{Product of basis elements}  The following statement shows that Assumption \ref{as-C} is satisfied for $A= \SMu$, with the above $\Lambda$, $Q$, and $C$.

\begin{theorem} \label{t-C-M}
    Suppose $\Sigma$ is a triangulable punctured bordered surface with an ideal triangulation $\Delta$. Let $\Lambda$, $C: \Lambda \to \SMu$, the filtration $(F_k(\SMu))_{k=0}^\infty$, and $Q$ be defined as above. 
    
    (a) For all $k\in \BN$ the set $\{ C(\bn) \mid  \bn \in \Lambda, L_1(\bn) \le k \} $ is a free $R$-basis of $F_k(\SMu)$.

    (b) For all $\bn, \bm \in \Lambda$ we have
\be 
C(\bn) C(\bm) = q^{\frac12 \la \bn, \bm \ra_Q  } C(\bn + \bm) \mod F_{L_1(\bn+ \bm)-1}(\SMu)   .
\label{e-C-M}
\ee
\end{theorem}
\begin{proof}
    (a) is Lemma \ref{l-basisM}.

    (b) Let 
    \[ \tr: \SMu \to \bT(Q)\]
    be the restriction to $\SMu$ of the quantum trace map $\tr_\Delta= \mathrm{pr} \circ \phi_\Delta$ of \cite{LY22}. Here $\phi_\Delta$ is the algebra embedding of \cite[Theorem 6.5]{LY22} of the stated skein algebra of $\Sigma$ into an extended quantum torus, which has one extra variable for each boundary edge, and $\mathrm{pr}$ is the projection of \cite[Subsection 6.3]{LY22}, which is an algebra homomorphism on the image of $\phi_\Delta$, sends to $0$ all the monomials involving the extra variables, and is the identity on the other monomials. The target space of $\tr_\Delta$ is the balanced Chekhov-Fock algebra, which is a monomial subalgebra of our $\bT(Q)$. Both $\phi_\Delta$ and $\mathrm{pr}$ are reflection invariant and compatible with the filtrations. Hence $\tr$ is an $R$-algebra homomorphism which is reflection invariant, i.e. $\tr \circ \omega = \omega \circ \tr$. By \cite[Theorem 6.5]{LY22} the top degree part of $\phi_\Delta(\al_\bn)$ is a power of $q^{1/2}$ times a normalized monomial. Since all the states of $\al_\bn$ are positive, this monomial does not involve the extra variables and hence is not changed by $\mathrm{pr}$. It follows that for all $\bn \in \Lambda$ with $L_1(\bn)=k$ we have
    \be 
    \tr( \al_\bn) = q^{t(\bn)} [\bx^\bn] \mod F_{k-1}(\bT(Q)), \quad \text{where} \ t(\bn) \in \tfrac 12 \BZ.
    \label{e-tr-topM}
    \ee
    It follows that $\tr( C(\bn)) = q^{t'} [\bx^\bn] \mod F_{k-1}(\bT(Q))$ for some $t'\in \frac 12 \BZ$. Applying $\omega$ to this identity and using \eqref{e-reflM} and \eqref{e-omega-x}, we get $\tr( C(\bn)) = q^{-t'} [\bx^\bn] \mod F_{k-1}(\bT(Q))$. Hence $t'=0$, and 
    \be 
    \tr( C(\bn)) = [\bx^\bn] \mod F_{k-1}(\bT(Q)).
    \label{e-tr-topM2}
    \ee
    In particular, $\tr$ is compatible with the filtrations, and $\Gr(\tr)$ maps the free $R$-basis $\{ C(\bn) + F_{k-1}(\SMu) \mid \bn \in \Lambda, L_1(\bn)=k\}$ of $\Gr_k(\SMu)$ bijectively onto the free $R$-basis $\{ [\bx^\bn] \mid \bn \in \Lambda, L_1(\bn)=k\}$ of the degree $k$ part of $\XL$. Hence $\Gr(\tr)$ maps $\Gr(\SMu)$ isomorphically onto $\XL$. By Remark \ref{r-f} we have \eqref{e-C-M}. 
\end{proof}

By Theorem \ref{t-C-M} we can use Theorem \ref{t-pres} to get a presentation of the Muller skein algebra~$\SMu$.

\section{The Muller-Roger-Yang skein algebra} \label{sec-MRY}

\def\SMRY{\mathscr{S}^{MRY}(\Sigma)  }

\tikzset{RYhole/.pic={\filldraw[fill=white, draw=black, thin] (0,0) circle (0.18);
    \fill (0,0.18) circle (0.9pt);
    \draw[-stealth, thin] (170:0.18) arc (170:115:0.18);}}
\def\RYarcsdiagram{%
\begin{tikzpicture}[baseline={(0,-0.1)}]
    \graybackground
    \clip (-0.6,-0.6) rectangle (0.6,0.6);
    \draw[skeinline] (-0.45,-0.6) -- (-0.103,-0.047);
    \draw[skeinline] (0.45,-0.6) -- (0.103,-0.047);
    \pic at (0,0.1) {RYhole};
\end{tikzpicture}
}
\def\RYoverdiagram{%
\begin{tikzpicture}[baseline={(0,-0.1)}]
    \graybackground
    \clip (-0.6,-0.6) rectangle (0.6,0.6);
    \draw[skeinline] (-0.4,-0.6) .. controls (-0.45,0.9) and (0.45,0.9) .. (0.4,-0.6);
    \pic at (0,0.1) {RYhole};
\end{tikzpicture}
}
\def\RYunderdiagram{%
\begin{tikzpicture}[baseline={(0,-0.1)}]
    \graybackground
    \clip (-0.6,-0.6) rectangle (0.6,0.6);
    \draw[skeinline] (-0.45,-0.6) .. controls (-0.2,-0.2) and (0.2,-0.2) .. (0.45,-0.6);
    \pic at (0,0.1) {RYhole};
\end{tikzpicture}
}
\def\RYloopdiagram{%
\begin{tikzpicture}[baseline={(0,-0.1)}]
    \graybackground
    \draw[skeinline] (0,0) circle (0.38);
    \pic at (0,0) {RYhole};
\end{tikzpicture}
}
\def\RYnodiagram{%
\begin{tikzpicture}[baseline={(0,-0.1)}]
    \graybackground
    \pic at (0,0) {RYhole};
\end{tikzpicture}
}

In this section we consider the Muller-Roger-Yang skein algebra, which was introduced in \cite{BKL} and is a common generalization of the Muller skein algebra and the Roger-Yang skein algebra \cite{RY14}. 
We follow \cite{BKL} and the previous section, and explain what has to be changed. In this section the ground ring is $R= \BZ[q^{\pm 1/2}]$.

\subsection{Muller-Roger-Yang skein algebra: a review} \hfill

Let $\overline{\Sigma}$ be a compact connected oriented surface with possibly empty boundary and $\mathcal{P} \subset \overline{\Sigma}$ be a finite set, whose elements are called {\em punctures}. 
Let $\Sigma= \overline{\Sigma} \setminus \mathcal{P}$.
 Unlike the case of punctured bordered surfaces, we do not require that every connected component of $\partial \overline{\Sigma}$ has a puncture. A connected component of $\partial \Sigma$ is either an open interval, called a {\em boundary edge}, or a circle, called a {\em circle boundary component}. Let $\mathcal{M}$ be the set of all circle boundary components. Each circle boundary component plays the role of a marked point of \cite{RY14}. 
  Each connected component of $\partial \Sigma$ has the {\em positive direction}, which is the direction of the orientation of $\partial \Sigma$ induced from the orientation of $\Sigma$. 

A {\em $\partial \Sigma$-tangle} is a compact 1-dimensional unoriented submanifold $\al$ of $\Sigma \times (0,1)$, equipped with a framing, such that $\partial \al = \al \cap (\partial \Sigma \times (0,1))$, the framing at each point of $\partial \al$ is vertical, and for every connected component $b$ of $\partial \Sigma$ the points of $\partial \al \cap (b \times (0,1))$ have distinct heights. Isotopies of $\partial \Sigma$-tangles are considered in the class of $\partial \Sigma$-tangles. As in the previous section, $\partial \Sigma$-tangles are presented by {\em $\partial \Sigma$-tangle diagrams}, where a $\partial \Sigma$-tangle diagram $D$ is equipped with a linear order, called the {\em height order}, on $D \cap b$ for each connected component $b$ of $\partial \Sigma$. A $\partial \Sigma$-tangle diagram $D$ is {\em positively ordered} if for each boundary edge $b$ the height order on $D \cap b$ is increasing when we go along $b$ in the positive direction.

The {\em Muller-Roger-Yang skein algebra} $\SMRY$ is the $R$-module freely spanned by the isotopy classes of $\partial \Sigma$-tangles modulo the Muller skein relations \eqref{e-skeinR} and the new relations \eqref{e-RYarcs}-\eqref{e-RYloop}:
\begin{gather}
    \crossingdiagram = q \; \vertsmoothingdiagram + q^{-1} \; \horizsmoothingdiagram\, , \qquad
    \unknotdiagram = (-q^2-q^{-2})\emptydiagram\, , \qquad
    \boundarycapPP = 0 \label{e-skeinR}\\
    \RYarcsdiagram = q^{1/2}\;  \RYoverdiagram + q^{-1/2} \; \RYunderdiagram \label{e-RYarcs}\\
    \RYloopdiagram = (q + q^{-1}) \RYnodiagram \label{e-RYloop}
\end{gather}
In \eqref{e-RYarcs} and \eqref{e-RYloop} the white disk is not a part of $\Sigma$ and its boundary is a circle boundary component, with the arrow showing the positive direction. In \eqref{e-RYarcs} the height order of the two end points is increasing when we go along the circle in the positive direction starting at the marked point at the top of the circle. The product $\al \beta$ of two $\partial \Sigma$-tangles is the result of stacking $\al$ above $\beta$. With this product $\SMRY$ is an associative $R$-algebra, whose unit is the empty tangle. In \cite{BKL} the algebra $\SMRY$ is denoted by $\mathscr{S}^+(\Sigma; R)$ and is defined as the subalgebra of the LRY skein algebra of $\Sigma$ spanned by the tangles all of whose states are positive; for the above description see \cite[Remark 6.3]{BKL}. If $\mathcal{M} = \emptyset$, then $\SMRY$ is the Muller skein algebra $\mathscr{S}^M(\Sigma)$ of the previous section. If $\Sigma$ has no boundary edge, then $\SMRY$ is, up to a change of the ground ring, the Roger-Yang skein algebra, see \cite[Subsection 3.6]{BKL}.

A simple closed curve on $\Sigma$ is {\em peripheral} if it is parallel to a circle boundary component. A $\partial \Sigma$-tangle diagram is {\em simple} if it has no crossing, no trivial component, no peripheral component, and each circle boundary component intersects it at at most one point. Here a closed component is trivial if it bounds a disk in $\Sigma$, and an arc component is trivial if it can be homotoped in $\Sigma$ relative to its end points into $\partial \Sigma$. The empty diagram is simple. Let $B(\Sigma)$ be the set of all isotopy classes of positively ordered simple $\partial \Sigma$-tangle diagrams. Note that we don't need to specify the height order on a circle boundary component since a simple diagram has at most one end point on it.

\begin{theorem}[{\cite[Proposition 6.2]{BKL}}] \label{t-basisR}
    The set $B(\Sigma)$ is a free $R$-basis of $\SMRY$.
\end{theorem}

\subsection{Reflection} By \cite[Subsection 3.3]{BKL} there is a unique $\BZ$-linear map $\omega: \SMRY \to \SMRY$, called the {\em reflection}, such that 
\begin{itemize}
    \item $\omega(q^{1/2}) = q^{-1/2}$,
    \item $\omega$ is an anti-automorphism, and $\omega^2=\id$, 
    \item if $D$ is a $\partial \Sigma$-tangle diagram then $\omega(D)$ is the result of switching all the crossings of $D$ and reversing the height order.
\end{itemize}

\subsection{Ideal triangulation and parameterization of the basis} Ideal arcs and trivial ideal arcs in $\Sigma$ are defined as in the previous sections. Note that both end points of an ideal arc are punctures, and every boundary edge is an ideal arc.

The surface $\Sigma$ is {\em triangulable} if $\Sigma$ has at least one puncture, and $\Sigma$ is not one of the following surfaces: the sphere with one or two punctures, the disk with one or two punctures on the boundary and no puncture in the interior, and the disk with one puncture in the interior and no puncture on the boundary. Note that the boundary of the last surface is a circle boundary component, and this surface does not have a non-trivial ideal arc. The first four of these surfaces have no circle boundary component, and their skein algebras are described in Sections \ref{sec-KB} and \ref{sec-Muller}. For the last one the only simple diagram is the empty one, hence $\SMRY=R$ by Theorem \ref{t-basisR}. Surfaces without punctures are treated in Subsection \ref{ss-RY}. 

From now on we assume that $\Sigma$ is triangulable. An {\em ideal triangulation} of $\Sigma$ is a maximal collection $\Delta=\{c_1, \dots, c_r\}$ of non-trivial ideal arcs which are pairwise disjoint and pairwise non-isotopic. As in the previous section we assume that $\Delta$ contains the set $\Delta_\partial$ of all the boundary edges. The elements of $\Delta$ are called the {\em edges} of the triangulation. 
\space
By cutting $\Sigma$ along the interior edges we get a collection of {\em faces} of $\Delta$. Each face is either an ideal triangle or a {\em 1-marked monogon}, which is an annulus with one puncture removed from one of its two boundary components; the other boundary component is a circle boundary component of $\Sigma$. Each circle boundary component is in exactly one 1-marked monogon face. Each triangle face $\tau$ has three sides, each of which is glued to an edge of $\Delta$, and three corners. If the three sides of a triangle face are glued to $c_i, c_j, c_k$, where two of $i,j,k$ might be equal, then we call $(c_i,c_j,c_k)$, in any order, a {\em triangular triple}. Note that a 1-marked monogon face does not give a triangular triple. We use the edges to index the coordinates of $\BZ^r$: for $\bn = (n_1, \dots, n_r)\in \BZ^r$ let $\bn(c_i) = n_i$.

For an edge $c$ and a simple $\partial \Sigma$-tangle diagram $\al$ the geometric intersection number $I(\al, c)$ is defined as in the previous section. Define
\be 
\varkappa: B(\Sigma) \to \BN^r, \quad \varkappa(\al) = (I(\al, c_1), \dots, I(\al, c_r)).
\label{e-kappaR}
\ee

Let $\Lambda= \Lambda(\Sigma, \Delta)\subset \BN^r$ be the set of all $\bn \in \BN^r$ such that for every triangular triple $(a,b,c)$ we have
\be 
 \bn(a) + \bn(b) + \bn(c) \in 2 \BZ \quad \text{and} \quad \bn(a) \le \bn(b) + \bn(c).
 \label{e-LambdaR}
\ee
It is easy to see that $\Lambda$ is a rational submonoid of $\BN^r$ in the sense of Subsection \ref{ss-pres}. The following is a special case of \cite[Theorem 4.5]{BKL}.

\begin{proposition} \label{p-kappaR}
    The map $\varkappa$ is a bijection from $B(\Sigma)$ onto $\Lambda$.
\end{proposition}

By \cite[Section 6.1]{BKL}, for each $\al \in B(\Sigma)$ there is a unique integer $k$ such that the element $[\al]:= q^{k/2} \al$ is reflection invariant, i.e. $\omega ([\al])= [\al]$. As in Section \ref{sec-Muller}, for $\bn \in \Lambda$ let
\be 
C(\bn) := [\varkappa^{-1}(\bn)] \in \SMRY.
\label{e-CR}
\ee
By Theorem \ref{t-basisR} and Proposition \ref{p-kappaR}, the set $\{ C(\bn) \mid \bn \in \Lambda\}$ is a free $R$-basis of $\SMRY$.

\subsection{Filtration} For $k\in \BN$ let $F_k(\SMRY)$ be the $R$-submodule of $\SMRY$ spanned by all $\partial \Sigma$-tangle diagrams $D$
in general position with respect to the edges, as in the previous section, such that $\sum_{i=1}^r |D \cap c_i| \le k$. As in the previous sections, $(F_k(\SMRY))_{k=0}^\infty$ is an $\BN$-filtration of $\SMRY$, and it is easy to prove the following (see also \cite[Proposition 3.9]{BKL}).

\begin{lemma} \label{l-basisR} The set $B_k(\Sigma):=\{ C(\bn) \mid  \bn \in \Lambda, L_1(\bn) \le k \} $ is a free $R$-basis of $\ F_k(\SMRY)$.
\end{lemma}

\subsection{The face matrix} The face matrix $Q_\Delta: \Delta \times \Delta \to \BZ$ is defined by the same formula \eqref{eq.Q}, where the corners are the corners of the triangle faces. The 1-marked monogon faces do not contribute to $Q_\Delta$. Let $Q$ be the antisymmetric integer $r\times r$ matrix defined by $Q_{ij} = Q_\Delta(c_i, c_j)$. 

\subsection{Product of basis elements}  The following statement shows that Assumption \ref{as-C} is satisfied for $A= \SMRY$, with the above $\Lambda$, $Q$, and $C$.

\begin{theorem} \label{t-C-R}
    Suppose $\Sigma$ is triangulable, with an ideal triangulation $\Delta$. Let $\Lambda$, $C: \Lambda \to \SMRY$, the filtration $(F_k(\SMRY))_{k=0}^\infty$, and $Q$ be defined as above. 
    
    (a) For all $k\in \BN$ the set $\{ C(\bn) \mid  \bn \in \Lambda, L_1(\bn) \le k \} $ is a free $R$-basis of $F_k(\SMRY)$.

    (b) For all $\bn, \bm \in \Lambda$ we have
\be 
C(\bn) C(\bm) = q^{\frac12 \la \bn, \bm \ra_Q  } C(\bn + \bm) \mod F_{L_1(\bn+ \bm)-1}(\SMRY)   .
\label{e-C-R}
\ee
\end{theorem}
\begin{proof}
    (a) is Lemma \ref{l-basisR}.

    (b) Let
    \[ \tr: \SMRY \to \bT(Q)\]
    be the restriction to $\SMRY$ of the reduced quantum trace $\overline{\tr}_\Delta$ of \cite[Theorem 5.1]{BKL}, which is the composition of the quantum trace $\tr_\Delta$ of \cite[Theorem 5.2]{BKL} and the projection $\mathrm{pr}$ of \cite[Subsection 4.2]{BKL}. Here the target space of $\overline{\tr}_\Delta$ is the quantum torus associated to $Q_\Delta$, which is our $\bT(Q)$. Then $\tr$ is a reflection invariant $R$-algebra homomorphism, and it is compatible with the filtrations by \cite[Theorem 5.2]{BKL}. Let $\bn \in \Lambda$ with $L_1(\bn)=k$, and let $\al_\bn = \varkappa^{-1}(\bn) \in B(\Sigma)$. The top degree part of $\tr_\Delta(\al_\bn)$ is calculated in the proof of \cite[Lemma 5.9]{BKL}. It comes from the state which is positive at all the points of $\al_\bn \cap \Delta$, and for this state the contribution of each face of the triangulation is, up to a power of $q$ with integer exponent, a product of powers of the generators of the quantum torus of the face. Hence the top degree part of $\tr_\Delta(\al_\bn)$ is a power of $q$ with integer exponent times a product of monomials. As a product of monomials in a quantum torus is a power of $q^{1/2}$ times a normalized monomial, the top degree part of $\tr_\Delta(\al_\bn)$ is a power of $q^{1/2}$ times a normalized monomial, and the exponents of this monomial are those given in \cite[Lemma 5.9]{BKL}. Note that in \cite[Lemma 5.9]{BKL} the factor is stated to be a power of $q$ with integer exponent, which is not true in general. For example, if $\al$ is a positively ordered simple arc having both end points on the same boundary edge, then $\omega(\al) = q^{-1} \al$ by \cite[Lemma 6.1]{BKL}, and the reflection invariance of $\tr_\Delta$ implies that the factor is $q^{1/2}$. Compare \cite[Theorem 6.5]{LY22} for the case when there is no circle boundary component. Since all the states of $\al_\bn$ are positive, this monomial does not involve the extra variables of \cite{BKL} and hence is not changed by the projection $\mathrm{pr}$. It follows that 
    \be 
    \tr( \al_\bn) = q^{t(\bn)} [\bx^\bn] \mod F_{k-1}(\bT(Q)), \quad \text{where} \ t(\bn) \in \tfrac 12 \BZ.
    \label{e-tr-topR}
    \ee
    As in the proof of Theorem \ref{t-C-M}, from the reflection invariance we get
    \be 
    \tr( C(\bn)) = [\bx^\bn] \mod F_{k-1}(\bT(Q)).
    \label{e-tr-topR2}
    \ee
    Hence $\Gr(\tr)$ maps the free $R$-basis $\{ C(\bn) + F_{k-1}(\SMRY) \mid \bn \in \Lambda, L_1(\bn)=k\}$ of $\Gr_k(\SMRY)$ bijectively onto the free $R$-basis $\{ [\bx^\bn] \mid \bn \in \Lambda, L_1(\bn)=k\}$ of the degree $k$ part of $\XL$. Thus $\Gr(\tr)$ maps $\Gr(\SMRY)$ isomorphically onto $\XL$. By Remark \ref{r-f} we have \eqref{e-C-R}. 
\end{proof}

By Theorem \ref{t-C-R} we can apply Theorem \ref{t-pres} to get a presentation of 
the 
algebra $\SMRY$.

\section{Presentation for closed surfaces} \label{sec-closed}

In this section we give a presentation of the skein algebra of a closed surface. The ground ring is $R= \BZ[q^{\pm 1/2}]$. Throughout this section $S_g$ is a closed connected oriented surface of genus $g \ge 1$, $p\in S_g$ is a point, and $S_{g,1} = S_g \setminus \{p\}$. 
By Theorem \ref{t-C-skein} and Theorem \ref{t-pres} we have a presentation of $\mathscr{S}(S_{g,1})$. 
We do not consider the sphere $S_0$, since $\mathscr{S}(S_0)=R$ by Theorem \ref{t-basis}. 
To get a presentation of $\mathscr{S}(S_g)$ we 
describe the kernel of the natural map $\mathscr{S}(S_{g,1}) \to \mathscr{S}(S_g)$, 
by using a second puncture. In Subsection \ref{ss-RY} we treat the Roger-Yang skein algebra in the same way.

\subsection{Filling in a puncture} The embedding $S_{g,1} \embed S_g$ induces an $R$-algebra homomorphism 
\be 
\pi: \mathscr{S}(S_{g,1}) \to \mathscr{S}(S_g).
\ee

\begin{figure}[htbp]
    \centering
    \begin{tikzpicture}[scale=1]
        \begin{scope}[xshift=0cm]
            \fill[gray!25] (0,0) circle (1.1);
            \draw[skeinline] (-1.1,0) -- (1.1,0);
            \filldraw[fill=white] (0,0.45) circle (1.6pt) node[right=2pt] {$p$};
            \node at (0,-1.5) {$L$};
        \end{scope}
        \begin{scope}[xshift=3.6cm]
            \fill[gray!25] (0,0) circle (1.1);
            \draw[skeinline] (-1.1,0) .. controls (-0.6,0) and (-0.6,0.9) .. (0,0.9) .. controls (0.6,0.9) and (0.6,0) .. (1.1,0);
            \filldraw[fill=white] (0,0.45) circle (1.6pt) node[below=2pt] {$p$};
            \node at (0,-1.5) {$L'$};
        \end{scope}
    \end{tikzpicture}
    \caption{A slide pair $(L,L')$. 
    }
    \label{fig-slidepair}
\end{figure}
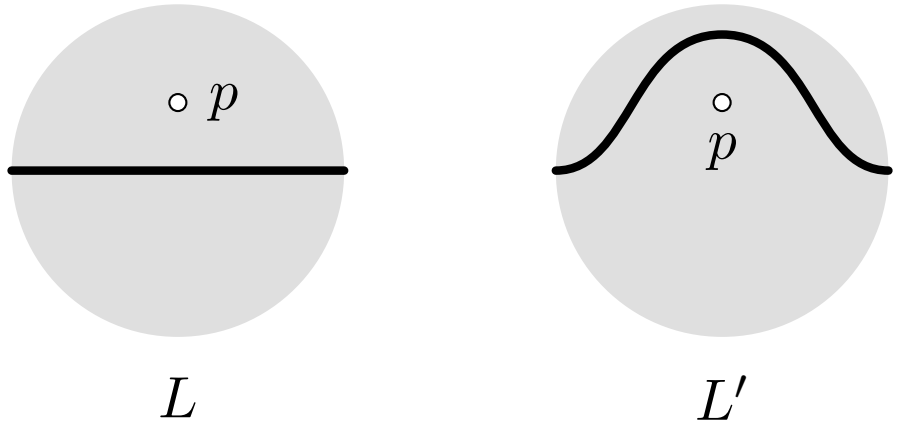

To describe the kernel of $\pi$ we use the following notion. A {\em slide pair} is a pair $(L,L')$ of link diagrams on $S_{g,1}$ for which there is a closed disk $E \subset S_g$, containing $p$ in its interior, such that $L$ and $L'$ are identical outside $E$, and inside $E$ they are as in Figure \ref{fig-slidepair}.

\begin{lemma}[See \cite{Przy99}] \label{l-kerpi}
    The homomorphism $\pi$ is surjective, and its kernel is the $R$-span of all the elements $L-L'$, where $(L,L')$ is a slide pair.
\end{lemma}

\subsection{A second puncture} Let $p'\in S_g$ be a point different from $p$, and $c\subset S_g$ be a simple arc connecting $p$ and $p'$. Let 
$\tilde S = S_g \setminus \{ p, p'\}.$
Then the interior of $c$ is an ideal arc of $\tilde S$, which we also denote by $c$. Fix a small closed disk $U \subset S_g$ which contains $c$ in its interior. 

The embedding $\tilde S \embed S_{g,1}= S_g \setminus \{p\}$ induces an $R$-algebra homomorphism
$$ \eta: \mathscr{S}(\tilde S) \to \mathscr{S}(S_{g,1}).$$
Similarly, the embedding $\tilde S \embed  S_g \setminus \{p'\}$ induces an $R$-algebra homomorphism
$$ \eta_{p'}: \mathscr{S}(\tilde S) \to \mathscr{S}(S_g \setminus \{p'\}).$$
Let $h: S_g \to S_g$ be a diffeomorphism which pushes $p'$ to $p$ along $c$. This means $h$ is the identity outside $U$, satisfies $h(p')=p$, and is the end of an isotopy of $S_g$, starting at the identity, which is the identity outside $U$ and moves the point $p'$ along $c$ to $p$. Then $h$ restricts to a diffeomorphism from $S_g \setminus \{p'\}$ onto $S_g \setminus \{p\}= S_{g,1}$, which induces an $R$-algebra isomorphism $h_*: \mathscr{S}(S_g \setminus \{p'\}) \to \mathscr{S}(S_{g,1})$. Let
$$ \eta' = h_* \circ \eta_{p'}:  \mathscr{S}(\tilde S) \to \mathscr{S}(S_{g,1}), $$
which is an $R$-algebra homomorphism. Define the $R$-linear map
\be 
d: \mathscr{S}(\tilde S) \to \mathscr{S}(S_{g,1}), \quad d(v) = \eta(v) - \eta'(v).
\label{e-d}
\ee

\begin{figure}[htbp]
    \centering
    \begin{tikzpicture}[scale=1]
        \begin{scope}[xshift=0cm]
            \fill[gray!25] (0,0) circle (1.1);
            \draw[dashed] (0,0.45) -- (0,-0.45);
            \draw[skeinline] (-1.1,0) -- (1.1,0);
            \filldraw[fill=white] (0,0.45) circle (1.6pt) node[right=2pt] {$p$};
            \filldraw[fill=white] (0,-0.45) circle (1.6pt) node[right=2pt] {$p'$};
            \node at (0,-1.5) {$\al$};
        \end{scope}
        \begin{scope}[xshift=3.6cm]
            \fill[gray!25] (0,0) circle (1.1);
            \draw[skeinline] (-1.1,0) -- (1.1,0);
            \filldraw[fill=white] (0,0.45) circle (1.6pt) node[right=2pt] {$p$};
            \node at (0,-1.5) {$\eta(\al)$};
        \end{scope}
        \begin{scope}[xshift=7.2cm]
            \fill[gray!25] (0,0) circle (1.1);
            \draw[skeinline] (-1.1,0) .. controls (-0.6,0) and (-0.6,0.9) .. (0,0.9) .. controls (0.6,0.9) and (0.6,0) .. (1.1,0);
            \filldraw[fill=white] (0,0.45) circle (1.6pt) node[below=2pt] {$p$};
            \node at (0,-1.5) {$\eta'(\al)$};
        \end{scope}
    \end{tikzpicture}
    \caption{The disk $U$, with the arc $c$ dashed. Left: the diagram $\al$ on $\tilde S$. Middle and right: the diagrams $\eta(\al)$ and $\eta'(\al)$ on $S_{g,1}$, which form a slide pair with $E=U$.}
    \label{fig-slide}
\end{figure}
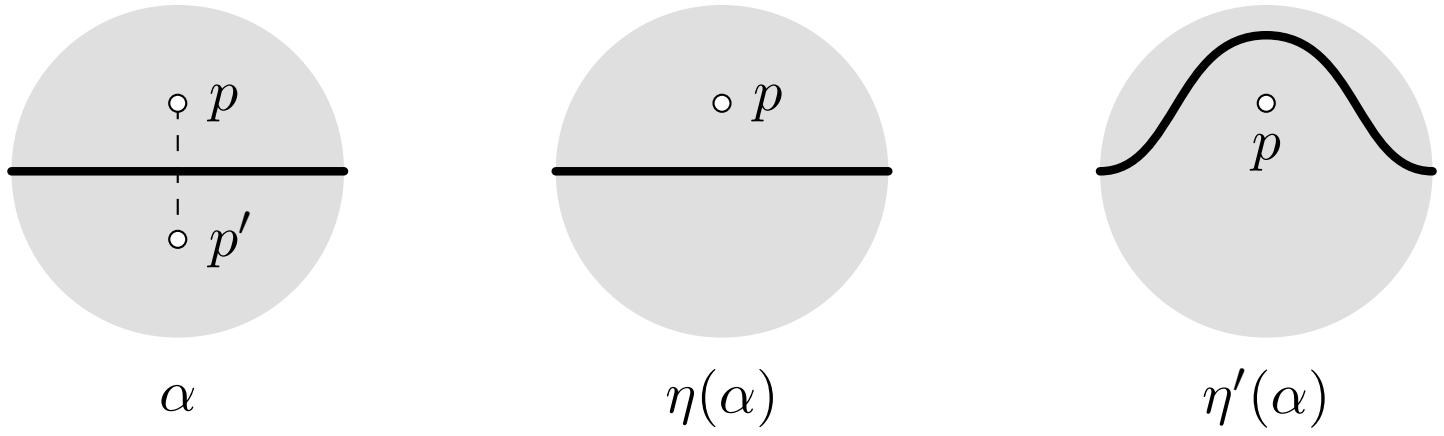

Suppose $\al$ is a link diagram on $\tilde S$ such that $\al \cap U$ is one arc which has no crossing and intersects $c$ transversally at exactly one point. Then $\eta(\al)$ is $\al$, considered as a link diagram on $S_{g,1}$, while $\eta'(\al)$ is obtained from $\al$ by sliding the arc $\al \cap U$ over $p$, see Figure \ref{fig-slide}. In other words, $(\eta(\al), \eta'(\al))$ is a slide pair, with $E=U$.

Let $\mathscr{S}_0 \subset \mathscr{S}(\tilde S)$ be the $R$-span of all link diagrams on $\tilde S$ which are disjoint from $c$, and $\mathscr{S}_1 \subset \mathscr{S}(\tilde S)$ be the $R$-span of all link diagrams on $\tilde S$ which intersect $c$ transversally at exactly one point, which is not a crossing of the diagram. Clearly $\mathscr{S}_0$ is an $R$-subalgebra of $\mathscr{S}(\tilde S)$, and $\mathscr{S}_0\,  \mathscr{S}_1 \subset \mathscr{S}_1$.

\begin{lemma} \label{l-d}
    (a) For $w\in \mathscr{S}_0$ we have $\eta(w) = \eta'(w)$. Moreover $\eta(\mathscr{S}_0) = \mathscr{S}(S_{g,1})$.

    (b) For $w\in \mathscr{S}_0$ and $v\in \mathscr{S}(\tilde S)$ we have 
    \be 
    d(wv) = \eta(w)\,  d(v), \quad d(vw) = d(v) \, \eta(w).
    \label{e-dlin}
    \ee

    (c) The kernel of $\pi: \mathscr{S}(S_{g,1}) \to \mathscr{S}(S_g)$ is equal to $d(\mathscr{S}_1)$.
\end{lemma}
\begin{proof}
    (a) Suppose $w$ is a link diagram on $\tilde S$ disjoint from $c$. After an isotopy of $\tilde S$ we can assume that $w$ is disjoint from $U$. Then $h(w)=w$. Hence both $\eta(w)$ and $\eta'(w)$ are equal to $w$, considered as a link diagram on $S_{g,1}$. Every link diagram on $S_{g,1}$ can be isotoped in $S_{g,1}$ to a diagram disjoint from $U$. Hence $\eta(\mathscr{S}_0) = \mathscr{S}(S_{g,1})$.

    (b) Since $\eta$ and $\eta'$ are algebra homomorphisms, from (a) we have 
    $$d(wv) = \eta(w) \eta(v) - \eta'(w) \eta'(v) = \eta(w) (\eta(v) - \eta'(v)) = \eta(w)\,  d(v).$$
    The proof of the second identity is similar.

    (c) First we show that $d(\mathscr{S}(\tilde S)) \subset \ker \pi$. The composition $\pi \circ \eta$ is the homomorphism $\iota: \mathscr{S}(\tilde S) \to \mathscr{S}(S_g)$ induced by the embedding $\tilde S \embed S_g$. Let $\pi_{p'}:  \mathscr{S}(S_g \setminus \{p'\}) \to \mathscr{S}(S_g)$ be the homomorphism induced by the embedding $S_g \setminus \{p'\}  \embed S_g$. Since $h: S_g \to S_g$ is isotopic to the identity, it induces the identity map on $\mathscr{S}(S_g)$. Hence $\pi \circ h_* = \pi_{p'}$, and 
    $$ \pi \circ \eta' = \pi \circ h_* \circ \eta_{p'} = \pi_{p'} \circ \eta_{p'} = \iota = \pi \circ \eta.$$
    It follows that $\pi \circ d=0$.

    By Lemma \ref{l-kerpi} it remains to show that if $(L,L')$ is a slide pair, then $L-L' \in d(\mathscr{S}_1)$. Let $E$ be the disk of the slide pair $(L,L')$. Fix an arc $a$ properly embedded in $U$ which intersects $c$ transversally at exactly one point. There is a diffeomorphism $\psi: S_g \to S_g$, isotopic to the identity by an isotopy fixing $p$, such that $\psi(E)=U$ and $\psi(L \cap E)=a$. Then $\al:= \psi(L)$ is a link diagram on $\tilde S$ such that $\al \cap U=a$. In particular $\al \in \mathscr{S}_1$. The pairs $(\psi(L), \psi(L'))$ and $(\eta(\al), \eta'(\al))$ are slide pairs with the same disk $U$ and the same first component $\psi(L) = \eta(\al)$. It follows that $\psi(L')$ and $\eta'(\al)$ are isotopic in $S_{g,1}$. As $\psi$ is isotopic to the identity by an isotopy fixing $p$, in $\mathscr{S}(S_{g,1})$ we have 
    \[ L - L' = \psi(L) - \psi(L') = \eta(\al) - \eta'(\al) = d(\al) \in d(\mathscr{S}_1). \qedhere \]
\end{proof}

\subsection{Generators of $\mathscr{S}_1$} 
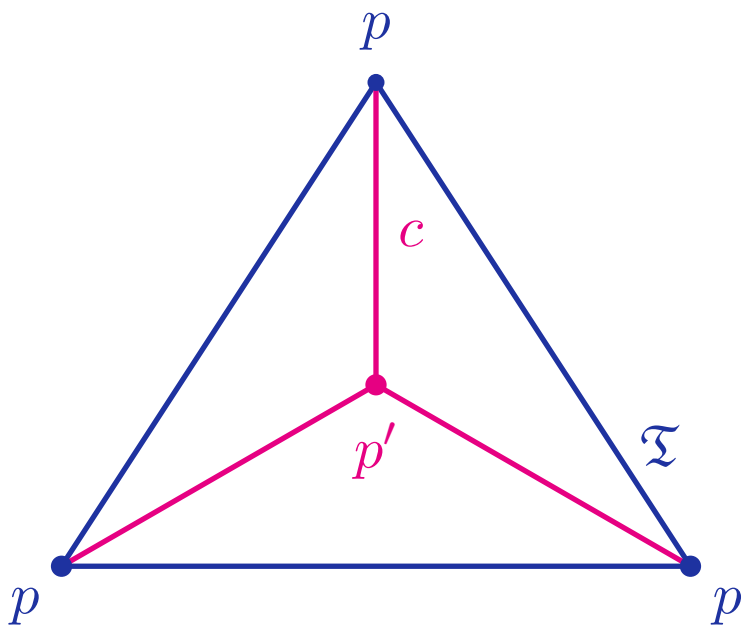
\begin{figure}[htbp]
\centering
\begin{tikzpicture}[line width=1pt, scale=0.8]
  \definecolor{myblue}{RGB}{30, 50, 160}
  \definecolor{mymagenta}{RGB}{230, 0, 130}
  \coordinate (P_top) at (0, 3);
  \coordinate (P_left) at (-2.6, -1);
  \coordinate (P_right) at (2.6, -1);
  \coordinate (Q) at (0,0.5);
  \draw[myblue] (P_top) -- (P_left) -- (P_right) -- cycle;
  \draw[mymagenta] (P_top) -- (Q) node[midway, right] {$c$};
  \draw[mymagenta] (P_left) -- (Q);
  \draw[mymagenta] (P_right) -- (Q);
  \fill[myblue] (P_top) circle (2pt) node[above=2pt] {$p$};
  \fill[myblue] (P_left) circle (2.5pt) node[below left] {$p$};
  \fill[myblue] (P_right) circle (2.5pt) node[below right] {$p$};
  \fill[mymagenta] (Q) circle (2.5pt) node[below=3pt] {$p'$};
  \node[myblue, right] at (2, 0) {$\mathfrak{T}$};
\end{tikzpicture}
\caption{The face $\mathfrak{T}$ of $\Delta$ and the three new edges of $\tilde \Delta$.}
\label{fig-tri}
\end{figure}

Note that $\tilde S$ is triangulable. Choose an ideal triangulation $\tilde \Delta$ of $\tilde S$ which contains $c$ as an edge. For example, if $\Delta$ is an ideal triangulation of $S_{g,1}$ and $p'$ is in the interior of a face $\mathfrak{T}$ of $\Delta$, then we can obtain $\tilde \Delta$ from $\Delta$ by adding three edges connecting $p'$ to the three ideal vertices of $\mathfrak{T}$, and let $c$ be one of these three edges, see Figure \ref{fig-tri}.

We use the notations of Section \ref{sec-KB} for the surface $\tilde S$ and the triangulation $\tilde \Delta$. Thus we have the basis $B(\tilde S)$ of $\mathscr{S}(\tilde S)$, the monoid $\tilde \Lambda = \Lambda(\tilde S, \tilde \Delta)$, the bijection $\varkappa: B(\tilde S) \to \tilde \Lambda$, the basis elements $C(\bn)= \varkappa^{-1}(\bn)$ for $\bn \in \tilde \Lambda$, and the filtration $(F_k(\mathscr{S}(\tilde S)))_{k=0}^\infty$.

For $j=0,1$ let $B_j = \{ \al \in B(\tilde S) \mid I(\al, c) = j\}$. In other words, $B_j$ is the set of all $C(\bn)$ with $\bn \in \tilde \Lambda$ and $\bn(c)=j$.

\begin{lemma} \label{l-B01}
    For $j=0,1$ the set $B_j$ is a free $R$-basis of $\mathscr{S}_j$.
\end{lemma}
\begin{proof}
    Clearly $B_j \subset \mathscr{S}_j$, and $B_j$ is $R$-linearly independent as it is a subset of the basis $B(\tilde S)$. Suppose $D$ is a link diagram on $\tilde S$ which intersects $c$ transversally at exactly $j$ points, none of which is a crossing of $D$. Using the skein relations \eqref{e-skein} and \eqref{e-loop} we present $D$ as an $R$-linear combination of simple diagrams $\al$, each of which intersects $c$ at no more than $j$ points. Hence $I(\al,c) \le j$. If $j=0$ then $\al \in B_0$. Assume $j=1$. The number of intersection points of a crossingless link diagram with the ideal arc $c$, modulo 2, does not change under isotopies of the diagram, nor under the removal of a trivial component. Hence $I(\al,c)$ is odd, which implies $I(\al,c)=1$ and $\al \in B_1$.
\end{proof}

Let $\{ \beta_1, \dots, \beta_m\}$ be the set of all elements $\beta$ of the Hilbert basis of $\tilde \Lambda$ such that $\beta(c)=1$, and $\{ \delta_1, \dots, \delta_n\}$ be the set of all elements $\delta$ of the Hilbert basis of $\tilde \Lambda$ such that $\delta(c)=0$. Let
\be 
v_j = C(\beta_j) \in B_1, \quad w_i = C(\delta_i) \in B_0.
\ee

\begin{lemma} \label{l-S1}
    Every element of $\mathscr{S}_1$ is an $R$-linear combination of elements of the form $w_{i_1} w_{i_2} \dots w_{i_l} v_j$, where $l \ge 0$, $1\le i_1, \dots, i_l \le n$, and $1 \le j \le m$.
\end{lemma}
\begin{proof}
    By Lemma \ref{l-B01} and Lemma \ref{l-basis}, for $k\in \BN$ the set of all $C(\bn)$, with $\bn \in \tilde \Lambda$, $\bn(c)=1$ and $L_1(\bn) \le k$, is a free $R$-basis of $\mathscr{S}_1 \cap F_k(\mathscr{S}(\tilde S))$. We prove by induction on $k$ that every element of $\mathscr{S}_1 \cap F_k(\mathscr{S}(\tilde S))$ is an $R$-linear combination of elements of the form $w_{i_1} \dots w_{i_l} v_j$. For $k=0$ the statement is trivial since $\mathscr{S}_1 \cap F_0(\mathscr{S}(\tilde S))= \{0\}$.

    Suppose $\bn \in \tilde \Lambda$, with $\bn(c)=1$ and $L_1(\bn) = k$. It is enough to prove the statement for $C(\bn)$. As $\bn$ is a sum of elements of the Hilbert basis of $\tilde \Lambda$ and $\bn(c)=1$, we have
    $ \bn = \delta_{i_1} + \dots + \delta_{i_l} + \beta_j $
    for certain indices $i_1, \dots, i_l$ and $j$. By Theorem \ref{t-C-skein}(b) there is $\nu\in \frac 12 \BZ$ such that
    $$ w_{i_1} \dots w_{i_l} v_j = q^\nu\,  C(\bn) + y, \quad \text{where} \ y \in F_{k-1}(\mathscr{S}(\tilde S)).$$
    Since $w_{i_1} \dots w_{i_l} v_j \in \mathscr{S}_1$ and $C(\bn) \in \mathscr{S}_1$, we have $y \in \mathscr{S}_1 \cap F_{k-1}(\mathscr{S}(\tilde S))$. By the induction hypothesis $y$ is an $R$-linear combination of elements of the required form. Hence so is $C(\bn) = q^{-\nu} ( w_{i_1} \dots w_{i_l} v_j - y)$.
\end{proof}

\subsection{Presentation of $\mathscr{S}(S_g)$}

\begin{theorem} \label{t-kerpi}
    The kernel of the homomorphism $\pi: \mathscr{S}(S_{g,1}) \to \mathscr{S}(S_g)$ is the left ideal of $\mathscr{S}(S_{g,1})$ generated by $d(v_1), \dots, d(v_m)$. It is also the two-sided ideal generated by $d(v_1), \dots, d(v_m)$. Consequently
    \be 
    \mathscr{S}(S_g) \cong \mathscr{S}(S_{g,1}) / ( d(v_1), \dots, d(v_m)).
    \ee
\end{theorem}
\begin{proof}
    Let $I$ be the left ideal of $\mathscr{S}(S_{g,1})$ generated by $d(v_1), \dots, d(v_m)$. By Lemma \ref{l-d}(c) we have $\ker \pi= d(\mathscr{S}_1)$. As $v_j \in \mathscr{S}_1$ we have $d(v_j) \in \ker \pi$. Since $\ker \pi$ is a two-sided ideal, we have $I \subset \ker \pi$, and the two-sided ideal generated by $d(v_1), \dots, d(v_m)$ is also a subset of $\ker \pi$. On the other hand, by Lemma \ref{l-S1} every element of $\mathscr{S}_1$ is an $R$-linear combination of elements of the form $w_{i_1} \dots w_{i_l} v_j$, and by \eqref{e-dlin}
    $$ d( w_{i_1} \dots w_{i_l} v_j) = \eta(w_{i_1} \dots w_{i_l}) \, d(v_j) \in I.$$
    Hence $\ker \pi = d(\mathscr{S}_1) \subset I$. The last statement follows since $\pi$ is surjective.
\end{proof}

\brem  After an isotopy of $\tilde S$ we can assume that $v_j \cap U$ is one arc which intersects $c$ transversally at exactly one point. By the description of $\eta$ and $\eta'$ before Lemma \ref{l-d}, we then have $d(v_j) = v_j - v_j'$, where $v_j$ is considered as a link diagram on $S_{g,1}$ and $v_j'$ is obtained from $v_j$ by sliding the strand of $v_j$ intersecting $c$ over the puncture $p$. Note that $v_j$ and $v_j'$, as diagrams on $S_{g,1}$, might have trivial components, and hence are not necessarily simple. For example, if $v_j$ is the loop around $p'$, which is the case when $\tilde \Delta$ is the triangulation of Figure \ref{fig-tri}, then on $S_{g,1}$ the diagram $v_j$ is a trivial loop, $v_j'$ is the loop $\partial_p$ around $p$, and $d(v_j) = -q^2 - q^{-2} - \partial_p$.
\erem

Combining Theorem \ref{t-kerpi} with Theorem \ref{t-pres} we get a presentation of $\mathscr{S}(S_g)$. Let $\Delta$ be an ideal triangulation of $S_{g,1}$. By Theorem \ref{t-C-skein} we can apply Theorem \ref{t-pres} to $A=\mathscr{S}(S_{g,1})$. Let $a_1, \dots, a_s$, the polynomials $F_{ij}, G_k$, and the ideal $\hat J$ of $R\la b_1, \dots, b_s\ra$ be as in Theorem \ref{t-pres}, so that $\mathscr{S}(S_{g,1}) = R\la b_1, \dots, b_s\ra/\hat J$, where $b_i$ corresponds to $a_i$. By Lemma \ref{l-poly}, for each $j=1, \dots, m$ there is a polynomial $D_j \in R\la b_1, \dots, b_s\ra$ such that 
$$ d(v_j) = D_j(a_1, \dots, a_s).$$

\begin{theorem} \label{t-closed}
    With the above notations, the $R$-algebra $\mathscr{S}(S_g)$ has the presentation
    \be 
    \mathscr{S}(S_g) = R\la b_1, \dots, b_s\ra/ J',
    \ee
    where $J'$ is the two-sided ideal generated by $\hat J$ and $D_1, \dots, D_m$. In other words, $J'$ is generated by $b_i b_j - q^{P_{ij} } b_j b_i - F_{ij} (b_1, \dots, b_s)$ for $1 \le i < j \le s$, $[\bb^{\bu _k}] - [\bb^{\bv_k}] -G_k(b_1, \dots, b_s)$ for $1 \le k \le t$, and $D_j(b_1, \dots, b_s)$ for $1\le j \le m$.
\end{theorem}
\begin{proof}
    This follows from Theorem \ref{t-pres} and Theorem \ref{t-kerpi}.
\end{proof}

\brem As in Remark \ref{r-Zq}, the presentation of Theorem \ref{t-closed} is defined over $R_0 = \BZ[q^{\pm 1}]$ and is a presentation of the Kauffman bracket skein algebra of $S_g$ over $R_0$. Indeed, choose $F_{ij}$ and $G_k$ in $R_0\la b_1, \dots, b_s\ra$ as in Remark \ref{r-Zq}. Each $d(v_j)$ is the difference of two link diagrams on $S_{g,1}$, hence it is in the $R_0$-span of $B(S_{g,1})$, and by the proof of Lemma \ref{l-poly} the polynomial $D_j$ can be chosen in $R_0\la b_1, \dots, b_s\ra$. Then $J'$ is the direct sum of $J'_0$ and $q^{1/2} J'_0$, where $J'_0$ is the two-sided ideal of $R_0\la b_1, \dots, b_s\ra$ generated by the same elements, and the argument of Remark \ref{r-Zq} applies.
\erem

\subsection{The Roger-Yang skein algebra} \label{ss-RY}
\def\SRY#1{\mathscr{S}^{MRY}(#1)}
The Muller-Roger-Yang skein algebra of a surface without punctures can be treated in the same way. Let $\Sigma$ be a compact connected oriented surface with non-empty boundary, considered as a surface of Section \ref{sec-MRY} with $\mathcal{P}=\emptyset$. Thus all the boundary components of $\Sigma$ are circle boundary components, and $\SRY{\Sigma}$ is, up to a change of the ground ring, the Roger-Yang skein algebra of \cite{RY14}, where the circle boundary components are the marked points of \cite{RY14}. The surface $\Sigma$ does not have an ideal arc, hence it is not triangulable and the results of Section \ref{sec-MRY} do not apply to it directly. If $\Sigma$ is a disk, then the only simple diagram is the empty one, and $\SRY{\Sigma}=R$ by Theorem \ref{t-basisR}. We assume that $\Sigma$ is not a disk.

Let $p, p'$ be two different points in the interior of $\Sigma$, let $c$ be a simple arc in the interior of $\Sigma$ connecting $p$ and $p'$, and let $U$ be a small closed disk in the interior of $\Sigma$ which contains $c$ in its interior. Let
\[ \Sigma_p = \Sigma \setminus \{p\}, \qquad \tilde \Sigma= \Sigma \setminus \{p,p'\}.\]
Both $\Sigma_p$ and $\tilde \Sigma$ are triangulable in the sense of Section \ref{sec-MRY}; for $\Sigma_p$ we use the assumption that $\Sigma$ is not a disk. The embedding $\Sigma_p \embed \Sigma$ induces an $R$-algebra homomorphism
\[ \pi: \SRY{\Sigma_p} \to \SRY{\Sigma}.\]
The $R$-algebra homomorphisms $\eta, \eta': \SRY{\tilde \Sigma} \to \SRY{\Sigma_p}$ and the $R$-linear map $d= \eta - \eta'$ are defined as in \eqref{e-d}.

Choose an ideal triangulation $\tilde \Delta$ of $\tilde \Sigma$ which contains $c$ as an edge. We use the notations of Section \ref{sec-MRY} for $\tilde \Sigma$ and $\tilde \Delta$; in particular $\tilde \Lambda = \Lambda(\tilde \Sigma, \tilde \Delta)$. Let $\{\beta_1, \dots, \beta_m\}$ be the set of all elements $\beta$ of the Hilbert basis of $\tilde \Lambda$ such that $\beta(c)=1$, and let $v_j = C(\beta_j) \in \SRY{\tilde \Sigma}$.

\begin{theorem} \label{t-RY}
The kernel of $\pi$ is the left ideal of $\SRY{\Sigma_p}$ generated by $d(v_1), \dots, d(v_m)$, and it is also the two-sided ideal generated by these elements. Consequently
\[ \SRY{\Sigma} \cong \SRY{\Sigma_p} / ( d(v_1), \dots, d(v_m)),\]
and a presentation of $\SRY{\Sigma}$ is obtained from the presentation of $\SRY{\Sigma_p}$ given by Theorems \ref{t-pres} and \ref{t-C-R} by adding $m$ relations, which express that $d(v_1), \dots, d(v_m)$, written as polynomials in the generators by Lemma \ref{l-poly}, are equal to $0$.
\end{theorem}
\begin{proof}
The proof is the same as for $S_g$, with the following changes.

A slide pair is now a pair of $\partial \Sigma_p$-tangle diagrams on $\Sigma_p$ which have the same height order, are identical outside a disk $E$ in the interior of $\Sigma$, and inside $E$ are as in Figure \ref{fig-slidepair}. Lemma \ref{l-kerpi} holds in this setting: each of the relations \eqref{e-skeinR}--\eqref{e-RYloop} takes place in a ball, or in a neighborhood of a circle boundary component, which can be moved off the line $\{p\} \times (0,1)$.

Let $\mathscr{S}_0$, respectively $\mathscr{S}_1$, be the $R$-span in $\SRY{\tilde \Sigma}$ of all $\partial \tilde \Sigma$-tangle diagrams which are disjoint from $c$, respectively intersect $c$ transversally at exactly one point, which is not a crossing. Lemma \ref{l-d} and its proof are unchanged.

For $j=0,1$ let $B_j$ be the set of all $C(\bn)$ with $\bn \in \tilde \Lambda$ and $\bn(c)=j$. Then $B_j$ is a free $R$-basis of $\mathscr{S}_j$. The proof is the same as that of Lemma \ref{l-B01}: a diagram intersecting $c$ at $j \le 1$ points is presented as an $R$-linear combination of simple diagrams by the relations \eqref{e-skeinR}, \eqref{e-RYarcs}, and \eqref{e-RYloop}, where the last two are used in a neighborhood of $\partial \Sigma$, which is disjoint from $c$; none of them increases the number of intersection points with $c$. The number of intersection points of a diagram without crossing with $c$, modulo $2$, does not change under isotopies, nor under the removal of a trivial or a peripheral component, since $c$ connects two different punctures and is disjoint from $\partial \Sigma$.

The analog of Lemma \ref{l-S1} is proved in the same way, using Lemma \ref{l-basisR} and Theorem \ref{t-C-R}(b) instead of Lemma \ref{l-basis} and Theorem \ref{t-C-skein}(b). The proof of Theorem \ref{t-kerpi} then applies without changes.
\end{proof}
\section{The $SL_3$-skein algebra} \label{sec-SL3}

\def\Sp{\mathscr{S}^{SL_3}(\Sigma)}
\def\hq{\hat q}
\def\vD{\vec{\Delta}}

In this section we treat the $SL_3$-skein algebra $\Sp$ of a surface $\Sigma$ without boundary. The exposition is parallel to that of Section \ref{sec-KB}, and is based on \cite{FS22,DS24} and \cite[Section 15]{LY23}.

\subsection{The ground ring} \label{ss-ring3} 
In order to have the same $q$ as in \cite{LS24,LY23}, in this section the ground ring is
$
R=\BZ[\hq^{\,\pm 1}],
$
with $ \hq := q^{1/18}$.
\space
We use the results of Section \ref{sec-alg} where $q^{1/2}$   is replaced  by $\hq$.
 Explicitly, for an antisymmetric integer $r\times r$ matrix $Q$ the quantum torus is
\be
\bT(Q) = R\la x_i^{\pm 1}, i=1, \dots, r \ra / ( x_i x_j = \hq^{\, 2 Q_{ij}} x_j x_i).
\ee
The normalized monomials and their products are given by
\be
[\bx^\bn] = \hq^{\, -\sum_{i<j} Q_{ij} n_i n_j} x_1^{n_1} \dots x_r^{n_r}, \qquad [\bx^\bn] [\bx^\bm] = \hq^{\, \la \bn, \bm \ra_Q} [\bx^{\bn + \bm}].
\label{e-prodSL3}
\ee
Equation  (\ref{as-C2}) of Assumption \ref{as-C} becomes
\be
C(\bn) C(\bm) = \hq^{\, \la \bn, \bm \ra_Q  } C(\bn + \bm) \mod F_{L_1(\bn+ \bm)-1}(A).
\label{e-C-hq}
\ee
With this convention $\bT(Q)$ is the quantum torus associated to $Q$ in \cite{LY23}, and $[\bx^\bn]$ is the Weyl normalized monomial of \cite{LY23}. The filtration of $\bT(Q)$ and the notions of Section \ref{sec-alg} not involving $q$ are unchanged.

\subsection{$3$-webs} Let $\overline{\Sigma}$ be a closed connected oriented surface, $\mathcal{P} \subset \overline{\Sigma}$ be a finite set of punctures, and $\Sigma= \overline{\Sigma} \setminus \mathcal{P}$, as in Subsection \ref{ss-defKB}. In this subsection and the next two subsections we allow $\mathcal{P}= \emptyset$.

A {\em $3$-web} over $\Sigma$ is a subset $\al \subset \Sigma \times (0,1)$ each connected component of which is either an oriented circle or a finite directed graph, such that
\begin{enumerate}
\item every vertex is $3$-valent, and is a sink or a source,
\item each edge of the graph is a smooth embedding of the closed interval $[0,1]$ into $\Sigma \times (0,1)$,
\item $\al$ is equipped with a {\em framing}, which is a continuous non-vanishing vector field transverse to $\al$; in particular, the framing at a vertex is transverse to all the edges incident to it, and
\item the set of half-edges at every vertex is cyclically ordered.
\end{enumerate}
The empty set is considered as a $3$-web. $3$-webs are considered up to isotopy.

Every $3$-web is isotopic to one whose framing is vertical everywhere, which is in general position with respect to the projection $\Sigma \times (0,1) \to \Sigma$, and for which at every vertex the cyclic order of the half-edges, after the projection, is counterclockwise. The image of such a $3$-web under the projection, together with the over/under-crossing information at every double point, is a {\em $3$-web diagram}. $3$-web diagrams are considered up to isotopy of $\Sigma$.

\tikzset{wline/.style={very thick, line cap=round},
    wedge/.style={very thick, line cap=round, postaction={decorate}, decoration={markings, mark=at position #1 with {\arrow{stealth}}}},
    wedge/.default=0.62}
\newcommand{\webbox}[1]{\begin{tikzpicture}[baseline={(0,-0.1)}]
    \fill[gray!25] (-0.6,-0.6) rectangle (0.6,0.6);
    \clip (-0.6,-0.6) rectangle (0.6,0.6);
    #1
\end{tikzpicture}}
\def\FSempty{\webbox{}}
\def\FScircle{\webbox{\draw[wline] (0,0) circle (0.36);}}
\def\FSbigon{\webbox{\draw[wedge=0.75] (-0.6,0) -- (-0.3,0); \draw[wedge] (0.3,0) to[out=120,in=60] (-0.3,0); \draw[wedge] (0.3,0) to[out=-120,in=-60] (-0.3,0); \draw[wedge=0.85] (0.3,0) -- (0.6,0);}}
\def\FSline{\webbox{\draw[wedge] (-0.6,0) -- (0.6,0);}}
\def\FSsquare{\webbox{\draw[wedge] (-0.25,0.25) -- (0.25,0.25); \draw[wedge] (-0.25,0.25) -- (-0.25,-0.25); \draw[wedge] (0.25,-0.25) -- (0.25,0.25); \draw[wedge] (0.25,-0.25) -- (-0.25,-0.25);
    \draw[wedge] (-0.25,0.25) -- (-0.6,0.6); \draw[wedge] (0.6,0.6) -- (0.25,0.25); \draw[wedge] (0.25,-0.25) -- (0.6,-0.6); \draw[wedge] (-0.6,-0.6) -- (-0.25,-0.25);}}
\def\FSsqa{\webbox{\draw[wedge] (-0.6,-0.6) to[out=45,in=-45] (-0.6,0.6); \draw[wedge] (0.6,0.6) to[out=-135,in=135] (0.6,-0.6);}}
\def\FSsqb{\webbox{\draw[wedge] (0.6,0.6) to[out=-135,in=-45] (-0.6,0.6); \draw[wedge] (-0.6,-0.6) to[out=45,in=135] (0.6,-0.6);}}
\def\FScrossp{\webbox{\draw[wedge=0.9] (-0.6,0.6) -- (0.6,-0.6); \draw[gray!25, line width=6pt] (0.3,0.3) -- (-0.3,-0.3); \draw[wedge=0.9] (0.6,0.6) -- (-0.6,-0.6);}}
\def\FScrossm{\webbox{\draw[wedge=0.9] (0.6,0.6) -- (-0.6,-0.6); \draw[gray!25, line width=6pt] (-0.3,0.3) -- (0.3,-0.3); \draw[wedge=0.9] (-0.6,0.6) -- (0.6,-0.6);}}
\def\FSH{\webbox{\draw[wedge] (-0.6,0.6) -- (0,0.22); \draw[wedge] (0.6,0.6) -- (0,0.22); \draw[wedge=0.7] (0,-0.22) -- (0,0.22); \draw[wedge=0.7] (0,-0.22) -- (-0.6,-0.6); \draw[wedge=0.7] (0,-0.22) -- (0.6,-0.6);}}
\def\FSsmooth{\webbox{\draw[wedge] (-0.6,0.6) to[out=-45,in=45] (-0.6,-0.6); \draw[wedge] (0.6,0.6) to[out=-135,in=135] (0.6,-0.6);}}

\subsection{The $SL_3$-skein algebra: definition} \label{ss-defSL3}
The {\em $SL_3$-skein algebra} $\Sp$ is the $R$-module freely spanned by the isotopy classes of $3$-webs over $\Sigma$ modulo the following relations:












\begin{align}
\FScircle &= (q^2+1+q^{-2})\; \FSempty\, , & \FSbigon &= -(q+q^{-1})\; \FSline \label{e-FS1}\\
\FSsquare &= \FSsqa + \FSsqb \label{e-FS2}\\
\FScrossp &= q^{-1/3}\; \FSH + q^{2/3}\; \FSsmooth\, , & \FScrossm &= q^{1/3}\; \FSH + q^{-2/3}\; \FSsmooth \label{e-FS3}
\end{align}
Here in each relation the diagrams represent $3$-webs which are identical outside a small ball, in which they are as shown, and in \eqref{e-FS1} the circle can have either orientation. Recall that $q= \hq^{\,18}$, so that $q^{1/3} = \hq^{\,6}$. The product $\al \beta$ of two $3$-webs is the result of stacking $\al$ above $\beta$. With this product $\Sp$ is an associative $R$-algebra, whose unit is the empty $3$-web.

The relations \eqref{e-FS1}--\eqref{e-FS3} are the relations (1)--(3) of \cite{FS22}, where $\Sp$ is called the $SU_3$-skein algebra. By \cite[Subsections 11.3 and 11.4]{LS24} the algebra $\Sp$ is identified with the $SL_3$-skein algebra of \cite{LS24}, which for a surface without boundary has no states.

\subsection{Basis}
The relations \eqref{e-FS1}--\eqref{e-FS3} can be used to simplify $3$-web diagrams, by replacing the left hand sides by the corresponding right hand sides. A $3$-web diagram is {\em non-elliptic} if this simplifying procedure does not apply to it, i.e. no part of it is the left hand side of one of the identities in \eqref{e-FS1}--\eqref{e-FS3}. Thus a non-elliptic $3$-web diagram has no crossing, no component which is a circle bounding a disk in $\Sigma$, and no face which is a disk bounded by two or four edges. Non-elliptic $3$-web diagrams span $\Sp$. Two non-elliptic $3$-web diagrams which are not isotopic in $\Sigma$ might define isotopic $3$-webs; for example, two parallel loops with opposite orientations can be exchanged by an isotopy in $\Sigma \times (0,1)$.

Let $B(\Sigma)$ be the set of all isotopy classes of $3$-webs which are represented by non-elliptic $3$-web diagrams. For each element of $B(\Sigma)$ we fix a non-elliptic diagram representing it.

\begin{theorem}[\cite{FS22}] \label{t-basisSL3}
The set $B(\Sigma)$ is a free $R$-basis of $\Sp$.
\end{theorem}

\subsection{Ideal triangulation and canonical position} From now on, until Subsection \ref{ss-SL3closed}, we assume that $|\mathcal{P}| >0$, i.e. $\Sigma$ is a punctured surface. Recall that $\Sigma$ is triangulable if it is not the sphere with one or two punctures. The $SL_3$-skein algebras of these two surfaces are easy to calculate: $\Sp=R$ for the sphere with one puncture, and $\Sp$ is the polynomial algebra $R[x,y]$, where $x$ and $y$ are the non-trivial simple loop with its two orientations, for the sphere with two punctures. From now on we assume that $\Sigma$ is triangulable. Let $\Delta=\{c_1, \dots, c_r\}$ be an ideal triangulation of $\Sigma$, see Section \ref{sec-KB}, and let $\cF$ be the set of all faces of $\Delta$. In this section we assume, as in \cite{DS24}, that $\Delta$ has no self-folded face, i.e. the three sides of each face are glued to three different edges of $\Delta$. Every triangulable punctured surface has such an ideal triangulation, see \cite{DS24}.

\begin{figure}[htpb]
\centering
\begin{tikzpicture}[scale=0.9, marr/.style={postaction={decorate}, decoration={markings, mark=at position 0.6 with {\arrow{>}}}}]
\begin{scope}[xshift=-6cm]
\draw[thick] (0,2) .. controls (-1.6,0.7) and (-1.6,-0.7) .. (0,-2);
\draw[thick] (0,2) .. controls (1.6,0.7) and (1.6,-0.7) .. (0,-2);
\draw[fill=white] (0,2) circle (0.07) (0,-2) circle (0.07);
\draw[marr] (-1.02,0.8) -- (-0.2,0.8);
\draw[marr] (1.02,0.8) -- (-0.2,0.8);
\draw[marr] (-0.2,0) -- (-0.2,0.8);
\draw[marr] (-0.2,0) -- (-1.2,0);
\draw[marr] (-0.2,0) -- (0.4,0);
\draw[marr] (1.2,0) -- (0.4,0);
\draw[marr] (0.4,-0.8) -- (0.4,0);
\draw[marr] (0.4,-0.8) -- (-1.02,-0.8);
\draw[marr] (0.4,-0.8) -- (1.02,-0.8);
\end{scope}
\begin{scope}
\coordinate (A) at (90:2.2); \coordinate (B) at (210:2.2); \coordinate (C) at (330:2.2);
\draw[thick] (A) -- (B) -- (C) -- cycle;
\draw[fill=white] (A) circle (0.07) (B) circle (0.07) (C) circle (0.07);
\coordinate (O) at (0,0);
\foreach \X/\Y/\Z in {A/B/C, B/C/A, C/A/B} {
  \coordinate (G) at ($0.5*(\X)$);
  \draw[marr] (G) -- (O);
  \draw[marr] (G) -- ($(\X)!0.25!(\Y)$);
  \draw[marr] (G) -- ($(\X)!0.25!(\Z)$);
}
\end{scope}
\begin{scope}[xshift=6cm]
\coordinate (A) at (90:2.2); \coordinate (B) at (210:2.2); \coordinate (C) at (330:2.2);
\draw[thick] (A) -- (B) -- (C) -- cycle;
\draw[fill=white] (A) circle (0.07) (B) circle (0.07) (C) circle (0.07);
\coordinate (O) at (0,-0.35);
\draw[marr] ($(A)!0.62!(B)$) -- (O);
\draw[marr] ($(B)!0.5!(C)$) -- (O);
\draw[marr] ($(C)!0.38!(A)$) -- (O);
\draw[marr] ($(A)!0.22!(B)$) .. controls +(0.3,-0.25) and +(-0.3,-0.25) .. ($(A)!0.22!(C)$);
\draw[marr] ($(A)!0.36!(C)$) .. controls +(-0.5,-0.4) and +(0.5,-0.4) .. ($(A)!0.36!(B)$);
\end{scope}
\end{tikzpicture}
\caption{Left: a crossbar web in a bigon, with two crossbars. Middle: the honeycomb $H_2$. Right: the honeycomb $H_{-1}$, a counterclockwise corner arc (the one closer to the top vertex), and a clockwise corner arc.}
\label{fig-SL3web}
\end{figure}
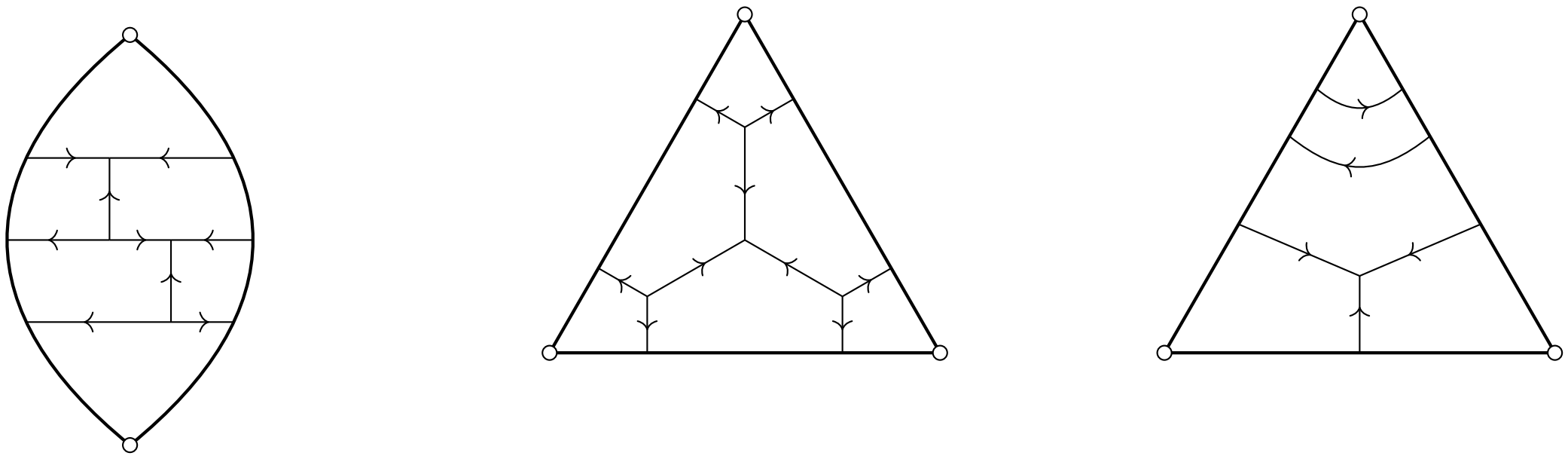

For each edge $c$ choose an ideal arc $c'$ isotopic to $c$ such that $c$ and $c'$ bound a bigon $\mathfrak B_c$, and all these bigons are pairwise disjoint. By removing the interiors of all the bigons $\mathfrak B_c$ from $\Sigma$ we get a collection of ideal triangles $\hat \tau$, one for each face $\tau \in \cF$. This is the {\em split triangulation}.
\begin{itemize}
\item A {\em crossbar web} in a bigon is a $3$-web diagram without crossing which consists of a collection of pairwise disjoint arcs, each connecting the two sides of the bigon, and for each pair of adjacent arcs at most one edge, called a crossbar, connecting them. See Figure \ref{fig-SL3web}.
\item A {\em corner arc} in an ideal triangle is an oriented arc connecting two different sides of the triangle. A corner arc is {\em counterclockwise} if the common vertex of the two sides is on its left, and {\em clockwise} otherwise.
\item For a positive integer $h$ the {\em honeycomb} $H_h$ of degree $h$ in an ideal triangle is the $3$-web diagram which is dual to the subdivision of the triangle into $h^2$ small triangles, obtained by dividing each side into $h$ intervals and drawing the lines parallel to the sides, with the orientation such that near the sides of the triangle all the edges point out of the triangle. The honeycomb $H_{-h}$ is $H_h$ with the reverse orientation. By convention $H_0$ is empty. See Figure \ref{fig-SL3web}.
\end{itemize}

A non-elliptic $3$-web diagram $\al$ is in {\em canonical position} (with respect to $\Delta$) if for each edge $c$ the intersection $\al \cap \mathfrak B_c$ is a crossbar web, and for each face $\tau$ the intersection $\al \cap \hat \tau$ is the disjoint union of corner arcs and one honeycomb. By \cite{FS22}, see also \cite[Subsection 15.3]{LY23}, every element of $B(\Sigma)$ can be represented by a diagram in canonical position. When we say that $\al \in B(\Sigma)$ is in canonical position, we mean that $\al$ is represented by a diagram in canonical position, which is also denoted by $\al$. This is the analog of the taut position of Section \ref{sec-KB}.

\subsection{Parameterization of the basis} \label{ss-paramSL3} We use canonical position to parameterize the basis.
Each edge of $\Delta$ has two orientations. Let $\vD$ be the set of all oriented edges of $\Delta$; it has $2r$ elements. For $e\in \vD$ let $\bar e \in \vD$ be the same edge with the opposite orientation. Let
\be
V= V_\Delta := \vD \sqcup \cF, \qquad |V| = 2r + |\cF|.
\ee
We will work with $\BZ^V$, the set of all maps $V \to \BZ$, which is identified with $\BZ^{|V|}$ after an enumeration of $V$. For $\bk \in \BZ^V$ let $L_1(\bk) = \sum_{v\in V} \bk(v)$.

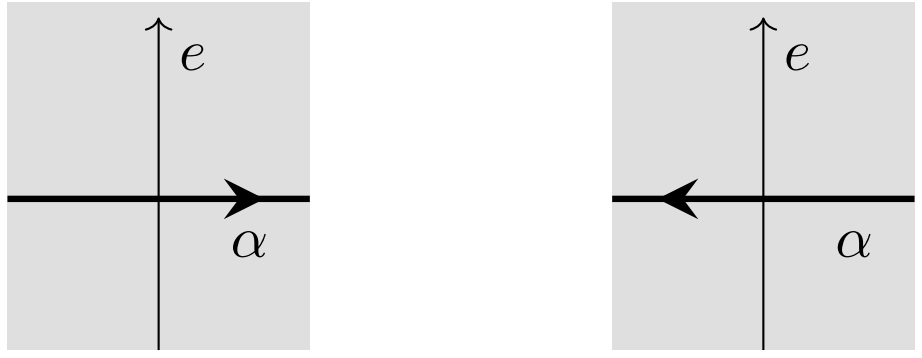
\begin{figure}[htpb]
\centering
\begin{tikzpicture}[scale=1, bigarr/.style={very thick, postaction={decorate}, decoration={markings, mark=at position #1 with {\arrow[scale=1.5]{stealth}}}}]
\foreach \k/\x in {1/0, 3/4} {
\begin{scope}[shift={(\x,0)}]
    \ifnum\k=1 \fill[gray!25] (-1,-1) rectangle (1,1.3); \fi
    \ifnum\k=2 \fill[gray!25] (-1,-1) rectangle (0,1.3); \fi
    \ifnum\k=3 \fill[gray!25] (-1,-1) rectangle (1,1.3); \fi
    \ifnum\k=4 \fill[gray!25] (-1,-1) rectangle (0,1.3); \fi
    \ifodd\k \draw[->] (0,-1) -- (0,1.2) node[pos=0.88, right] {$e$}; \else \draw[->] (0,-1) -- (0,1.2) node[pos=0.88, left] {$e$}; \fi
    \ifnum\k=1 \draw[bigarr=0.85] (-1,0) -- (1,0); \node at (0.6,-0.3) {$\al$}; \fi
    \ifnum\k=2 \draw[bigarr=0.6] (-1,0) -- (0,0); \node at (-0.6,-0.3) {$\al$}; \fi
    \ifnum\k=3 \draw[bigarr=0.85] (1,0) -- (-1,0); \node at (0.6,-0.3) {$\al$}; \fi
    \ifnum\k=4 \draw[bigarr=0.6] (0,0) -- (-1,0); \node at (-0.6,-0.3) {$\al$}; \fi
\end{scope}
}
\end{tikzpicture}
\caption{In the first picture the point of $\al\cap e$ is counted in $e(\al)$, and in the second picture it is counted in $\bar e(\al)$. Here $e$ is directed from the bottom to the top and the surface has the counterclockwise orientation.}
\label{fig-eal}
\end{figure}

Suppose $\al \in B(\Sigma)$ is in canonical position. For $e\in \vD$ let $e(\al)$ be the number of points of $\al \cap e$ at which $\al$ goes from the left of $e$ to the right of $e$, as in the first picture of Figure \ref{fig-eal}. The remaining points of $\al\cap e$ are counted by $\bar e(\al)$, so that $e(\al) + \bar e(\al) = |\al \cap e|$.

For a face $\tau \in \cF$ let $\tau_-(\al)$ be the number of clockwise corner arcs of $\al \cap \hat \tau$, and let $|\al \cap \partial \hat \tau|$ be the number of points of $\al$ on the three sides of $\hat \tau$.
Define $\varkappa(\al) \in \BN^V$ by
\be
\varkappa(\al)(e) = 2 e(\al) + \bar e(\al) \ \text{for} \ e\in \vD, \qquad \varkappa(\al)(\tau) = |\al \cap \partial \hat \tau| - \tau_-(\al) \ \text{for} \ \tau \in \cF.
\label{e-kappaSL3}
\ee
By \cite{FS22}, see also \cite[Section 5]{DS24}, this gives a well-defined injective map $\varkappa: B(\Sigma) \to \BN^V$.

To describe the image of $\varkappa$ we use the following notation. Let $\tau \in \cF$. Let $a_1, a_2, a_3$ be the three sides of $\tau$, listed in the counterclockwise order and equipped with the direction for which $\tau$ is on the left; each $a_i$ is considered as an element of $\vD$.
For $\bk \in \BZ^V$ consider the following conditions, where $i=1,2,3$ and indices are taken modulo $3$:
\begin{align}
& \bk(a_i) + \bk(\bar a_i) \in 3 \BZ, \quad \bk(a_1) + \bk(a_2) + \bk(a_3) \in 3 \BZ, \quad \bk(\tau) - \bk(a_2) + \bk(a_1) \in 3 \BZ, \label{e-cong3}\\
& \bk(\bar a_{i-1}) + \bk(a_i) \ge \bk(\tau), \label{e-rhom1}\\
& \bk(a_i) + \bk(\tau) \ge \bk(\bar a_{i-1}) + \bk(\bar a_i), \label{e-rhom2}\\
& \bk(\bar a_i) + \bk(\tau) \ge \bk(a_i) + \bk(a_{i+1}). \label{e-rhom3}
\end{align}
The nine inequalities \eqref{e-rhom1}--\eqref{e-rhom3} are known as the rhombus inequalities. Let $\Lambda= \Lambda(\Sigma, \Delta)$ be the set of all $\bk \in \BN^V$ satisfying \eqref{e-cong3}--\eqref{e-rhom3} for all faces $\tau \in \cF$. Then $\Lambda$ is a rational submonoid of $\BN^V$. It is the Knutson-Tao cone of \cite{DS24}, written in the coordinates \eqref{e-kappaSL3}.

The following is the main result of \cite{DS24}; the injectivity of $\varkappa$ was also proved in \cite{FS22}.

\begin{theorem}[\cite{FS22,DS24}
] \label{p-kappaSL3}
The map $\varkappa$ is a bijection from $B(\Sigma)$ onto $\Lambda$.
\end{theorem}

For $\bn \in \Lambda$ let $\al_\bn = \varkappa^{-1}(\bn) \in B(\Sigma)$.

\subsection{The Fock--Goncharov algebra} 
\begin{figure}[htpb]
\centering
\begin{tikzpicture}[scale=1.1, qarr/.style={->, >=stealth, thick, shorten >=3pt, shorten <=3pt}]
\coordinate (A) at (90:2.6); \coordinate (B) at (210:2.6); \coordinate (C) at (330:2.6);
\draw[gray] (A) -- (B) -- (C) -- cycle;
\coordinate (a1) at ($(A)!0.3333!(B)$); \coordinate (b1) at ($(A)!0.6667!(B)$);
\coordinate (a2) at ($(B)!0.3333!(C)$); \coordinate (b2) at ($(B)!0.6667!(C)$);
\coordinate (a3) at ($(C)!0.3333!(A)$); \coordinate (b3) at ($(C)!0.6667!(A)$);
\coordinate (O) at (0,0);
\foreach \p in {a1,b1,a2,b2,a3,b3,O} \fill (\p) circle (0.06);
\draw[fill=white] (A) circle (0.07) (B) circle (0.07) (C) circle (0.07);
\draw[qarr, dashed] (a1) -- (b1); \draw[qarr, dashed] (a2) -- (b2); \draw[qarr, dashed] (a3) -- (b3);
\draw[qarr] (a1) -- (b3); \draw[qarr] (a2) -- (b1); \draw[qarr] (a3) -- (b2);
\draw[qarr] (b1) -- (O); \draw[qarr] (b2) -- (O); \draw[qarr] (b3) -- (O);
\draw[qarr] (O) -- (a1); \draw[qarr] (O) -- (a2); \draw[qarr] (O) -- (a3);
\node[left] at (a1) {$a_1$}; \node[left] at (b1) {$\bar a_1$};
\node[below] at (a2) {$a_2$}; \node[below] at (b2) {$\bar a_2$};
\node[right] at (a3) {$a_3$}; \node[right] at (b3) {$\bar a_3$};
\node at (0.32,0.2) {$\tau$};
\end{tikzpicture}
\caption{The quiver of a face $\tau$. The points labeled $a_i$ and $\bar a_i$ represent the two orientations of the $i$-th side of $\tau$. Dashed arrows have weight $1$, solid arrows have weight $2$.}
\label{fig-SL3quiver}
\end{figure}
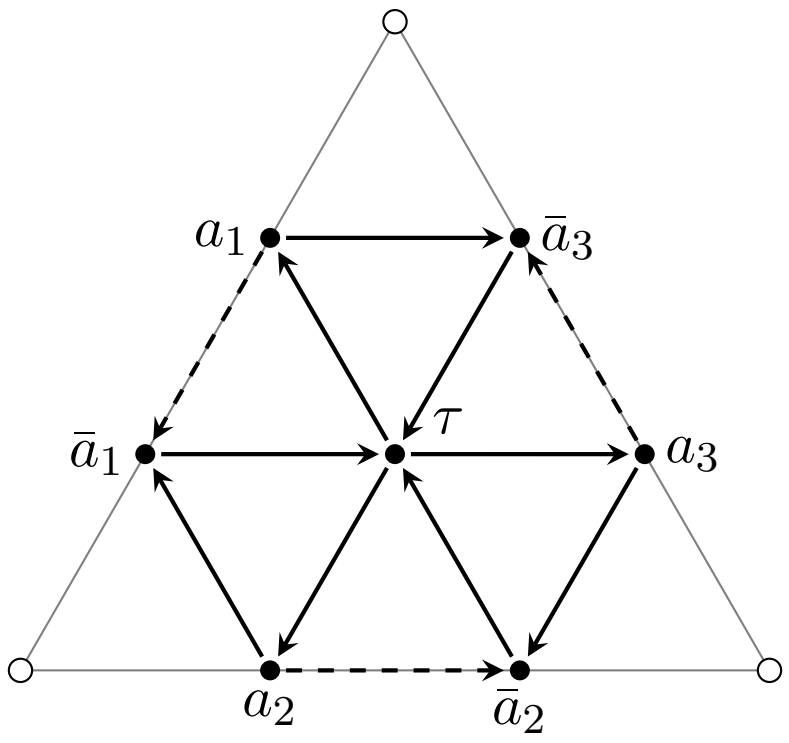

Let $\tau \in \cF$ and let the oriented edges $a_1, a_2, a_3 \in \vD$ be as in Subsection \ref{ss-paramSL3}. Consider the quiver whose vertices are the seven elements $a_1, \bar a_1, a_2, \bar a_2, a_3, \bar a_3, \tau$ of $V$, with the following arrows, where $i=1,2,3$ and indices are taken modulo $3$:
\begin{itemize}
\item an arrow of weight $1$ from $a_i$ to $\bar a_i$,
\item an arrow of weight $2$ from $a_i$ to $\bar a_{i-1}$,
\item an arrow of weight $2$ from $\bar a_i$ to $\tau$, and an arrow of weight $2$ from $\tau$ to $a_i$.
\end{itemize}
See Figure \ref{fig-SL3quiver} for a drawing of this quiver. There each vertex of the quiver is represented by a point of the face $\tau$: the oriented edge $a_i$ is represented by the point on the side $a_i$ closer to its beginning, the oriented edge $\bar a_i$ by the point on the same side closer to its end, and $\tau$ by the center of the triangle. This is the quiver of the $3$-triangulation of the triangle of \cite[Subsection 9.1]{LY23}.

Let $Q_\tau: V \times V \to \BZ$ be the antisymmetric function such that for $u, v\in V$ the number $Q_\tau(u,v)$ is the sum of the weights of all the arrows from $u$ to $v$ minus the sum of the weights of all the arrows from $v$ to $u$; in particular $Q_\tau(u,v)=0$ if $u$ or $v$ is not a vertex of the quiver. Define
\be
Q= Q_\Delta := \sum_{\tau \in \cF} Q_\tau.
\label{e-QSL3}
\ee
For example, $Q(e, \bar e)=0$ for every $e \in \vD$, since the two sides of faces glued to $e$ contribute $1$ and $-1$. The matrix $Q$ is the matrix $\overline{\mathsf Q}_\lambda$ of \cite[Subsection 11.1]{LY23}, where our $\Delta$ is denoted by $\lambda$ and $n=3$. The quantum torus $\bT(Q)$, in which $x_u x_v = \hq^{\, 2 Q(u,v)} x_v x_u$ for $u,v\in V$, is the (third root version of the) Fock--Goncharov algebra of \cite{LY23}.

\subsection{Quantum trace} \label{ss-trSL3}
For $\bn \in \Lambda$ define
\be
C(\bn) := \al_\bn \in \Sp.
\label{e-CSL3}
\ee
In particular $C(0)=1$. Unlike the case of the Muller skein algebra, here the basis elements do not have to be normalized. The following is a reformulation of results of \cite[Section 15]{LY23}. Recall that $\bT(Q)$ has the $\BZ$-filtration $(F_k(\bT(Q)))_{k\in \BZ}$ defined in Section \ref{sec-alg}.

\begin{theorem} \label{t-trSL3}
There is an injective $R$-algebra homomorphism
\[ \tr: \Sp \to \bT(Q)\]
such that for every $\bn \in \Lambda$, with $L_1(\bn)=k$, we have
\be
\tr(C(\bn)) = [\bx^\bn] \mod F_{k-1}(\bT(Q)).
\label{e-tr-topSL3b}
\ee
\end{theorem}
\begin{proof}
Let $\tr$ be the quantum trace of \cite[Theorem 12.1]{LY23}, which is defined on $\Sp$ under the identification of Subsection \ref{ss-defSL3}, as $\Sigma$ has no boundary. Its target is the balanced Fock--Goncharov algebra, which is a monomial subalgebra of $\bT(Q)$. By \cite[Theorem 15.4]{LY23} the map $\tr$ is injective.

Let $\bn \in \Lambda$. Choose a total order $\preceq$ on $\BZ^V$ such that $\bk \preceq \bk'$ whenever $\bk(v) \le \bk'(v)$ for all $v\in V$. By \cite[Theorem 15.2]{LY23}, which is based on \cite[Proposition 5.80]{Kim20}, we have
\[
\tr(\al_\bn) = \hq^{\, m}\,  [\bx^\bn] + \sum_{j} r_j [\bx^{\bk_j}],
\]
where $m \in \BZ$, $r_j \in R$, and each $\bk_j \in \BZ^V$ satisfies $\bk_j \neq \bn$ and $\bk_j \preceq \bn$. As this is true for every such total order, we have $\bk_j(v) \le \bn(v)$ for all $v\in V$; otherwise we could choose $\preceq$ so that $\bn \preceq \bk_j$.

Let us show that $m=0$. Recall that $R= \BZ[\hq^{\,\pm1}]$. Let $\omega$ be the reflection of $\Sp$ and of $\bT(Q)$, see \cite[Subsections 2.8 and 4.11]{LY23}. In both cases $\omega$ is a $\BZ$-linear anti-involution such that $\omega(\hq) = \hq^{\,-1}$. On $\Sp$ it switches all the crossings of a $3$-web diagram, and on $\bT(Q)$ it fixes every normalized monomial $[\bx^\bk]$. The map $\tr$ commutes with $\omega$, since it is the composition of the cutting homomorphism and the quantum traces of the faces, each of which commutes with $\omega$, see \cite[Section 10]{LY23}. As $\al_\bn$ has no crossing, we have $\omega(\al_\bn) = \al_\bn$. Applying $\omega$ to the above identity and comparing the coefficients of $[\bx^\bn]$, we get $\hq^{\, -m} = \hq^{\, m}$. Hence $m=0$.

As $\bk_j \neq \bn$ and $\bk_j(v) \le \bn(v)$ for all $v \in V$, we have $L_1(\bk_j) < L_1(\bn)$ for all $j$, and \eqref{e-tr-topSL3b} follows.
\end{proof}

\subsection{Filtration and product of basis elements}
By Theorems \ref{t-basisSL3} and \ref{p-kappaSL3} the set $\{ C(\bn) \mid \bn \in \Lambda\}$ is a free $R$-basis of $\Sp$. For $k\in \BN$ let $F_k(\Sp)$ be the $R$-submodule of $\Sp$ spanned by all $C(\bn)$ with $\bn \in \Lambda$ and $L_1(\bn) \le k$. Note that the filtration depends on the triangulation $\Delta$.

\begin{lemma} \label{l-filtSL3}
(a) For all $k\in \BN$ we have $F_k(\Sp) = \tr^{-1}( F_k(\bT(Q)))$.

(b) The sequence $(F_k(\Sp))_{k=0}^\infty$ is an $\BN$-filtration of the algebra $\Sp$.
\end{lemma}
\begin{proof}
(a) By \eqref{e-tr-topSL3b} we have $\tr(F_k(\Sp)) \subset F_k(\bT(Q))$. Suppose $0 \neq x \in \Sp$. Then $x= \sum_{\bn \in S} r_\bn C(\bn)$, where $S\subset \Lambda$ is a finite non-empty set and $0\neq r_\bn \in R$. Let $l= \max\{ L_1(\bn) \mid \bn \in S\}$. By \eqref{e-tr-topSL3b},
\[ \tr(x) = \sum_{\bn \in S, \, L_1(\bn)=l} r_\bn [\bx^\bn] \mod F_{l-1}(\bT(Q)).\]
Since the normalized monomials form a free $R$-basis of $\bT(Q)$, it follows that $\tr(x) \not \in F_{l-1}(\bT(Q))$. Hence if $\tr(x) \in F_k(\bT(Q))$ then $l \le k$, which means $x \in F_k(\Sp)$.

(b) Clearly $F_k(\Sp) \subset F_{k+1}(\Sp)$, the union of all $F_k(\Sp)$ is $\Sp$, and $1 = C(0) \in F_0(\Sp)$. Since $\tr$ is an algebra homomorphism and $F_k(\bT(Q)) F_l(\bT(Q)) \subset F_{k+l}(\bT(Q))$, from (a) we get $F_k(\Sp) F_l(\Sp) \subset F_{k+l}(\Sp)$.
\end{proof}

The following statement shows that Assumption \ref{as-C}, with $q^{1/2}$ replaced by $\hq$ as in \eqref{e-C-hq}, is satisfied for $A= \Sp$, with the above $\Lambda$, $Q$, and $C$, where $\BZ^V$ is identified with $\BZ^{|V|}$.

\begin{theorem} \label{t-C-SL3}
Suppose $\Sigma$ is a triangulable punctured surface with an ideal triangulation $\Delta$ without self-folded faces. Let $\Lambda$, $C: \Lambda \to \Sp$, the filtration $(F_k(\Sp))_{k=0}^\infty$, and $Q$ be defined as above.

(a) For all $k\in \BN$ the set $\{ C(\bn) \mid \bn \in \Lambda, L_1(\bn) \le k \}$ is a free $R$-basis of $F_k(\Sp)$.

(b) For all $\bn, \bm \in \Lambda$ we have
\be
C(\bn) C(\bm) = \hq^{\, \la \bn, \bm \ra_Q } C(\bn + \bm) \mod F_{L_1(\bn+ \bm)-1}(\Sp) .
\label{e-C-SL3}
\ee
\end{theorem}
\begin{proof}
(a) follows from the definition of $F_k(\Sp)$, since $\{ C(\bn) \mid \bn \in \Lambda\}$ is a free $R$-basis of $\Sp$.

(b) Let $k= L_1(\bn)$ and $l = L_1(\bm)$. Note that $\bn + \bm \in \Lambda$. Since $\tr$ is an algebra homomorphism, from \eqref{e-tr-topSL3b} and \eqref{e-prodSL3} we have
\[ \tr( C(\bn) C(\bm)) = [\bx^\bn] [\bx^\bm] = \hq^{\, \la \bn, \bm \ra_Q } [\bx^{\bn + \bm}] = \hq^{\, \la \bn, \bm \ra_Q } \tr( C(\bn + \bm)) \mod F_{k+l-1}(\bT(Q)).\]
By Lemma \ref{l-filtSL3}(a) we get \eqref{e-C-SL3}.
\end{proof}

By Theorem \ref{t-C-SL3} we can apply Theorem \ref{t-pres}, with $q^{1/2}$ replaced by $\hq = q^{1/18}$, to get a presentation of the algebra $\Sp$ over $R=\BZ[q^{\pm 1/18}]$.

\brem \label{r-Zq3}
The presentation is defined over the subring $R_0 := \BZ[q^{\pm 1/3}] = \BZ[\hq^{\, \pm 6}]$ of $R$, and it is a presentation of the $SL_3$-skein algebra over $R_0$. The argument is the same as in Remark \ref{r-Zq}. The relations \eqref{e-FS1}--\eqref{e-FS3} have coefficients in $R_0$, and by \cite{FS22} Theorem \ref{t-basisSL3} holds over $R_0$. Hence the $R_0$-span $\mathscr{S}^{SL_3}_0(\Sigma)$ of $B(\Sigma)$ in $\Sp$ is an $R_0$-subalgebra, which is the $SL_3$-skein algebra over $R_0$, and
\[ \Sp = \bigoplus_{k=0}^{5} \hq^{\, k} \mathscr{S}^{SL_3}_0(\Sigma).\]
For $\bn, \bm \in \Lambda$ the product $C(\bn) C(\bm)$ is in $\mathscr{S}^{SL_3}_0(\Sigma)$, since $C(\bn) = \al_\bn$, and by \eqref{e-C-SL3} its coefficient of the basis element $\al_{\bn + \bm}$ is $\hq^{\, \la \bn, \bm \ra_Q}$. Hence $\la \bn, \bm \ra_Q \in 6 \BZ$. It follows that the factors $\hq^{\, 2 P_{ij}}$ and the powers of $\hq$ in the normalization \eqref{e-norm} are in $R_0$, and the polynomials $F_{ij}$ and $G_k$ can be chosen with coefficients in $R_0$. The argument of Remark \ref{r-Zq}, with the decomposition $R = \bigoplus_{k=0}^5 \hq^{\, k} R_0$, then shows that the same relations give a presentation of the $R_0$-algebra $\mathscr{S}^{SL_3}_0(\Sigma)$.
\erem

\brem For a punctured bordered surface there is an $SL_3$ analog of the Muller skein algebra, namely the reduced $SU_3$-skein algebra of \cite{FS22}, see also \cite[Section 15]{LY23}. The method of this section applies to it as well, with changes similar to those of Section \ref{sec-Muller}: the $3$-webs have end points on the boundary edges, with a height order, there are additional boundary relations, and the basis elements have to be normalized by signs and powers of $\hq$. We do not consider this case here.
\erem

\subsection{Closed surfaces} \label{ss-SL3closed}
The results of Section \ref{sec-closed} have an analog for the $SL_3$-skein algebra, with almost the same proofs. Let $S_g$, $p$, $S_{g,1}$, $p'$, $c$, $U$, and $\tilde S= S_g \setminus \{p,p'\}$ be as in Section \ref{sec-closed}, where $g \ge 1$. The $SL_3$-skein algebra $\mathscr{S}^{SL_3}(S_g)$ of the closed surface $S_g$ is defined in Subsection \ref{ss-defSL3}, where $\mathcal{P}=\emptyset$. We do not consider the sphere $S_0$: every non-empty $3$-web diagram without crossing on the sphere has a component which is a circle bounding a disk, or a face which is a disk bounded by two or four edges, hence $\mathscr{S}^{SL_3}(S_0)=R$ by Theorem \ref{t-basisSL3}. The embedding $S_{g,1} \embed S_g$ induces an $R$-algebra homomorphism
\[ \pi: \mathscr{S}^{SL_3}(S_{g,1}) \to \mathscr{S}^{SL_3}(S_g).\]
The $R$-algebra homomorphisms $\eta, \eta': \mathscr{S}^{SL_3}(\tilde S) \to \mathscr{S}^{SL_3}(S_{g,1})$ and the $R$-linear map $d= \eta - \eta'$ are defined as in Section \ref{sec-closed}.

Choose an ideal triangulation $\tilde \Delta$ of $\tilde S$ which contains $c$ as an edge and has no self-folded face, and let $e$ and $\bar e$ be the edge $c$ with its two orientations. For example, one can take the triangulation $\tilde \Delta$ of Figure \ref{fig-tri}: an ideal triangulation of $S_{g,1}$ has only one ideal vertex and hence has no self-folded face, and the three new faces have three different sides each. We use the notations of this section for $\tilde S$ and $\tilde \Delta$; in particular $\tilde \Lambda= \Lambda(\tilde S, \tilde \Delta)$. If $\al \in B(\tilde S)$ is in canonical position, then $|\al \cap c| = e(\al) + \bar e(\al)$, and by \eqref{e-kappaSL3},
\[ \varkappa(\al)(e) + \varkappa(\al)(\bar e) = 3\, |\al \cap c|.\]
Let $\{\beta_1, \dots, \beta_m\}$ be the set of all elements $\beta$ of the Hilbert basis of $\tilde \Lambda$ such that $\beta(e) + \beta(\bar e)=3$, and let $v_j = C(\beta_j) \in \mathscr{S}^{SL_3}(\tilde S)$. Thus the $v_j$ are the elements of $B(\tilde S)$ which correspond to the Hilbert basis and intersect $c$ at exactly one point.

\begin{theorem} \label{t-SL3closed}
The kernel of $\pi$ is the left ideal of $\mathscr{S}^{SL_3}(S_{g,1})$ generated by $d(v_1), \dots, d(v_m)$, and it is also the two-sided ideal generated by these elements. Consequently
\[ \mathscr{S}^{SL_3}(S_g) \cong \mathscr{S}^{SL_3}(S_{g,1}) / ( d(v_1), \dots, d(v_m)),\]
and a presentation of $\mathscr{S}^{SL_3}(S_g)$ is obtained from the presentation of $\mathscr{S}^{SL_3}(S_{g,1})$ given by Theorems \ref{t-pres} and \ref{t-C-SL3} by adding $m$ relations, which express that $d(v_1), \dots, d(v_m)$, written as polynomials in the generators by Lemma \ref{l-poly}, are equal to $0$.
\end{theorem}
\begin{proof}
We follow Section \ref{sec-closed} and explain what has to be changed.

A slide pair is now a pair $(L,L')$ of $3$-web diagrams on $S_{g,1}$ which are identical outside a disk $E$ and inside $E$ are as in Figure \ref{fig-slidepair}, where the two arcs are parts of edges and have the same orientation, which is arbitrary. Lemma \ref{l-kerpi} holds for $3$-webs: by general position, during an isotopy of $3$-webs in $S_g \times (0,1)$ the line $\{p\} \times (0,1)$ is crossed only by interior points of edges, and each of the relations \eqref{e-FS1}--\eqref{e-FS3} takes place in a ball which can be moved off this line.

Let $\mathscr{S}_0$, respectively $\mathscr{S}_1$, be the $R$-span in $\mathscr{S}^{SL_3}(\tilde S)$ of all $3$-web diagrams on $\tilde S$ which are disjoint from $c$, respectively intersect $c$ transversally at exactly one point, which is an interior point of an edge and not a crossing. Lemma \ref{l-d} and its proof are unchanged.

For $j=0,1$ let $B_j$ be the set of all $\al \in B(\tilde S)$ with $e(\al) + \bar e(\al) =j$. Let us show that, as in Lemma \ref{l-B01}, the set $B_j$ is a free $R$-basis of $\mathscr{S}_j$. Clearly $B_j \subset \mathscr{S}_j$. Suppose $D$ is a $3$-web diagram on $\tilde S$ intersecting $c$ transversally at $j \le 1$ points, as above. Since $c$ connects two different punctures, the boundary of a disk in $\tilde S$ intersects $c$ at an even number of points. Hence $c$ does not intersect a component of $D$ which is a circle bounding a disk, nor the boundary of a face of $D$ which is a disk bounded by two or four edges. Therefore, using the relations \eqref{e-FS1}--\eqref{e-FS3} in disks disjoint from $c$, we present $D$ as an $R$-linear combination of non-elliptic $3$-web diagrams, each of which intersects $c$ at exactly $j$ points. Let $\al$ be one of them. By \cite{FS22} a canonical position of $\al$ minimizes the number of intersection points with each edge of $\tilde \Delta$, hence $e(\al) + \bar e(\al) \le j$. If $j=1$ we use the following fact instead of the parity argument: the number of points at which a $3$-web diagram crosses $c$ from the left to the right, minus the number of points at which it crosses $c$ from the right to the left, taken modulo $3$, does not change under isotopies of the diagram in $\tilde S$, since every $3$-valent vertex is a sink or a source. It follows that $e(\al) - \bar e(\al) = \pm 1 \pmod 3$, hence $e(\al) + \bar e(\al) =1$.

Suppose $\bn \in \tilde \Lambda$ and $\bn(e) + \bn(\bar e)=3$. For every $\bk \in \tilde \Lambda$ the number $\bk(e) + \bk(\bar e)$ is a non-negative multiple of $3$. Hence in any presentation of $\bn$ as a sum of elements of the Hilbert basis of $\tilde \Lambda$ exactly one summand is among $\beta_1, \dots, \beta_m$, and all the other summands $\delta$ satisfy $\delta(e) + \delta(\bar e)=0$, so that $C(\delta) \in \mathscr{S}_0$. Using Theorem \ref{t-C-SL3}(b) instead of Theorem \ref{t-C-skein}(b), we get the analog of Lemma \ref{l-S1}, with the same proof. The proof of Theorem \ref{t-kerpi} then applies without changes.
\end{proof}

\section{Examples of computation} \label{sec-ex}
In this section we give examples of explicit presentations. In Subsections \ref{ss-S11}--\ref{ss-S21} we consider the Kauffman bracket skein algebras of $S_{1,1}$, $S_{1,3}$, and $S_{2,1}$, in Subsection \ref{ss-other} we summarize the results for several other surfaces, in Subsection \ref{ss-S111} the Muller skein algebra of the torus with one boundary component and one puncture on the boundary, in Subsection \ref{ss-S2} the skein algebra of the closed surface of genus $2$, and in Subsection \ref{ss-SL3S03} the $SL_3$-skein algebra of the sphere with three punctures.

In each subsection the ground ring is that of the corresponding section: $R= \BZ[q^{\pm 1/2}]$ in Subsections \ref{ss-S11}--\ref{ss-S2}, and $R=\BZ[\hq^{\,\pm 1}]$, where $\hq = q^{1/18}$, in Subsection \ref{ss-SL3S03}.

\subsection{Notation and method} \label{ss-conv}
Each of the Subsections \ref{ss-S11}--\ref{ss-S21} and \ref{ss-S111} treats one surface, in the following order. First we give the number of ideal triangulations of the surface. Then we choose one triangulation and describe it, its symmetry group, the generators, and the relations of the presentation of Theorem \ref{t-pres} up to symmetry. Finally we compare the result with the known presentations, if there are any. We use the following notation and conventions.

\smallskip

\noindent {\bf Triangulations.} Ideal triangulations are considered up to orientation preserving homeomorphisms of the surface, which are allowed to permute the punctures. They are enumerated by a computer, using the fact that any two ideal triangulations are related by a sequence of flips. Triangulations with self-folded faces, i.e. faces two sides of which are glued to the same edge, are included. The edges of a triangulation $\Delta$ are numbered by $1, \dots, r$, and $\Delta$ is described by a figure or by the list of its faces, where each face is given by its three edges in the counterclockwise order. The coordinates of the elements of $\Lambda$ are written with respect to this numbering of the edges.

Let $\bbe_1, \dots, \bbe_s$ be the Hilbert basis of $\Lambda$. The generators of the presentation of Theorem \ref{t-pres}, which are denoted by $a_i$ in Section \ref{sec-alg}, are $\alpha_i = C(\bbe_i)$, $i=1, \dots, s$; for a surface without boundary $\alpha_i = \varkappa^{-1}(\bbe_i)$ is the simple diagram with coordinates $\bbe_i$. A triangulation is {\em minimal} if its number $s$ of generators is the smallest among all the ideal triangulations of the surface. Except for $S_{1,4}$, we always use a minimal triangulation.

\smallskip

\noindent {\bf Pair relations and lattice relations.} The presentation of Theorem \ref{t-pres} has $s$ generators and $\binom s2 + t$ relations, where $t$ is the number of elements of the chosen generating set of kernel pairs. We always choose $t$ to be the smallest possible, i.e. $t$ is the minimal number of generators of the toric ideal of $\Lambda$, see Subsection \ref{ss-mono}. The Hilbert bases and the minimal generating sets of kernel pairs (Markov bases) are calculated by Normaliz \cite{Normaliz}. We use the following names for the relations.
\begin{itemize}
\item For $i<j$ the relation \eqref{eRel1}, i.e. $\alpha_i \alpha_j - q^{P_{ij}} \alpha_j \alpha_i = F_{ij}$, is called the {\em pair relation} of $(\alpha_i, \alpha_j)$, or of the pair $(i,j)$. Recall that $P_{ij} = \la \bbe_i, \bbe_j \ra_Q$.
\item If the diagrams $\alpha_i$ and $\alpha_j$ are disjoint, then $F_{ij}=0$ and the pair relation is simply $\alpha_i \alpha_j = \alpha_j \alpha_i$; for the Muller algebra it is $\alpha_i \alpha_j = q^{P_{ij}} \alpha_j \alpha_i$. Such a pair relation is called {\em trivial}, and nothing has to be calculated for it. Note that $P_{ij}=0$ does not imply that the pair relation is trivial.
\item For a kernel pair $(\bu, \bv)$ of the chosen generating set, which we write as $z^{\bu} \leftrightarrow z^{\bv}$, the relation \eqref{eRel2}, i.e. $[\alpha^{\bu}] - [\alpha^{\bv}] = G$, is called the {\em lattice relation} of this kernel pair. Recall that $[\alpha^{\bm}] = q^{-\frac12 \sum_{i<j} P_{ij} m_i m_j} \alpha_1^{m_1} \dots \alpha_s^{m_s}$ for $\bm \in \BN^s$.
\end{itemize}
Thus the presentation consists of $\binom s2$ pair relations, some of which are trivial, and $t$ lattice relations.

\smallskip

\noindent {\bf Symmetry.} A symmetry of $\Delta$ is a permutation of the edges which maps faces to faces and either preserves the counterclockwise order of the edges of all the faces, or reverses it for all the faces. It is induced by a homeomorphism of the surface preserving $\Delta$, which is orientation preserving in the first case and orientation reversing in the second case. An orientation preserving homeomorphism $f$ induces an $R$-algebra automorphism of the skein algebra. An orientation reversing homeomorphism $f$ induces an $R$-algebra anti-automorphism, which comes from the homeomorphism $(x,t) \mapsto (f(x), 1-t)$ of the thickened surface. In both cases the induced map preserves the filtration.

A symmetry $f$ always maps generators to generators. Indeed, $f$ acts on $\BZ^r$ by permuting the coordinates, and for every simple diagram $\al$ the coordinates of $f(\al)$ are obtained from the coordinates of $\al$ by this permutation. Hence the permutation of the coordinates preserves $\Lambda$, and therefore it permutes the elements $\bbe_1, \dots, \bbe_s$ of the Hilbert basis, which is the unique minimal generating set of $\Lambda$. Thus there is a permutation of $\{1, \dots, s\}$, also denoted by $f$, such that $f(\alpha_i) = \alpha_{f(i)}$ for all $i$; for the Muller algebra, where $\alpha_i = C(\bbe_i)$ is a simple diagram multiplied by a power of $q^{1/2}$, this holds since the induced map commutes with the reflection $\omega$ and hence maps reflection invariant elements to reflection invariant elements. We call it the induced permutation of the indices of the generators. We have $P_{f(i) f(j)} = P_{ij}$ if $f$ is orientation preserving, and $P_{f(i) f(j)} = - P_{ij}$ if $f$ is orientation reversing.

By the {\em image} of a relation under a symmetry $f$ we mean the relation obtained by applying the induced automorphism or anti-automorphism to both sides: every $\alpha_i$ is replaced by $\alpha_{f(i)}$, and if $f$ is orientation reversing, then in addition the order of the factors in every monomial is reversed. The image is again a relation among the generators $\alpha_1, \dots, \alpha_s$. Up to an invertible scalar factor, the image of the pair relation of $(i,j)$ is a pair relation of the pair $\{f(i), f(j)\}$, and the image of a trivial pair relation is a trivial pair relation. Consider the image of the lattice relation of a kernel pair. In its monomials the generators are in general not in the order of increasing indices. Reordering the generators in a monomial by the pair relations multiplies the monomial by a power of $q$, which is the same as in the quantum torus, and adds terms of smaller degrees. Hence, modulo the pair relations, the image of the lattice relation of a kernel pair is, up to an invertible scalar factor, a lattice relation of the image of this kernel pair, i.e. a relation of the form \eqref{eRel2} with another polynomial $G$ of smaller degree. In the examples where the relations are calculated, the generating set of kernel pairs is chosen to be invariant under the symmetry group. Therefore, by Theorem \ref{t-pres}, the images of the relations of a set of representatives of the orbits of the symmetry group on the pairs and on the kernel pairs form a complete set of relations, and it is enough to give one generator and one relation in each orbit. This is what we mean by generators and relations {\em up to symmetry}.

\smallskip

\noindent {\bf Calculation of the relations.} The non-trivial pair relations and the lattice relations were calculated by a computer program, written in Python, which is available from the authors. The program calculates the product of two elements of the basis $B(\Sigma)$ directly from the defining relations \eqref{e-skein} and \eqref{e-loop}: two simple diagrams, given by their coordinates $\bn, \bm \in \Lambda$, are drawn in taut position, one above the other; all the crossings are resolved by \eqref{e-skein}; each of the resulting diagrams is isotoped to a taut position, where each trivial component is removed and gives the factor $-q^2-q^{-2}$ by \eqref{e-loop}; and the coordinates of the result are read off from the intersections with the edges of $\Delta$. For the Muller algebra the program uses in addition the relation \eqref{e-arcM} and the height exchange relation of \cite[Lemma 6.1]{BKL}. This is an algorithm expressing the products $C(\bn) C(\bm)$ in terms of the basis $C(\Lambda)$, and hence, by the remark after Theorem \ref{t-pres}, it gives an algorithm calculating the polynomials $F_{ij}$ and $G_k$. The polynomials $F_{ij}$ and $G_k$ are not unique, since an element $C(\bn)$ of the basis which is not a product of generators can be expressed as a polynomial in the generators in several ways. In every monomial on the right hand sides of the relations commuting generators are written in the order of increasing indices.

The results were checked as follows. Each relation, and each of its images under the generators of the symmetry group of the triangulation, was verified by expanding both sides in the basis $B(\Sigma)$. The coefficients of the leading terms agree with the matrix $P$, the right hand sides have smaller degrees than the left hand sides, and all the terms of each relation have the same class in the homology with coefficients in $\BZ/2$. The product calculated by the program is associative on randomly chosen triples of generators. For the surfaces without boundary the lattice relations were verified at $q=-1$ by an independent calculation, in which each curve is evaluated as the negative of the trace of its holonomy at random representations of the fundamental group into $SL_2(\BC)$.

\subsection{The torus with one puncture $S_{1,1}$} \label{ss-S11}
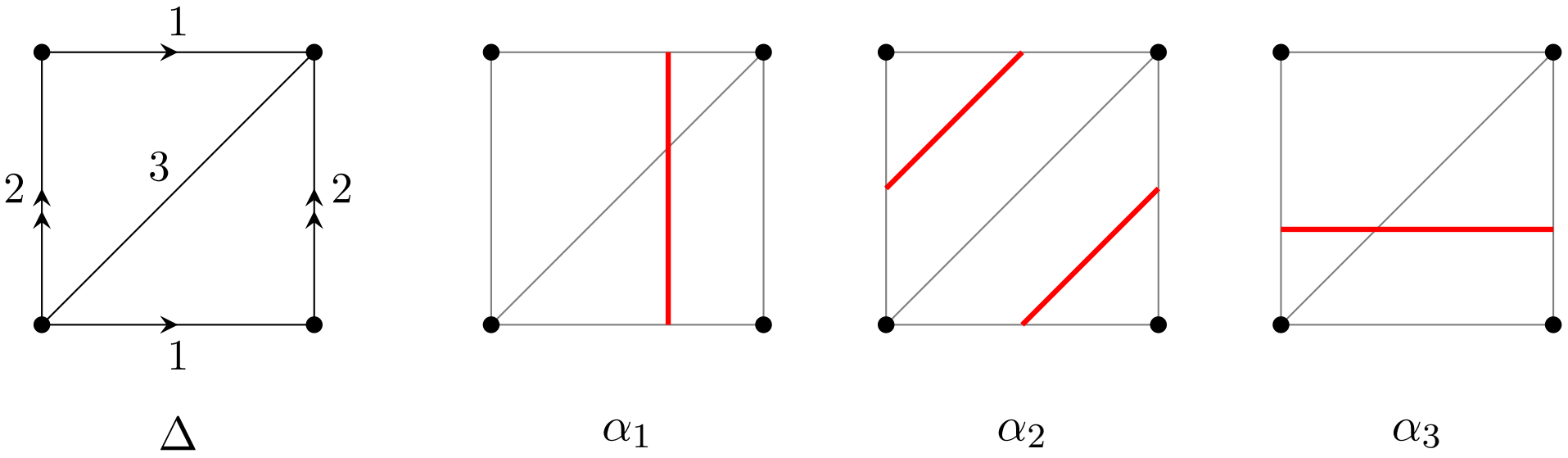
\begin{figure}[htpb]
\centering
\begin{tikzpicture}[scale=0.55,
    arrow style/.style={
        postaction={decorate, decoration={
            markings,
            mark=at position 0.5 with {\arrow[thick]{#1}}
        }}
    }
]
\begin{scope}
    \coordinate (A) at (0,0);
    \coordinate (B) at (4,0);
    \coordinate (C) at (4,4);
    \coordinate (D) at (0,4);
    \draw[arrow style=stealth] (A) -- (B) node[midway, below] {\small $1$};
    \draw[arrow style=stealth] (D) -- (C) node[midway, above] {\small $1$};
    \draw[arrow style={stealth[length=3mm, sep=1pt]stealth}] (B) -- (C) node[midway, right] {\small $2$};
    \draw[arrow style={stealth[length=3mm, sep=1pt]stealth}] (A) -- (D) node[midway, left] {\small $2$};
    \draw (A) -- (C) node[midway, above left=-2pt] {\small $3$};
    \foreach \P in {A,B,C,D} \fill (\P) circle (3.5pt);
    \node at (2,-1.6) {$\Delta$};
\end{scope}
\foreach \k/\x in {1/6.6, 2/12.4, 3/18.2} {
\begin{scope}[shift={(\x,0)}]
    \draw[gray] (0,0) rectangle (4,4);
    \draw[gray] (0,0) -- (4,4);
    \ifnum\k=1 \draw[red, very thick] (2.6,0) -- (2.6,4); \fi
    \ifnum\k=2 \draw[red, very thick] (2,0) -- (4,2); \draw[red, very thick] (0,2) -- (2,4); \fi
    \ifnum\k=3 \draw[red, very thick] (0,1.4) -- (4,1.4); \fi
    \foreach \P in {(0,0),(4,0),(4,4),(0,4)} \fill \P circle (3.5pt);
    \node at (2,-1.6) {$\alpha_{\k}$};
\end{scope}
}
\end{tikzpicture}
\caption{The ideal triangulation $\Delta$ of $S_{1,1}$, and the three generators $\alpha_1, \alpha_2, \alpha_3$ of $\mathscr{S}(S_{1,1})$, in red. The opposite sides of each square are identified.}
\label{fig-S11}
\end{figure}

An ideal triangulation of the once punctured torus $S_{1,1}$ has $3$ edges and $2$ faces, and there is exactly one ideal triangulation $\Delta$, shown in Figure \ref{fig-S11}. The Hilbert basis of $\Lambda$ is
\[ \bbe_1=(1,0,1), \quad \bbe_2=(1,1,0), \quad \bbe_3=(0,1,1),\]
and there is no kernel pair. Thus $s=3$ and $t=0$, and the presentation has $3$ generators and $3$ relations. The generators $\alpha_i = \varkappa^{-1}(\bbe_i)$, $i=1,2,3$, are also shown in Figure \ref{fig-S11}; any two of them intersect at one point.

We have $P_{12} = P_{23} = P_{31} = -2$. The three relations are the pair relations of $(\alpha_i, \alpha_{i+1})$, where the indices are taken modulo $3$:
\[ \alpha_{i} \alpha_{i+1} - q^{-2} \alpha_{i+1} \alpha_{i} = q^{-1}(q^2-q^{-2}) \alpha_{i+2}, \quad i=1,2,3. \]
After multiplying the relations by $q$ we get
\[ \mathscr{S}(S_{1,1}) = R\la \alpha_1, \alpha_2, \alpha_3 \ra / \big( q \alpha_i \alpha_{i+1} - q^{-1} \alpha_{i+1} \alpha_i = (q^2 - q^{-2}) \alpha_{i+2}, \ i=1,2,3 \big),\]
which is the presentation of Bullock and Przytycki \cite[Theorem 1]{BP00}.

\subsection{The torus with three punctures $S_{1,3}$} \label{ss-S13}
An ideal triangulation of the torus with three punctures $S_{1,3}$ has $9$ edges and $6$ faces. There are exactly $46$ ideal triangulations. Two of them are minimal, with $s=15$ and $t=24$; for the other triangulations $s$ takes values from $17$ to $23$. The symmetry groups of the two minimal triangulations have $36$ and $4$ elements.

\smallskip

\begin{figure}[htpb]
\centering
\begin{tikzpicture}[scale=1.0, sarr/.style={postaction={decorate}, decoration={markings, mark=at position 0.55 with {\arrow{stealth}}}}]
\coordinate (c) at (0,0);
\foreach \k in {0,...,5} \coordinate (h\k) at ({60*\k}:2.4);
\draw[thick, sarr] (h0) -- (h1); \draw[thick, sarr] (h4) -- (h3);
\draw[thick, sarr] (h1) -- (h2); \draw[thick, sarr] (h5) -- (h4);
\draw[thick, sarr] (h2) -- (h3); \draw[thick, sarr] (h0) -- (h5);
\foreach \k/\l in {0/3,1/5,2/6,3/3,4/5,5/6} \node at ({30+60*\k}:2.4) {$\l$};
\foreach \k/\l in {0/2,1/1,2/4,3/8,4/9,5/7} \draw (c) -- (h\k) node[pos=0.55, fill=white, inner sep=1.5pt] {$\l$};
\fill (c) circle (2pt);
\foreach \k in {0,2,4} \fill (h\k) circle (2pt);
\foreach \k in {1,3,5} \draw[fill=white] (h\k) circle (2pt);
\end{tikzpicture}
\caption{The ideal triangulation $\Delta$ of $S_{1,3}$. The three punctures are the center, the black vertices, and the white vertices of the hexagon.}
\label{fig-S13}
\end{figure}
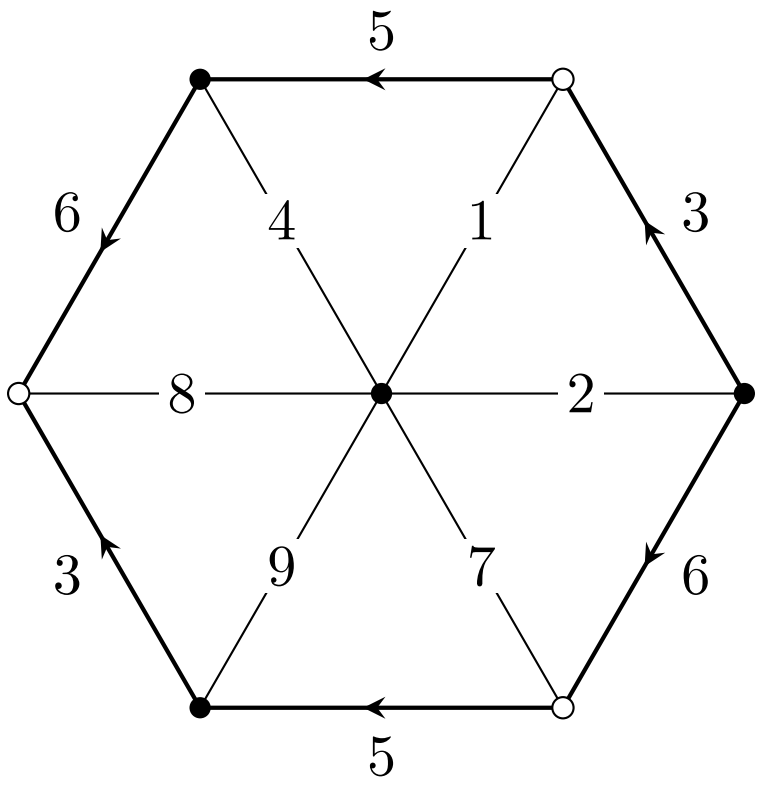

\noindent {\bf The triangulation.} We use the minimal triangulation $\Delta$ with the symmetry group of $36$ elements. Its faces are
\[ (1,2,3), \ (1,5,4), \ (2,7,6), \ (3,9,8), \ (4,6,8), \ (5,7,9). \]
It is shown in Figure \ref{fig-S13}: the torus is obtained from the hexagon by identifying the opposite sides by translations, one puncture is the center of the hexagon, and the six vertices of the hexagon give the two other punctures. Every puncture is an end point of $6$ edges, and no edge is a loop.

\smallskip

\noindent {\bf The generators.} The faces of $\Delta$, as unordered triples of edges, are the same as the faces of the triangulation of $S_{2,1}$ of Subsection \ref{ss-S21}; only the counterclockwise orders of four faces are different. Since the monoid $\Lambda$ depends only on the unordered triples, the monoid $\Lambda$ here is equal to the monoid $\Lambda$ of Subsection \ref{ss-S21}. Hence the Hilbert basis $\bbe_1, \dots, \bbe_{15}$ is given by the same matrix, and the same $24$ kernel pairs form a minimal generating set of kernel pairs. Thus the presentation has $15$ generators and $105 + 24 = 129$ relations. The matrices $Q$ and $P$ are different: here among the $105$ pairs $i<j$ there are $57$ pairs with $P_{ij}=0$, $45$ pairs with $P_{ij}=\pm 2$, and $3$ pairs with $P_{ij}= \pm 6$.

In Figure \ref{fig-S13} the torus is the quotient of the plane by a lattice, and the generators are images of straight lines. The $9$ generators $\alpha_1, \dots, \alpha_9$ are curves of $3$ different slopes. For each slope there are three parallel curves, namely $\{\alpha_1, \alpha_6, \alpha_9\}$, $\{\alpha_2, \alpha_5, \alpha_8\}$, and $\{\alpha_3, \alpha_4, \alpha_7\}$, which are pairwise disjoint and cut $S_{1,3}$ into three annuli, each containing one puncture. The generators $\alpha_{10}, \alpha_{13}, \alpha_{14}$ are curves of $3$ other slopes, any two of which intersect at $3$ points. Unlike the case of $S_{2,1}$, the three loops around the punctures are generators, namely $\alpha_{11}, \alpha_{12}, \alpha_{15}$.

\smallskip

\begin{figure}[htpb]
\centering
\begin{tikzpicture}[scale=1.05]
\draw[thick] (0,0) ellipse (3.2 and 1.7);
\draw[thick] (-0.95,0.12) .. controls (-0.4,-0.38) and (0.4,-0.38) .. (0.95,0.12);
\draw[thick] (-0.7,-0.05) .. controls (-0.3,0.3) and (0.3,0.3) .. (0.7,-0.05);
\draw[red, very thick] (0,-0.05) ellipse (1.6 and 0.78);
\node[red] at (1.15,0.78) {$\alpha_1$};
\draw[red, very thick, domain=-90:270, samples=120, smooth, variable=\t] plot ({(3.2-2.7*(\t+90)/360)*cos(\t)},{(1.7-1.445*(\t+90)/360)*sin(\t)});
\draw[red, very thick, dashed] (0,-0.255) -- (0,-1.7);
\node[red] at (2.8,-0.25) {$\alpha_{13}$};
\fill (-2.45,-0.25) circle (0.06);
\draw[red, very thick] (-2.45,-0.25) circle (0.36);
\node[red] at (-2.25,-0.85) {$\alpha_{11}$};
\fill (-1.9,0.85) circle (0.06);
\fill (-1.15,-1.2) circle (0.06);
\end{tikzpicture}
\caption{Representatives $\alpha_1, \alpha_{13}, \alpha_{11}$ of the three orbits of generators of $\mathscr{S}(S_{1,3})$ for $\Delta$. The three dots are the punctures, and the dashed part is on the back side.}
\label{fig-S13donut}
\end{figure}
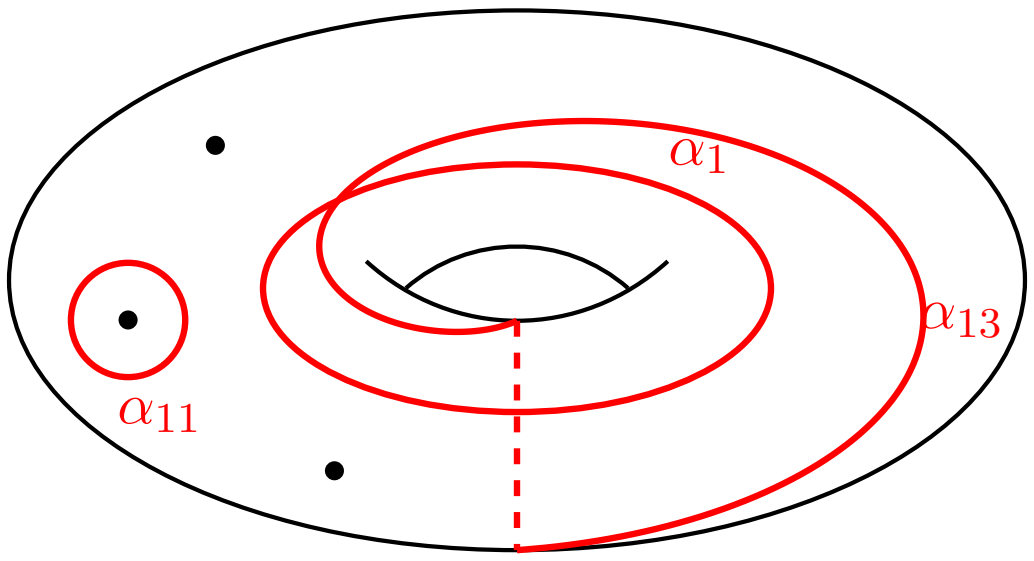

\noindent {\bf Symmetry.} The symmetry group of $\Delta$ has $36$ elements, $18$ of which are orientation preserving. It is generated by the rotation $\rho$ of the hexagon by $\pi/3$, a translation $\theta$ of the torus which permutes the three punctures cyclically, both orientation preserving, and the reflection $\sigma$ of the hexagon in the horizontal axis, which is orientation reversing:
\[ \rho= (1\, 4\, 8\, 9\, 7\, 2)(3\, 5\, 6), \quad \theta= (1\, 6\, 9)(2\, 8\, 5)(3\, 4\, 7), \quad \sigma = (1\, 7)(3\, 6)(4\, 9).\]
The induced permutations of the indices of the generators are respectively
\[ (1\, 4\, 8\, 9\, 7\, 2)(3\, 5\, 6)(10\, 14\, 13)(11\, 12), \quad (1\, 6\, 9)(2\, 8\, 5)(3\, 4\, 7)(11\, 15\, 12), \quad (1\, 7)(3\, 6)(4\, 9)(10\, 14).\]
There are only $3$ orbits of generators,
\[ \{\alpha_1, \dots, \alpha_9\}, \quad \{\alpha_{10}, \alpha_{13}, \alpha_{14}\}, \quad \{\alpha_{11}, \alpha_{12}, \alpha_{15}\}.\]
Representatives $\alpha_1, \alpha_{13}, \alpha_{11}$ of the three orbits are shown in Figure \ref{fig-S13donut}. The curves $\alpha_1$ and $\alpha_{13}$ intersect at one point, and both are disjoint from $\alpha_{11}$.

\smallskip

\noindent {\bf The relations.} Up to symmetry there are
\begin{itemize}
\item $3$ generators, $\alpha_1, \alpha_{13}, \alpha_{11}$;
\item $5$ trivial pair relations, which are the orbits of the $48$ pairs of disjoint curves, with representatives
\[ (1,6), \ (1,11), \ (1,12), \ (10,11), \ (11,12);\]
\item $5$ non-trivial pair relations, which are the orbits of the remaining $57$ pairs, with representatives
\[ (1,2), \ (1,7), \ (1,10), \ (1,13), \ (10,13),\]
whose orbits have $18, 9, 9, 18, 3$ elements respectively;
\item $4$ lattice relations, which are the orbits of the $24$ kernel pairs, with representatives
\[ z_{11} z_{12} \leftrightarrow z_3 z_5 z_6, \quad z_{10} z_{13} \leftrightarrow z_3 z_4 z_7, \quad z_2 z_4 z_{12} \leftrightarrow z_1 z_6 z_{10}, \quad z_2 z_3 z_4 z_5 \leftrightarrow z_1 z_{10} z_{11},\]
whose orbits have $3,3,9,9$ elements respectively.
\end{itemize}
Thus the $129$ relations of the presentation are obtained from $14$ relations by the symmetries, and only $9$ of these $14$ relations are non-trivial. For the $9$ pairs in the orbit of $(1,10)$ we have $P_{ij}=0$ but the curves intersect, at two points. The loops $\alpha_{11}, \alpha_{12}, \alpha_{15}$ around the punctures are central.

The $5$ non-trivial pair relations are
{\allowdisplaybreaks
\begin{align*}
\alpha_{1} \alpha_{2} - q^{-2} \alpha_{2} \alpha_{1} &= q^{-1}(q^2-q^{-2}) \alpha_{3} \\
\alpha_{1} \alpha_{7} - q^{-2} \alpha_{7} \alpha_{1} &= q^{-1}(q^2-q^{-2}) \alpha_{13} \\
\alpha_{1} \alpha_{10} - \alpha_{10} \alpha_{1} &=  - (q^2-q^{-2}) \alpha_{2} \alpha_{5} + (q^2-q^{-2}) \alpha_{3} \alpha_{4} \\
\alpha_{1} \alpha_{13} - q^{2} \alpha_{13} \alpha_{1} &=  - q(q^2-q^{-2}) \alpha_{7} \\
\alpha_{10} \alpha_{13} - q^{-6} \alpha_{13} \alpha_{10} &= q^{-3}(q^2-q^{-2}) \alpha_{3} \alpha_{15} + q^{-3}(q^2-q^{-2}) \alpha_{4} \alpha_{12} + q^{-3}(q^2-q^{-2}) \alpha_{7} \alpha_{11} \\
 & \quad + (1-q^{-8}) \alpha_{1} \alpha_{8} + (q^{2}-q^{-6}) \alpha_{2} \alpha_{9} + (q^{2}-q^{-6}) \alpha_{5} \alpha_{6} \\
 & \quad - (q+2q^{-3})(q^2-q^{-2}) \alpha_{14}
\end{align*}}
The $4$ lattice relations are
{\allowdisplaybreaks
\begin{align*}
\alpha_{11} \alpha_{12} - q \alpha_{3} \alpha_{5} \alpha_{6} &=  - q^{2} \alpha_{3} \alpha_{14} - q^{-2} \alpha_{5} \alpha_{13} - q^{2} \alpha_{6} \alpha_{10} + \alpha_{1} \alpha_{9} + \alpha_{2} \alpha_{8} + (q^{4}-1+q^{-4}) \alpha_{4} \alpha_{7} \\
 & \quad + (q^{2}+q^{-2}) \alpha_{15} \\[3pt]
q^{3} \alpha_{10} \alpha_{13} - \alpha_{3} \alpha_{4} \alpha_{7} &= q^{2} \alpha_{3} \alpha_{15} + q^{2} \alpha_{4} \alpha_{12} + q^{2} \alpha_{7} \alpha_{11} + q^{3} \alpha_{1} \alpha_{8} + q^{5} \alpha_{2} \alpha_{9} \\
 & \quad + q^{5} \alpha_{5} \alpha_{6} - (q^{6}+q^{2}) \alpha_{14} \\[3pt]
q^{-1} \alpha_{2} \alpha_{4} \alpha_{12} - \alpha_{1} \alpha_{6} \alpha_{10} &=  - q^{-2} \alpha_{1} \alpha_{2} \alpha_{8} - q^{2} \alpha_{1} \alpha_{4} \alpha_{7} - q^{-2} \alpha_{2} \alpha_{5} \alpha_{6} - q^{2} \alpha_{3} \alpha_{4} \alpha_{6} \\
 & \quad + q^{-2} \alpha_{10} \alpha_{12} - \alpha_{1} \alpha_{15} + q^{-1} \alpha_{2} \alpha_{14} + q \alpha_{4} \alpha_{13} \\
 & \quad - \alpha_{6} \alpha_{11} + q^{3} \alpha_{3} \alpha_{8} + q^{-3} \alpha_{5} \alpha_{7} - (q^{2}+q^{-2}) \alpha_{9} \\[3pt]
\alpha_{2} \alpha_{3} \alpha_{4} \alpha_{5} - \alpha_{1} \alpha_{10} \alpha_{11} &= q \alpha_{2} \alpha_{4} \alpha_{10} - q^{-2} \alpha_{2} \alpha_{5} \alpha_{11} - q^{2} \alpha_{3} \alpha_{4} \alpha_{11} + q^{-1} \alpha_{3} \alpha_{5} \alpha_{10} \\
 & \quad + q^{-1} \alpha_{1} \alpha_{2} \alpha_{3} + q \alpha_{1} \alpha_{4} \alpha_{5} - \alpha_{10}^{2} - \alpha_{11}^{2} - \alpha_{1}^{2} \\
 & \quad - q^{-4} \alpha_{2}^{2} + (-2+q^{-4}) \alpha_{3}^{2} - q^{4} \alpha_{4}^{2} \\
 & \quad - q^{-4} \alpha_{5}^{2} + (q^{4}+2+q^{-4})
\end{align*}}

\smallskip

\noindent {\bf Known presentations.} To our knowledge, a presentation of $\mathscr{S}(S_{1,3})$ was not known.

\subsection{The surface of genus $2$ with one puncture $S_{2,1}$} \label{ss-S21}
An ideal triangulation of the surface $S_{2,1}$ of genus $2$ with one puncture has $9$ edges and $6$ faces. There are exactly $9$ ideal triangulations. Exactly one of them is minimal, with $s=15$ and $t=24$; for the other triangulations $s$ is $17$, $20$, or $22$. For example, the triangulation obtained from the octagon with sides $a, b, a^{-1}, b^{-1}, c, d, c^{-1}, d^{-1}$ by drawing all the diagonals from one vertex has $s=22$ and $t=63$, which gives $22$ generators and $294$ relations.

\smallskip

\begin{figure}[htpb]
\centering
\begin{tikzpicture}[scale=1.1, sarr/.style={postaction={decorate}, decoration={markings, mark=at position 0.55 with {\arrow{stealth}}}}]
\foreach \k in {0,...,5} \coordinate (w\k) at ({90+60*\k}:2.4);
\foreach \k/\j/\l in {0/1/4,1/2/5,2/3/6,3/4/7,4/5/8,5/0/9} {
  \draw[thick, sarr] (w\k) -- (w\j);
  \node at ({120+60*\k}:2.4) {$\l$};
}
\draw (w0) -- (w2) node[pos=0.5, fill=white, inner sep=1.5pt] {$1$};
\draw (w2) -- (w4) node[pos=0.5, fill=white, inner sep=1.5pt] {$2$};
\draw (w4) -- (w0) node[pos=0.5, fill=white, inner sep=1.5pt] {$3$};
\foreach \k in {0,...,5} \draw[fill=white] (w\k) circle (0.07);
\begin{scope}[xshift=5cm, yshift=1.3cm]
\foreach \k in {0,1,2} \coordinate (u\k) at ({90+120*\k}:1.1);
\foreach \k/\j/\l in {0/1/4,1/2/6,2/0/8} {
  \draw[thick, sarr] (u\j) -- (u\k);
  \node at ({150+120*\k}:0.85) {$\l$};
}
\foreach \k in {0,1,2} \draw[fill=white] (u\k) circle (0.07);
\end{scope}
\begin{scope}[xshift=5cm, yshift=-1.5cm]
\foreach \k in {0,1,2} \coordinate (t\k) at ({90+120*\k}:1.1);
\foreach \k/\j/\l in {0/1/5,1/2/9,2/0/7} {
  \draw[thick, sarr] (t\j) -- (t\k);
  \node at ({150+120*\k}:0.85) {$\l$};
}
\foreach \k in {0,1,2} \draw[fill=white] (t\k) circle (0.07);
\end{scope}
\end{tikzpicture}
\caption{The ideal triangulation $\Delta$ of $S_{2,1}$.}
\label{fig-D1}
\end{figure}
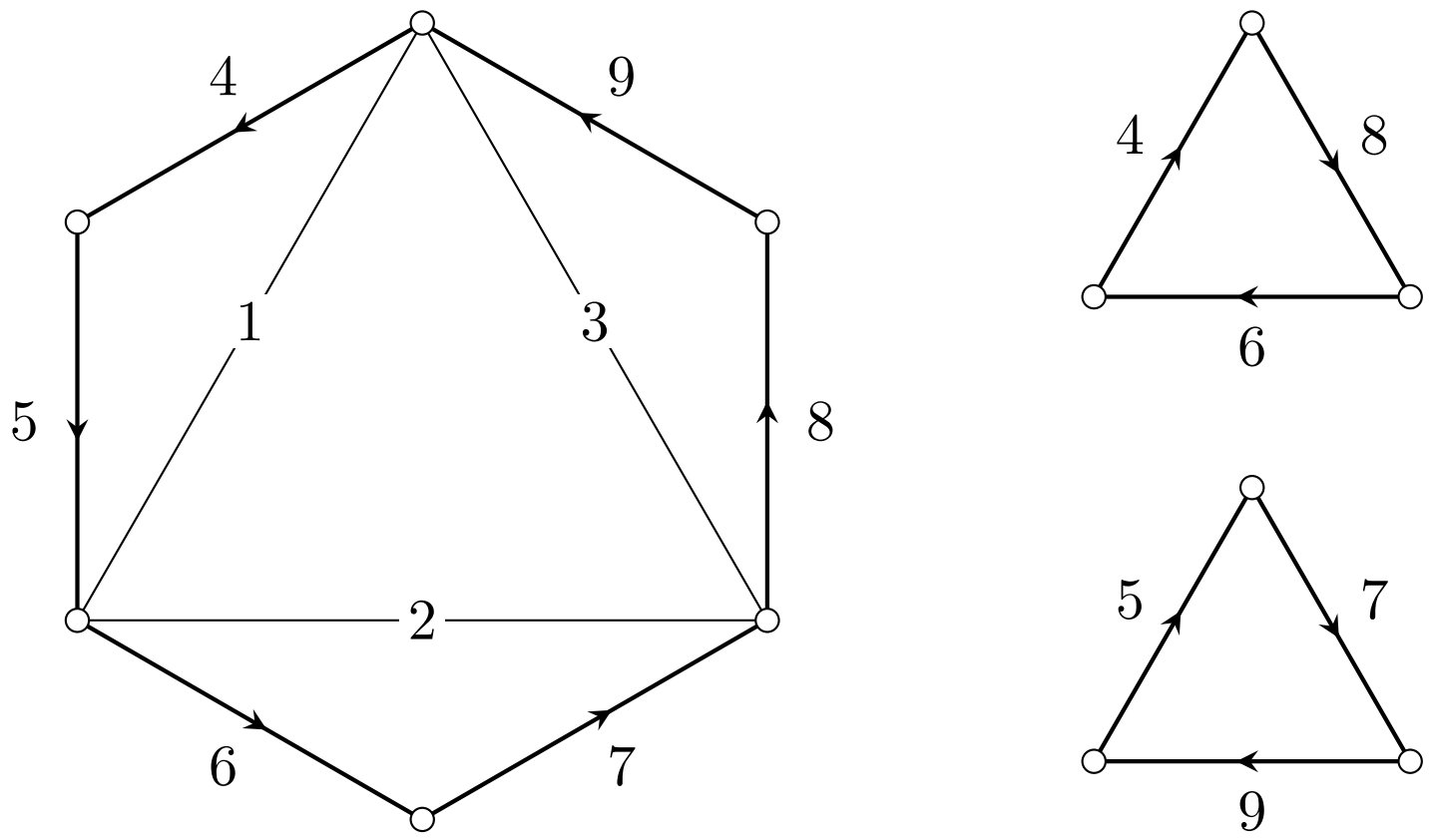

\noindent {\bf The triangulation.} We use the minimal triangulation $\Delta$, whose faces are
\[ (1,2,3), \ (1,4,5), \ (2,6,7), \ (3,8,9), \ (4,6,8), \ (5,9,7). \]
It is shown in Figure \ref{fig-D1}. There $S_{2,1}$ is obtained from the hexagon and the two triangles, with the vertices removed, by identifying the sides having the same label, so that the arrows match. All the vertices become the puncture. The four triangles of the hexagon are the first four faces of the list, and the two other triangles are the last two faces.

\smallskip

\noindent {\bf The generators.} The Hilbert basis of $\Lambda$ consists of the columns $\bbe_1, \dots, \bbe_{15}$, from left to right, of the following matrix, whose rows correspond to the edges $1, \dots, 9$:
\[
\left(
\begin{array}{ccccccccccccccc}
0&0&0&0&0&1&1&1&1&0&0&1&1&1&1\\
0&0&0&1&1&0&0&1&1&1&1&0&0&1&1\\
0&0&0&1&1&1&1&0&0&1&1&1&1&0&0\\
0&1&1&0&0&0&1&0&1&1&1&0&1&0&1\\
0&1&1&0&0&1&0&1&0&1&1&1&0&1&0\\
1&0&1&0&1&0&0&0&1&0&1&1&1&1&0\\
1&0&1&1&0&0&0&1&0&1&0&1&1&0&1\\
1&1&0&0&1&0&1&0&0&1&0&1&0&1&1\\
1&1&0&1&0&1&0&0&0&0&1&0&1&1&1
\end{array}
\right)
\]
The degrees are $\deg(\bbe_i)=4$ for $i=1, \dots, 9$ and $\deg(\bbe_i)=6$ for $i=10, \dots, 15$. Among the $105$ pairs $i<j$ there are $42$ pairs with $P_{ij}=0$, $60$ pairs with $P_{ij}=\pm 2$, and $3$ pairs with $P_{ij}=\pm 4$. A minimal generating set of kernel pairs consists of the following $24$ pairs:
\begin{align*}
\text{degree } 12: \quad & z_{13} z_{14} \leftrightarrow z_1 z_6 z_9, \quad z_{11} z_{15} \leftrightarrow z_2 z_4 z_9, \quad z_{10} z_{14} \leftrightarrow z_2 z_5 z_8, \\
& z_{10} z_{13} \leftrightarrow z_3 z_4 z_7, \quad z_{11} z_{12} \leftrightarrow z_3 z_5 z_6, \quad z_{12} z_{15} \leftrightarrow z_1 z_7 z_8, \\
\text{degree } 14: \quad & z_2 z_4 z_{12} \leftrightarrow z_1 z_6 z_{10}, \quad z_3 z_4 z_{14} \leftrightarrow z_1 z_8 z_{11}, \quad z_3 z_5 z_{15} \leftrightarrow z_1 z_9 z_{10}, \\
& z_2 z_8 z_{13} \leftrightarrow z_3 z_6 z_{15}, \quad z_4 z_7 z_{14} \leftrightarrow z_5 z_6 z_{15}, \quad z_4 z_9 z_{12} \leftrightarrow z_5 z_8 z_{13}, \\
& z_7 z_8 z_{11} \leftrightarrow z_6 z_9 z_{10}, \quad z_3 z_7 z_{14} \leftrightarrow z_2 z_9 z_{12}, \quad z_1 z_7 z_{11} \leftrightarrow z_2 z_5 z_{13}, \\
\text{degree } 16: \quad & z_2 z_3 z_4 z_5 \leftrightarrow z_1 z_{10} z_{11}, \quad z_1 z_3 z_6 z_7 \leftrightarrow z_2 z_{12} z_{13}, \quad z_1 z_5 z_6 z_8 \leftrightarrow z_4 z_{12} z_{14}, \\
& z_1 z_2 z_8 z_9 \leftrightarrow z_3 z_{14} z_{15}, \quad z_2 z_4 z_7 z_8 \leftrightarrow z_6 z_{10} z_{15}, \quad z_3 z_5 z_7 z_8 \leftrightarrow z_9 z_{10} z_{12}, \\
& z_3 z_4 z_6 z_9 \leftrightarrow z_8 z_{11} z_{13}, \quad z_2 z_5 z_6 z_9 \leftrightarrow z_7 z_{11} z_{14}, \quad z_1 z_4 z_7 z_9 \leftrightarrow z_5 z_{13} z_{15}.
\end{align*}
Each of these $24$ pairs is not a consequence of the other $23$ pairs. Since the toric ideal of $\Lambda$ is homogeneous with respect to the $\Lambda$-grading, this shows that $t=24$ is the minimal number of elements of a generating set of kernel pairs. Thus the presentation has $15$ generators and $105 + 24 = 129$ relations.

\smallskip

\begin{figure}[htpb]
\centering
\begin{tikzpicture}[scale=0.62]
\def\DeltaOneBase{
\foreach \k in {0,...,5} \coordinate (w\k) at ({90+60*\k}:2.4);
\foreach \k/\j/\l in {0/1/4,1/2/5,2/3/6,3/4/7,4/5/8,5/0/9} {
  \draw (w\k) -- (w\j);
  \node at ({120+60*\k}:2.5) {\scriptsize $\l$};
}
\draw (w0) -- (w2) node[pos=0.3, fill=white, inner sep=1pt] {\scriptsize $1$};
\draw (w2) -- (w4) node[pos=0.3, fill=white, inner sep=1pt] {\scriptsize $2$};
\draw (w4) -- (w0) node[pos=0.3, fill=white, inner sep=1pt] {\scriptsize $3$};
\foreach \k in {0,1,2} \coordinate (u\k) at ($(4.6,1.3)+({90+120*\k}:1.1)$);
\foreach \k/\j/\l in {0/1/4,1/2/6,2/0/8} {
  \draw (u\k) -- (u\j);
  \node at ($(4.6,1.3)+({150+120*\k}:0.95)$) {\scriptsize $\l$};
}
\foreach \k in {0,1,2} \coordinate (t\k) at ($(4.6,-1.5)+({90+120*\k}:1.1)$);
\foreach \k/\j/\l in {0/1/5,1/2/9,2/0/7} {
  \draw (t\k) -- (t\j);
  \node at ($(4.6,-1.5)+({150+120*\k}:0.95)$) {\scriptsize $\l$};
}
}
\begin{scope}[xshift=0cm, yshift=0cm]
\DeltaOneBase
\draw[red, very thick] ($(w2)!0.5!(w3)$) -- ($(w3)!0.5!(w4)$);
\draw[red, very thick] ($(w4)!0.5!(w5)$) -- ($(w5)!0.5!(w0)$);
\draw[red, very thick] ($(u1)!0.5!(u2)$) -- ($(u2)!0.5!(u0)$);
\draw[red, very thick] ($(t1)!0.5!(t2)$) -- ($(t2)!0.5!(t0)$);
\node at (1.6,-2.9) {$\alpha_{1}$};
\end{scope}
\begin{scope}[xshift=10.5cm, yshift=0cm]
\DeltaOneBase
\draw[red, very thick] ($(w2)!0.5!(w4)$) -- ($(w4)!0.5!(w0)$);
\draw[red, very thick] ($(w2)!0.5!(w3)$) -- ($(w4)!0.5!(w2)$);
\draw[red, very thick] ($(w4)!0.5!(w5)$) -- ($(w0)!0.5!(w4)$);
\draw[red, very thick] ($(u1)!0.5!(u2)$) -- ($(u2)!0.5!(u0)$);
\node at (1.6,-2.9) {$\alpha_{5}$};
\end{scope}
\begin{scope}[xshift=0cm, yshift=-7cm]
\DeltaOneBase
\draw[red, very thick] ($(w0)!0.5!(w2)$) -- ($(w4)!0.5!(w0)$);
\draw[red, very thick] ($(w1)!0.5!(w2)$) -- ($(w2)!0.5!(w0)$);
\draw[red, very thick] ($(w2)!0.5!(w3)$) -- ($(w3)!0.5!(w4)$);
\draw[red, very thick] ($(w4)!0.5!(w5)$) -- ($(w0)!0.5!(w4)$);
\draw[red, very thick] ($(u1)!0.5!(u2)$) -- ($(u2)!0.5!(u0)$);
\draw[red, very thick] ($(t0)!0.5!(t1)$) -- ($(t2)!0.5!(t0)$);
\node at (1.6,-2.9) {$\alpha_{12}$};
\end{scope}
\begin{scope}[xshift=10.5cm, yshift=-7cm]
\DeltaOneBase
\draw[red, very thick] ($(w0)!0.5!(w2)$) -- ($(w4)!0.5!(w0)$);
\draw[red, very thick] ($(w0)!0.5!(w1)$) -- ($(w2)!0.5!(w0)$);
\draw[red, very thick] ($(w2)!0.5!(w3)$) -- ($(w3)!0.5!(w4)$);
\draw[red, very thick] ($(w5)!0.5!(w0)$) -- ($(w0)!0.5!(w4)$);
\draw[red, very thick] ($(u0)!0.5!(u1)$) -- ($(u1)!0.5!(u2)$);
\draw[red, very thick] ($(t1)!0.5!(t2)$) -- ($(t2)!0.5!(t0)$);
\node at (1.6,-2.9) {$\alpha_{13}$};
\end{scope}
\end{tikzpicture}
\caption{The curves $\alpha_1, \alpha_5, \alpha_{12}, \alpha_{13}$, in red, representing the four orbits of generators. The triangulation $\Delta$ is drawn as in Figure \ref{fig-D1}.}
\label{fig-gens}
\end{figure}
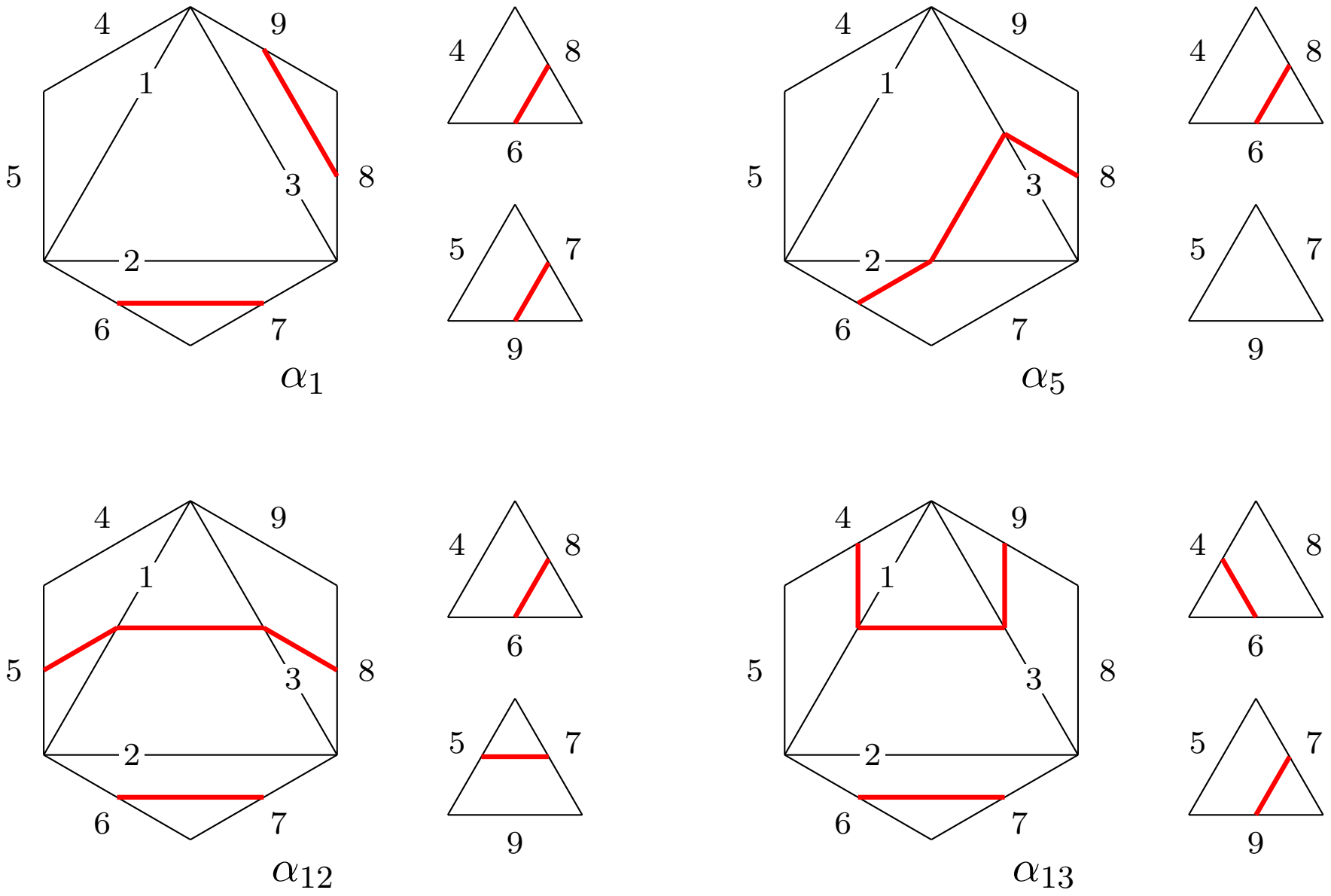

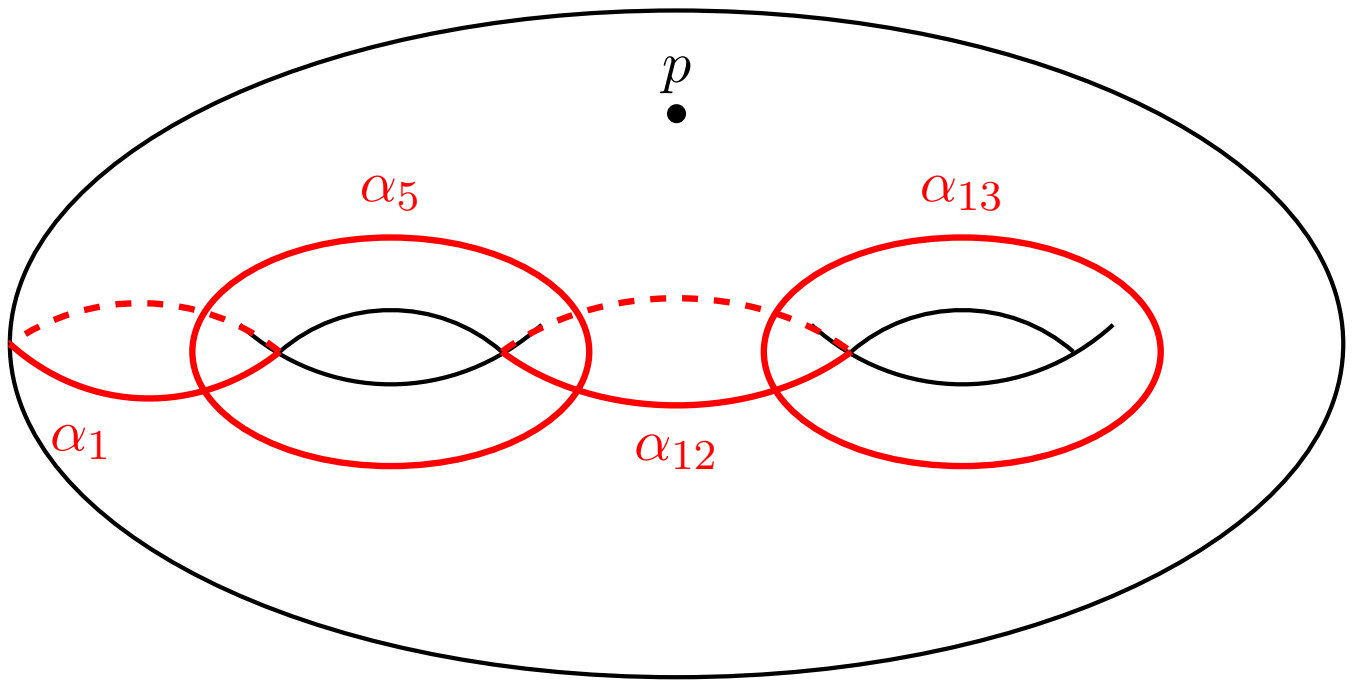
\begin{figure}[htpb]
\centering
\begin{tikzpicture}[scale=1.05]
\draw[thick] (0,0) ellipse (4.2 and 2.1);
\foreach \h in {-1.8,1.8} {
  \draw[thick] (\h-0.95,0.12) .. controls (\h-0.4,-0.38) and (\h+0.4,-0.38) .. (\h+0.95,0.12);
  \draw[thick] (\h-0.7,-0.05) .. controls (\h-0.3,0.3) and (\h+0.3,0.3) .. (\h+0.7,-0.05);
}
\draw[red, very thick] (-2.5,-0.05) .. controls (-3,-0.45) and (-3.7,-0.45) .. (-4.2,0);
\draw[red, very thick, dashed] (-2.5,-0.05) .. controls (-3,0.35) and (-3.7,0.35) .. (-4.2,0);
\node[red] at (-3.75,-0.62) {$\alpha_1$};
\draw[red, very thick] (-1.8,-0.05) ellipse (1.25 and 0.72);
\node[red] at (-1.8,0.95) {$\alpha_5$};
\draw[red, very thick] (-1.1,-0.05) .. controls (-0.5,-0.5) and (0.5,-0.5) .. (1.1,-0.05);
\draw[red, very thick, dashed] (-1.1,-0.05) .. controls (-0.5,0.4) and (0.5,0.4) .. (1.1,-0.05);
\node[red] at (0,-0.68) {$\alpha_{12}$};
\draw[red, very thick] (1.8,-0.05) ellipse (1.25 and 0.72);
\node[red] at (1.8,0.95) {$\alpha_{13}$};
\fill (0,1.45) circle (0.06) node[above] {$p$};
\end{tikzpicture}
\caption{The curves $\alpha_1, \alpha_5, \alpha_{12}, \alpha_{13}$ on the surface of genus $2$. The dashed parts are on the back side. For $S_{2,1}$ the point $p$ is removed.}
\label{fig-donut}
\end{figure}

\noindent {\bf Symmetry.} The symmetry group of $\Delta$ has $6$ elements and is isomorphic to the symmetric group $S_3$. It is generated by
\[ \rho = (1\, 2\, 3)(4\, 6\, 8)(5\, 7\, 9) \quad \text{and} \quad \sigma= (1\, 4)(2\, 8)(3\, 6)(7\, 9),\]
where $\rho$, which in Figure \ref{fig-D1} is the rotation of the hexagon by $2\pi/3$, is orientation preserving, and $\sigma$ is orientation reversing. The induced permutations of the indices of the generators are respectively
\[ (1\, 2\, 3)(4\, 6\, 8)(5\, 7\, 9)(10\, 13\, 14)(11\, 12\, 15) \quad \text{and} \quad (1\, 4)(2\, 8)(3\, 6)(7\, 9)(10\, 14)(11\, 12).\]
The set of the $24$ kernel pairs above is invariant under the symmetry group. There are $4$ orbits of generators,
\[ \{\alpha_1, \alpha_2, \alpha_3, \alpha_4, \alpha_6, \alpha_8\}, \quad \{\alpha_5, \alpha_7, \alpha_9\}, \quad \{\alpha_{10}, \alpha_{13}, \alpha_{14}\}, \quad \{\alpha_{11}, \alpha_{12}, \alpha_{15}\}. \]
Representatives $\alpha_1, \alpha_5, \alpha_{12}, \alpha_{13}$ of the four orbits are shown in Figure \ref{fig-gens}. The curves $\alpha_1$ and $\alpha_5$ intersect the edges of $\Delta$ at $4$ points, and $\alpha_{12}$ and $\alpha_{13}$ at $6$ points. These four representatives are chosen so that they form a chain: the geometric intersection numbers are
\[ I(\alpha_1, \alpha_5) = I(\alpha_5, \alpha_{12}) = I(\alpha_{12}, \alpha_{13}) =1, \quad I(\alpha_1, \alpha_{12}) = I(\alpha_1, \alpha_{13}) = I(\alpha_5, \alpha_{13}) =0.\]
A regular neighborhood of the union of a chain of four curves is a surface of genus $2$ with one boundary component. Hence its complement in $S_{2,1}$ is a punctured disk, and there is a homeomorphism from $S_{2,1}$ onto the standard surface of genus $2$ with one puncture which maps the four curves to the standard chain of Figure \ref{fig-donut}.

\smallskip

\noindent {\bf The relations.} Up to symmetry there are
\begin{itemize}
\item $4$ generators, $\alpha_1, \alpha_5, \alpha_{12}, \alpha_{13}$;
\item $8$ trivial pair relations, which are the orbits of the $39$ pairs of disjoint curves, with representatives
\[ (1,2), \ (1,6), \ (1,7), \ (1,12), \ (1,13), \ (5,10), \ (5,13), \ (10,12);\]
\item $14$ non-trivial pair relations, which are the orbits of the remaining $66$ pairs, with representatives
\begin{align*}
& (1,4), \ (1,5), \ (1,8), \ (1,9), \ (1,10), \ (1,11), \ (1,14), \ (1,15), \\
& (5,7), \ (5,11), \ (5,15), \ (10,11), \ (10,13), \ (11,12).
\end{align*}
\item $6$ lattice relations, which are the orbits of the $24$ kernel pairs, with representatives
\begin{align*}
& z_{11} z_{12} \leftrightarrow z_3 z_5 z_6, \quad z_{10} z_{13} \leftrightarrow z_3 z_4 z_7, \quad z_2 z_4 z_{12} \leftrightarrow z_1 z_6 z_{10}, \\
& z_1 z_7 z_{11} \leftrightarrow z_2 z_5 z_{13}, \quad z_2 z_3 z_4 z_5 \leftrightarrow z_1 z_{10} z_{11}, \quad z_1 z_4 z_7 z_9 \leftrightarrow z_5 z_{13} z_{15},
\end{align*}
whose orbits have respectively $3, 3, 3, 6, 6, 3$ elements.
\end{itemize}
Thus the $129$ relations of the presentation are obtained from $28$ relations by the symmetries, and only $20$ of these $28$ relations are non-trivial. For the three pairs $(5,15), (7,11), (9,12)$, which form one orbit, we have $P_{ij}=0$ but the pair relation is not trivial.

The $14$ non-trivial pair relations are
{\allowdisplaybreaks
\begin{align*}
\alpha_{1} \alpha_{4} - q^{-2} \alpha_{4} \alpha_{1} &= q^{-1}(q^2-q^{-2}) \alpha_{5} \\
\alpha_{1} \alpha_{5} - q^{2} \alpha_{5} \alpha_{1} &=  - q(q^2-q^{-2}) \alpha_{4} \\
\alpha_{1} \alpha_{8} - q^{-2} \alpha_{8} \alpha_{1} &= q^{-1}(q^2-q^{-2}) \alpha_{14} \\
\alpha_{1} \alpha_{9} - q^{2} \alpha_{9} \alpha_{1} &=  - q(q^2-q^{-2}) \alpha_{15} \\
\alpha_{1} \alpha_{10} - q^{-2} \alpha_{10} \alpha_{1} &= q^{-2}(q^2-q^{-2}) \alpha_{2} \alpha_{5} - q^{-3}(q^2-q^{-2}) \alpha_{11} \\
\alpha_{1} \alpha_{11} - q^{2} \alpha_{11} \alpha_{1} &=  - q^{2}(q^2-q^{-2}) \alpha_{2} \alpha_{4} + q^{3}(q^2-q^{-2}) \alpha_{10} \\
\alpha_{1} \alpha_{14} - q^{2} \alpha_{14} \alpha_{1} &=  - q(q^2-q^{-2}) \alpha_{8} \\
\alpha_{1} \alpha_{15} - q^{-2} \alpha_{15} \alpha_{1} &= q^{-1}(q^2-q^{-2}) \alpha_{9} \\
\alpha_{5} \alpha_{7} - q^{-2} \alpha_{7} \alpha_{5} &= q^{-1}(q^2-q^{-2}) \alpha_{9} \\
\alpha_{5} \alpha_{11} - q^{2} \alpha_{11} \alpha_{5} &=  - q(q^2-q^{-2}) \alpha_{2} \\
\alpha_{5} \alpha_{15} - \alpha_{15} \alpha_{5} &=  - (q^2-q^{-2}) \alpha_{1} \alpha_{7} + (q^2-q^{-2}) \alpha_{4} \alpha_{9} \\
\alpha_{10} \alpha_{11} - q^{-2} \alpha_{11} \alpha_{10} &= (q^2-q^{-2}) \alpha_{4} \alpha_{5} - q(q^2-q^{-2}) \alpha_{1} \\
\alpha_{10} \alpha_{13} - q^{2} \alpha_{13} \alpha_{10} &=  - q(q^2-q^{-2}) \alpha_{7} \alpha_{11} + q^{-1}(q^2-q^{-2}) \alpha_{2} \alpha_{9} + q^{3}(q^2-q^{-2}) \alpha_{5} \alpha_{6} \\
 & \quad + q(q^2-q^{-2}) \alpha_{14} \\
\alpha_{11} \alpha_{12} - q^{-4} \alpha_{12} \alpha_{11} &= q^{-1}(q^2-q^{-2}) \alpha_{3} \alpha_{14} + q^{-3}(q^2-q^{-2}) \alpha_{6} \alpha_{10} - q^{-1}(q^2-q^{-2}) \alpha_{1} \alpha_{9} \\
 & \quad + (q^{2}-q^{-6}) \alpha_{2} \alpha_{8} - q^{-3}(q^2-q^{-2}) \alpha_{4} \alpha_{7} + 2q^{-2}(q^2-q^{-2}) \alpha_{15}
\end{align*}}
The $6$ lattice relations are
\begin{align*}
q^{2} \alpha_{11} \alpha_{12} - q \alpha_{3} \alpha_{5} \alpha_{6} &= q^{3} \alpha_{3} \alpha_{14} - q^{2} \alpha_{5} \alpha_{13} + q \alpha_{6} \alpha_{10} - q^{3} \alpha_{1} \alpha_{9} + q^{4} \alpha_{2} \alpha_{8} - q \alpha_{4} \alpha_{7} \\
 & \quad + 2q^{2} \alpha_{15} \\[4pt]
q^{-1} \alpha_{10} \alpha_{13} - \alpha_{3} \alpha_{4} \alpha_{7} &=  - q \alpha_{3} \alpha_{15} - q^{-1} \alpha_{4} \alpha_{12} + q^{-2} \alpha_{7} \alpha_{11} + q \alpha_{1} \alpha_{8} - q^{-4} \alpha_{2} \alpha_{9} - \alpha_{5} \alpha_{6} \\
 & \quad - (q^{2}+q^{-2}) \alpha_{14} \\[4pt]
q \alpha_{2} \alpha_{4} \alpha_{12} - \alpha_{1} \alpha_{6} \alpha_{10} &= q^{3} \alpha_{1} \alpha_{2} \alpha_{8} - \alpha_{1} \alpha_{4} \alpha_{7} - q^{2} \alpha_{2} \alpha_{5} \alpha_{6} + q^{-1} \alpha_{3} \alpha_{4} \alpha_{6} + q^{2} \alpha_{10} \alpha_{12} + q \alpha_{1} \alpha_{15} \\
 & \quad - q^{4} \alpha_{2} \alpha_{14} - \alpha_{4} \alpha_{13} + q^{-1} \alpha_{6} \alpha_{11} + q \alpha_{3} \alpha_{8} + q^{5} \alpha_{5} \alpha_{7} \\
 & \quad - (q^{6}+q^{-2}) \alpha_{9} \\[4pt]
q^{-1} \alpha_{1} \alpha_{7} \alpha_{11} - \alpha_{2} \alpha_{5} \alpha_{13} &= q^{-3} \alpha_{1} \alpha_{2} \alpha_{9} + q \alpha_{1} \alpha_{5} \alpha_{6} + q^{-1} \alpha_{2} \alpha_{4} \alpha_{7} - q^{2} \alpha_{3} \alpha_{5} \alpha_{7} - q^{-1} \alpha_{11} \alpha_{13} \\
 & \quad + q^{-1} \alpha_{1} \alpha_{14} - \alpha_{2} \alpha_{15} + q \alpha_{5} \alpha_{12} - \alpha_{7} \alpha_{10} + q^{3} \alpha_{3} \alpha_{9} - q^{-4} \alpha_{4} \alpha_{6} \\
 & \quad - (q^{2}+q^{-2}) \alpha_{8} \\[4pt]
q \alpha_{2} \alpha_{3} \alpha_{4} \alpha_{5} - q \alpha_{1} \alpha_{10} \alpha_{11} &=  - q^{-1} \alpha_{2} \alpha_{4} \alpha_{10} - q \alpha_{2} \alpha_{5} \alpha_{11} + q^{-2} \alpha_{3} \alpha_{4} \alpha_{11} + q^{2} \alpha_{3} \alpha_{5} \alpha_{10} + q^{2} \alpha_{1} \alpha_{2} \alpha_{3} \\
 & \quad - q^{3} \alpha_{1} \alpha_{4} \alpha_{5} + \alpha_{10}^{2} + \alpha_{11}^{2} + q^{4} \alpha_{1}^{2} + \alpha_{2}^{2} + \alpha_{3}^{2} + q^{-4} \alpha_{4}^{2} \\
 & \quad + q^{4} \alpha_{5}^{2} - (q^{4}+2+q^{-4}) \\[4pt]
q^{2} \alpha_{1} \alpha_{4} \alpha_{7} \alpha_{9} - \alpha_{5} \alpha_{13} \alpha_{15} &=  - q^{-2} \alpha_{1} \alpha_{7} \alpha_{13} + q \alpha_{1} \alpha_{9} \alpha_{15} + q^{-1} \alpha_{4} \alpha_{7} \alpha_{15} - q^{2} \alpha_{4} \alpha_{9} \alpha_{13} + q^{3} \alpha_{1} \alpha_{4} \alpha_{5} \\
 & \quad + q^{3} \alpha_{5} \alpha_{7} \alpha_{9} - \alpha_{13}^{2} - \alpha_{15}^{2} - \alpha_{1}^{2} - \alpha_{4}^{2} - q^{4} \alpha_{5}^{2} - q^{-4} \alpha_{7}^{2} \\
 & \quad - q^{4} \alpha_{9}^{2} + (q^{4}+2+q^{-4})
\end{align*}

\brem \label{r-dp} The loop $\partial_p$ around the puncture $p$ is not one of the generators $\alpha_1, \dots, \alpha_{15}$ of $\mathscr{S}(S_{2,1})$, and it does not have to be added to the set of generators. Indeed, $\partial_p$ intersects each edge of $\Delta$ at two points, hence $\varkappa(\partial_p) = (2,2, \dots, 2)$, which has degree $18$ and is not an element of the Hilbert basis of $\Lambda$, since
\[ (2,2,\dots, 2) = \bbe_{10} + \bbe_{13} + \bbe_{14} = \bbe_{11} + \bbe_{12} + \bbe_{15}.\]
By Theorem \ref{t-C-skein}(b) the product $\alpha_{10} \alpha_{13} \alpha_{14}$ is equal to a power of $q$ times $\partial_p$ modulo $F_{17}(\mathscr{S}(S_{2,1}))$, and by Lemma \ref{l-poly} every element of $F_{17}(\mathscr{S}(S_{2,1}))$ is a polynomial in $\alpha_1, \dots, \alpha_{15}$ of degree at most $17$. Hence $\partial_p$ is a polynomial in $\alpha_1, \dots, \alpha_{15}$. The same is true with $\alpha_{10} \alpha_{13} \alpha_{14}$ replaced by $\alpha_{11} \alpha_{12} \alpha_{15}$. Note that $\{ \alpha_{10}, \alpha_{13}, \alpha_{14}\}$ and $\{\alpha_{11}, \alpha_{12}, \alpha_{15}\}$ are orbits of the symmetry group of $\Delta$, in agreement with the fact that $\partial_p$ is invariant under all the symmetries. The element $\partial_p$ is central, but its centrality is a consequence of the relations of the presentation and is not an additional relation.
\erem
We checked that the element $\partial_p$, expressed as a polynomial in the generators, commutes with all the generators.

\smallskip

\noindent {\bf Known presentations.} A presentation of $\mathscr{S}(S_{2,1})$ over $R$ was obtained in \cite{Chen26}. It also has $15$ generators. By our count it has $132$ relations, which are obtained from $42$ relations by the symmetries used there, while the presentation above has $129$ relations, which are obtained from $28$ relations by the symmetries of $\Delta$.

\subsection{The surfaces $S_{0,4}$, $S_{0,5}$, $S_{0,6}$, $S_{1,2}$, and $S_{1,4}$} \label{ss-other}
For these surfaces we only describe the numbers of generators and relations of the presentation of Theorem \ref{t-pres}, and compare them with the known presentations. All the relations were calculated by the computer program, in less than 15 seconds for each surface; they are not listed here.

\smallskip

\noindent {\bf The sphere with four punctures $S_{0,4}$.} There are exactly $6$ ideal triangulations. Two of them are minimal, with $s=7$ and $t=1$. We use the triangulation of the sphere by the faces of a tetrahedron. The presentation has $7$ generators, which are the $4$ loops around the punctures and the $3$ curves separating two punctures from the two other punctures, and $\binom 72 + 1 = 22$ relations. The symmetry group of the triangulation has $24$ elements, and up to symmetry there are $2$ generators and $4$ relations, two of which are trivial pair relations. This presentation is identical to the presentation of Bullock and Przytycki \cite[Theorem 3 and Corollary 2]{BP00}. Note that the last term of the $q$-commutator relation in \cite[Theorem 3]{BP00} should have the positive sign, as follows from Equation (3) there.

\smallskip

\noindent {\bf The sphere with five punctures $S_{0,5}$.} There are exactly $26$ ideal triangulations. Exactly one of them is minimal, with $s=15$ and $t=20$; for the other triangulations $s$ takes values from $17$ to $23$. For the minimal triangulation the presentation has $15$ generators, which are the $5$ loops around the punctures and, for each of the $10$ pairs of punctures, one curve separating this pair from the three other punctures, and $105 + 20 = 125$ relations. The symmetry group of the triangulation has $4$ elements, and up to symmetry there are $6$ generators and $41$ relations, $23$ of which are trivial pair relations. Presentations of $\mathscr{S}(S_{0,5})$ were obtained in \cite{CL26} over a field and in \cite{Chen25} over $R$. They have the same number of generators, $15$, and the same number of relations, $125$, as our presentation.

\smallskip

\noindent {\bf The sphere with six punctures $S_{0,6}$.} There are exactly $191$ ideal triangulations. For them the number $s$ of generators takes values from $31$ to $72$, and the number $\binom s2 + t$ of relations takes values from $636$ to $3995$. Exactly one triangulation is minimal, with $s=31$ and $t=171$. For it the presentation has $31$ generators, which are the $6$ loops around the punctures, $15$ curves separating a pair of punctures from the four other punctures, and $10$ curves separating the punctures into two subsets of three elements, and $465 + 171 = 636$ relations. A presentation of the skein algebra of the sphere with any number of punctures, over a ground ring in which $q+q^{-1}$ is invertible, was given in \cite{Chen24}.

\smallskip

\noindent {\bf The torus with two punctures $S_{1,2}$.} There are exactly $5$ ideal triangulations. Two of them are minimal, with $s=7$ and $t=1$. For the one we use the presentation has $7$ generators and $\binom 72 + 1 = 22$ relations. The symmetry group of the triangulation has $8$ elements, and up to symmetry there are $3$ generators and $7$ relations, $3$ of which are trivial pair relations. A presentation of $\mathscr{S}(S_{1,2})$ was given by Bullock and Przytycki \cite[Theorem 4]{BP00}. It has the same $7$ generators and the same number of relations, $22$: the $8$ commutation relations there are our trivial pair relations, the $13$ commutator relations there correspond to our non-trivial pair relations, and \cite[Equation (6)]{BP00} corresponds to our lattice relation.

\smallskip

\noindent {\bf The torus with four punctures $S_{1,4}$.} There are exactly $669$ ideal triangulations. For them the number $s$ of generators takes values from $37$ to $72$, and the number $\binom s2 + t$ of relations takes values from $950$ to $3995$. Six triangulations are minimal, with $s=37$ and $t=284$, which gives $666 + 284 = 950$ relations. However, their symmetry groups have at most $4$ elements, and for each of them the number of non-trivial relations up to symmetry is at least $207$. For this reason we use a triangulation which is not minimal but has the largest symmetry group, with $48$ elements. For it $s=40$ and $t=311$, hence the presentation has $40$ generators and $780 + 311 = 1091$ relations, but up to symmetry there are only $5$ generators and $55$ relations, $18$ of which are trivial pair relations. To our knowledge, a presentation of $\mathscr{S}(S_{1,4})$ was not known.

\subsection{The Muller algebra of the torus with one boundary puncture $S_{1,1,1}$} \label{ss-S111}
Let $S_{1,1,1}$ be the torus with one boundary component and one puncture, which is on the boundary. We consider the Muller skein algebra $\mathscr{S}^M(S_{1,1,1})$ of Section \ref{sec-Muller}. Here we use Theorem \ref{t-C-M} instead of Theorem \ref{t-C-skein}.

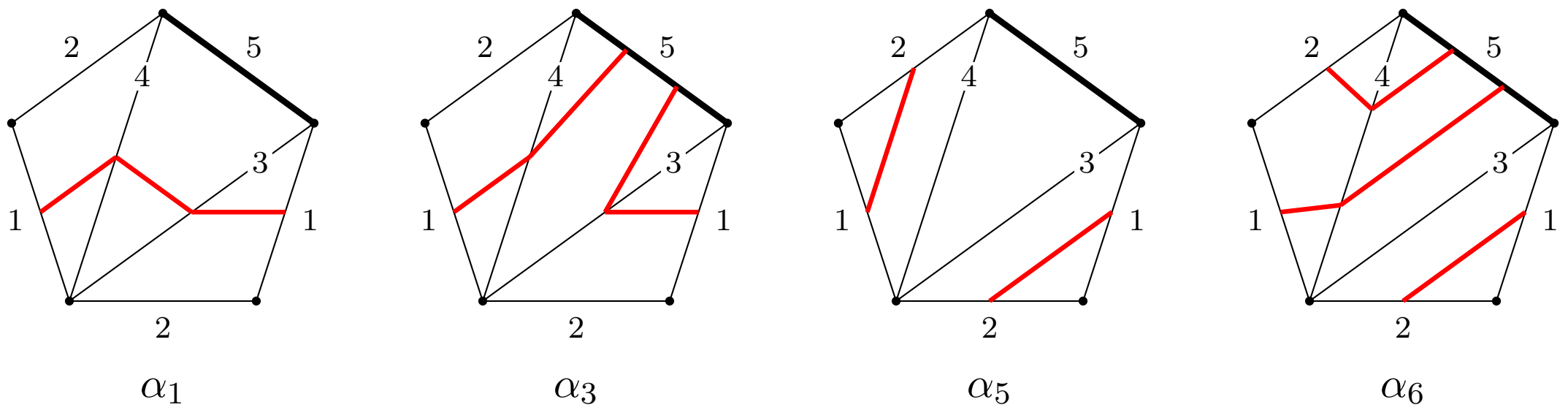
\begin{figure}[htpb]
\centering
\begin{tikzpicture}[scale=0.72]
\def\pentabase{
\foreach \k in {0,...,4} \coordinate (v\k) at ({90+72*\k}:2);
\draw (v0) -- (v1) -- (v2) -- (v3) -- (v4);
\draw[line width=1.6pt] (v4) -- (v0);
\draw (v0) -- (v2) node[pos=0.22, fill=white, inner sep=1pt] {\scriptsize $4$};
\draw (v2) -- (v4) node[pos=0.78, fill=white, inner sep=1pt] {\scriptsize $3$};
\foreach \k/\l in {0/2,1/1,2/2,3/1,4/5} \node at ({126+72*\k}:1.95) {\scriptsize $\l$};
\foreach \k in {0,...,4} \fill (v\k) circle (1.6pt);
}
\begin{scope}[xshift=0cm]
\pentabase
\draw[red, very thick] (-1.539,-0.500) -- (-0.588,0.191);
\draw[red, very thick] (1.539,-0.500) -- (0.363,-0.500);
\draw[red, very thick] (-0.588,0.191) -- (0.363,-0.500);
\node at (0,-2.75) {$\alpha_{1}$};
\end{scope}
\begin{scope}[xshift=5.2cm]
\pentabase
\draw[red, very thick] (-1.539,-0.500) -- (-0.588,0.191);
\draw[red, very thick] (1.539,-0.500) -- (0.363,-0.500);
\draw[red, very thick] (0.363,-0.500) -- (1.268,1.079);
\draw[red, very thick] (0.634,1.539) -- (-0.588,0.191);
\node at (0,-2.75) {$\alpha_{3}$};
\end{scope}
\begin{scope}[xshift=10.4cm]
\pentabase
\draw[red, very thick] (-0.951,1.309) -- (-1.539,-0.500);
\draw[red, very thick] (-0.000,-1.618) -- (1.539,-0.500);
\node at (0,-2.75) {$\alpha_{5}$};
\end{scope}
\begin{scope}[xshift=15.6cm]
\pentabase
\draw[red, very thick] (-0.392,0.794) -- (-0.951,1.309);
\draw[red, very thick] (-1.539,-0.500) -- (-0.784,-0.412);
\draw[red, very thick] (-0.000,-1.618) -- (1.539,-0.500);
\draw[red, very thick] (0.634,1.539) -- (-0.392,0.794);
\draw[red, very thick] (1.268,1.079) -- (-0.784,-0.412);
\node at (0,-2.75) {$\alpha_{6}$};
\end{scope}
\end{tikzpicture}
\caption{Representatives $\alpha_1, \alpha_3, \alpha_5, \alpha_6$ of the four orbits of generators of $\mathscr{S}^M(S_{1,1,1})$, in red. The thick side is the boundary edge.}
\label{fig-S111}
\end{figure}

An ideal triangulation of $S_{1,1,1}$ has $5$ edges, one of which is the boundary edge, and $3$ faces. There is exactly one ideal triangulation $\Delta$. Its faces are
\[ (3,2,1), \quad (1,4,2), \quad (4,3,5),\]
where the edge $5$ is the boundary edge. It is shown in Figure \ref{fig-S111}, where $S_{1,1,1}$ is obtained from the pentagon by identifying the two sides labeled $1$ and the two sides labeled $2$; the side $5$ is the boundary edge, the edges $3$ and $4$ are diagonals, and all the vertices of the pentagon become the puncture.

\smallskip

\noindent {\bf The generators.} The Hilbert basis of $\Lambda$ consists of the columns $\bbe_1, \dots, \bbe_7$ of the matrix
\[
\left(
\begin{array}{ccccccc}
1&0&1&0&1&1&1\\
0&1&0&1&1&1&1\\
1&1&1&1&0&0&2\\
1&1&1&1&0&2&0\\
0&0&2&2&0&2&2
\end{array}
\right)
\]
whose rows correspond to the edges $1, \dots, 5$. The degrees of $\bbe_1, \dots, \bbe_7$ are $3,3,5,5,2,6,6$. A minimal generating set of kernel pairs consists of the two pairs
\[ z_1 z_4 \leftrightarrow z_2 z_3, \quad z_3 z_4 z_5 \leftrightarrow z_6 z_7,\]
of degrees $8$ and $12$. Thus $s=7$ and $t=2$, and the presentation has $7$ generators and $21 + 2 = 23$ relations.

Recall that $\alpha_i = C(\bbe_i)$. The generators $\alpha_1, \alpha_2, \alpha_5$ are closed curves. For $i=3,4,6,7$ the diagram with coordinates $\bbe_i$ is an arc with both end points on the boundary edge, and $\alpha_i$ is $q^{-1/2}$ times the positively ordered arc $\al$ with coordinates $\bbe_i$, since $\omega(\al) = q^{-1} \al$ by \cite[Lemma 6.1]{BKL}.

\smallskip

\noindent {\bf Symmetry.} The symmetry group of $\Delta$ has $2$ elements. The non-trivial element is the orientation reversing symmetry
\[ \sigma = (1\, 2)(3\, 4),\]
which is the reflection of the pentagon of Figure \ref{fig-S111} in the line through the midpoint of the side $5$ and the opposite vertex. As in the case of surfaces without boundary, $\sigma$ induces an $R$-algebra anti-automorphism of $\mathscr{S}^M(S_{1,1,1})$, which maps positively ordered simple diagrams to positively ordered simple diagrams. The induced permutation of the indices of the generators is $(1\, 2)(3\, 4)(6\, 7)$, and $P_{\sigma(i) \sigma(j)} = - P_{ij}$. Each of the two kernel pairs is invariant under $\sigma$. There are $4$ orbits of generators,
\[ \{\alpha_1, \alpha_2\}, \quad \{\alpha_3, \alpha_4\}, \quad \{\alpha_5\}, \quad \{\alpha_6, \alpha_7\}.\]

\smallskip

\noindent {\bf The relations.} Up to symmetry there are
\begin{itemize}
\item $4$ generators, $\alpha_1, \alpha_3, \alpha_5, \alpha_6$;
\item $6$ trivial pair relations, which are the orbits of the $10$ pairs of disjoint diagrams, with representatives
\[ (1,3), \ (3,4), \ (3,6), \ (3,7), \ (5,6), \ (6,7);\]
\item $6$ non-trivial pair relations, which are the orbits of the remaining $11$ pairs, with representatives
\[ (1,2), \ (1,4), \ (1,5), \ (1,6), \ (1,7), \ (3,5);\]
\item $2$ lattice relations.
\end{itemize}
Thus the $23$ relations of the presentation are obtained from $14$ relations by the symmetry $\sigma$.

For a pair of disjoint diagrams the products $\alpha_i \alpha_j$ and $\alpha_j \alpha_i$ differ only by the height order, and by the height exchange relation of \cite[Lemma 6.1]{BKL} the trivial pair relation is
\[ \alpha_i \alpha_j = q^{P_{ij}} \alpha_j \alpha_i.\]
Unlike the case of surfaces without boundary, here $P_{ij}$ might be non-zero for disjoint diagrams: we have $P_{13} = P_{24} = P_{56} = P_{57} =0$, while
\[ P_{34} = -2, \quad P_{36} = P_{46} = -2, \quad P_{37} = P_{47} = 2, \quad P_{67} = 4.\]
The $6$ non-trivial pair relations are
{\allowdisplaybreaks
\begin{align*}
\alpha_{1} \alpha_{2} - q^{-2} \alpha_{2} \alpha_{1} &= q^{-1}(q^2-q^{-2}) \alpha_{5} \\
\alpha_{1} \alpha_{4} - q^{-2} \alpha_{4} \alpha_{1} &= q^{-1}(q^2-q^{-2}) \alpha_{6} \\
\alpha_{1} \alpha_{5} - q^{2} \alpha_{5} \alpha_{1} &=  - q(q^2-q^{-2}) \alpha_{2} \\
\alpha_{1} \alpha_{6} - q^{2} \alpha_{6} \alpha_{1} &=  - q(q^2-q^{-2}) \alpha_{4} \\
\alpha_{1} \alpha_{7} - q^{-2} \alpha_{7} \alpha_{1} &= q^{-2}(q^2-q^{-2}) \alpha_{3} \alpha_{5} - q^{-3}(q^2-q^{-2}) \alpha_{4} \\
\alpha_{3} \alpha_{5} - q^{2} \alpha_{5} \alpha_{3} &=  - q(q^2-q^{-2}) \alpha_{4}
\end{align*}}
The $2$ lattice relations are
{\allowdisplaybreaks
\begin{align*}
q \alpha_{1} \alpha_{4} - q^{-1} \alpha_{2} \alpha_{3} &= q^{2} \alpha_{6} - q^{-2} \alpha_{7} \\[3pt]
q \alpha_{3} \alpha_{4} \alpha_{5} - q^{-2} \alpha_{6} \alpha_{7} &= q^{2} \alpha_{3}^{2} + q^{-2} \alpha_{4}^{2}
\end{align*}}
In each of the relations above the number of the generators $\alpha_3, \alpha_4, \alpha_6, \alpha_7$ is the same in all the monomials; hence the relations remain valid if for $i=3,4,6,7$ we replace $\alpha_i$ by the positively ordered arc with coordinates $\bbe_i$.

\smallskip

\noindent {\bf Known presentations.} To our knowledge, a presentation of $\mathscr{S}^M(S_{1,1,1})$ was not known.

\subsection{The closed surface of genus $2$} \label{ss-S2}
In this subsection we use the notations of Section \ref{sec-closed}. We count the generators and the relations of the presentation of the skein algebra $\mathscr{S}(S_2)$ of the closed surface $S_2$ of genus $2$ given by Theorem \ref{t-closed}. The pair relations and the lattice relations are those of Subsection \ref{ss-S21}; we do not calculate the relations $D_j$ explicitly.

Let $\Delta$ be the ideal triangulation of $S_{2,1}$ of Subsection \ref{ss-S21}, see Figure \ref{fig-D1}. Then $s=15$, and the presentation of $\mathscr{S}(S_{2,1})$ has $\binom{15}{2} + 24 = 129$ relations. Choose $p'$ in the interior of the face $(5,9,7)$ of $\Delta$, and let $\tilde \Delta$ be obtained from $\Delta$ by adding the three edges connecting $p'$ to the three ideal vertices of this face, as in Figure \ref{fig-tri}. Let $c$ be the new edge ending at the vertex of the face opposite to the side $5$. A calculation by Normaliz \cite{Normaliz} shows that the Hilbert basis of $\tilde \Lambda$ has $40$ elements, and for $m=25$ of them the $c$-coordinate is $1$. The degrees of these $25$ elements are $3,5,6,7,8,9,11$, with multiplicities $1,2,4,2,4,6,6$ respectively; the element of degree $3$ is the loop around $p'$. Hence the presentation of $\mathscr{S}(S_2)$ of Theorem \ref{t-closed} has
\[ 15 \ \text{generators and} \ 105 + 24 + 25 = 154 \ \text{relations}.\]
Among the $105$ pair relations there are $39$ trivial ones, see Subsection \ref{ss-S21}. Thus there are $66$ non-trivial pair relations, and altogether $66 + 24 + 25 = 115$ non-trivial relations.

The number $m$ depends on the choice of $\tilde \Delta$ and $c$, and $\tilde \Delta$ does not have to contain $\Delta$. If $\tilde \Delta$ is obtained from $\Delta$ by adding $p'$ in an arbitrary face, and $c$ is an arbitrary new edge, then $m=25$. A computer enumeration shows that, up to orientation preserving homeomorphisms, the surface $\tilde S$ of genus $2$ with two punctures has $368$ ideal triangulations, and the smallest value of $m$, over all of them and all the edges $c$ connecting the two punctures, is $m=16$. It is attained, for example, by the triangulation with faces
\[ (2,6,7), \ (3,8,9), \ (4,6,8), \ (2,12,11), \ (3,10,12), \ (1,10,4), \ (5,7,11), \ (5,1,9),\]
and $c$ the edge $5$. With this choice the presentation of $\mathscr{S}(S_2)$ has $15$ generators and $105+24+16=145$ relations.

\smallskip

\noindent {\bf Symmetry.} Let us return to the first choice of $\tilde \Delta$ and $c$. The six symmetries of $\Delta$, see Subsection \ref{ss-S21}, are induced by homeomorphisms of $S_2$ fixing $p$. Hence they act on $\mathscr{S}(S_2)$ by $R$-algebra automorphisms or anti-automorphisms, the map $\pi$ is equivariant, and $\ker \pi$ is invariant. The face $(5,9,7)$ is invariant under all the six symmetries. The orientation reversing symmetry $\sigma = (1\, 4)(2\, 8)(3\, 6)(7\, 9)$ fixes the side $5$ of this face and exchanges the sides $7$ and $9$. Hence we can assume that $\sigma$ is induced by a homeomorphism which fixes $p'$ and $c$, and exchanges the two other new edges of $\tilde \Delta$. Then $\sigma$ preserves $\tilde \Delta$ and $c$, permutes $v_1, \dots, v_{25}$, and maps the slide of a strand over $p$ to the slide of a strand over $p$. Hence
\[ \sigma(d(v_j)) = d(\sigma(v_j)).\]
Under $\sigma$ the $25$ elements $v_j$ form $14$ orbits: $3$ of them are fixed by $\sigma$, and the remaining $22$ form $11$ orbits of two elements. Together with the count of Subsection \ref{ss-S21} we get the following. Up to symmetry, the presentation of $\mathscr{S}(S_2)$ has $4$ generators, which are the images under $\pi$ of the curves $\alpha_1, \alpha_5, \alpha_{12}, \alpha_{13}$ of Figures \ref{fig-gens} and \ref{fig-donut}, and
\[ 22 + 6 + 14 = 42 \ \text{relations},\]
where $22$ is the number of orbits of pair relations, $6$ is the number of orbits of lattice relations, and $14$ is the number of orbits of the relations $D_j$. Among the $22$ orbits of pair relations there are $8$ orbits of trivial pair relations. Hence, up to symmetry, there are $14$ non-trivial pair relations, and altogether only $14 + 6 + 14 = 34$ non-trivial relations. One of them is simple: for the loop $v_j$ around $p'$ we have $d(v_j) = -q^2 - q^{-2} - \partial_p$, see the remark after Theorem \ref{t-kerpi}. By Remark \ref{r-dp} the loop $\partial_p$ is a polynomial in the generators.

\smallskip

\noindent {\bf Known presentations.} A presentation of $\mathscr{S}(S_2)$ over $R$, in which all the relations are written explicitly, was obtained in \cite{Chen26}. It also has $15$ generators, and by our count it has $148$ relations, while the presentation above, with the optimal choice of $\tilde \Delta$ and $c$, has $145$ relations.

\subsection{The $SL_3$-skein algebra of the sphere with three punctures} \label{ss-SL3S03}
In this subsection we use the notations and conventions of Section \ref{sec-SL3}; in particular the ground ring is $R=\BZ[\hq^{\,\pm 1}]$, where $\hq = q^{1/18}$. Let $\Sigma= S_{0,3}$ be the sphere with three punctures $A, B, C$. We describe the presentation given by Theorem \ref{t-pres} and Theorem \ref{t-C-SL3}. The Hilbert basis and the kernel pairs were computed by Normaliz, and the polynomials $F_{ij}, G_k$ were computed by a computer program implementing the skein relations \eqref{e-FS1}--\eqref{e-FS3}; see Remark \ref{r-S03check}.

\subsubsection{The triangulation and the monoid \texorpdfstring{$\Lambda$}{\unichar{923}}} 
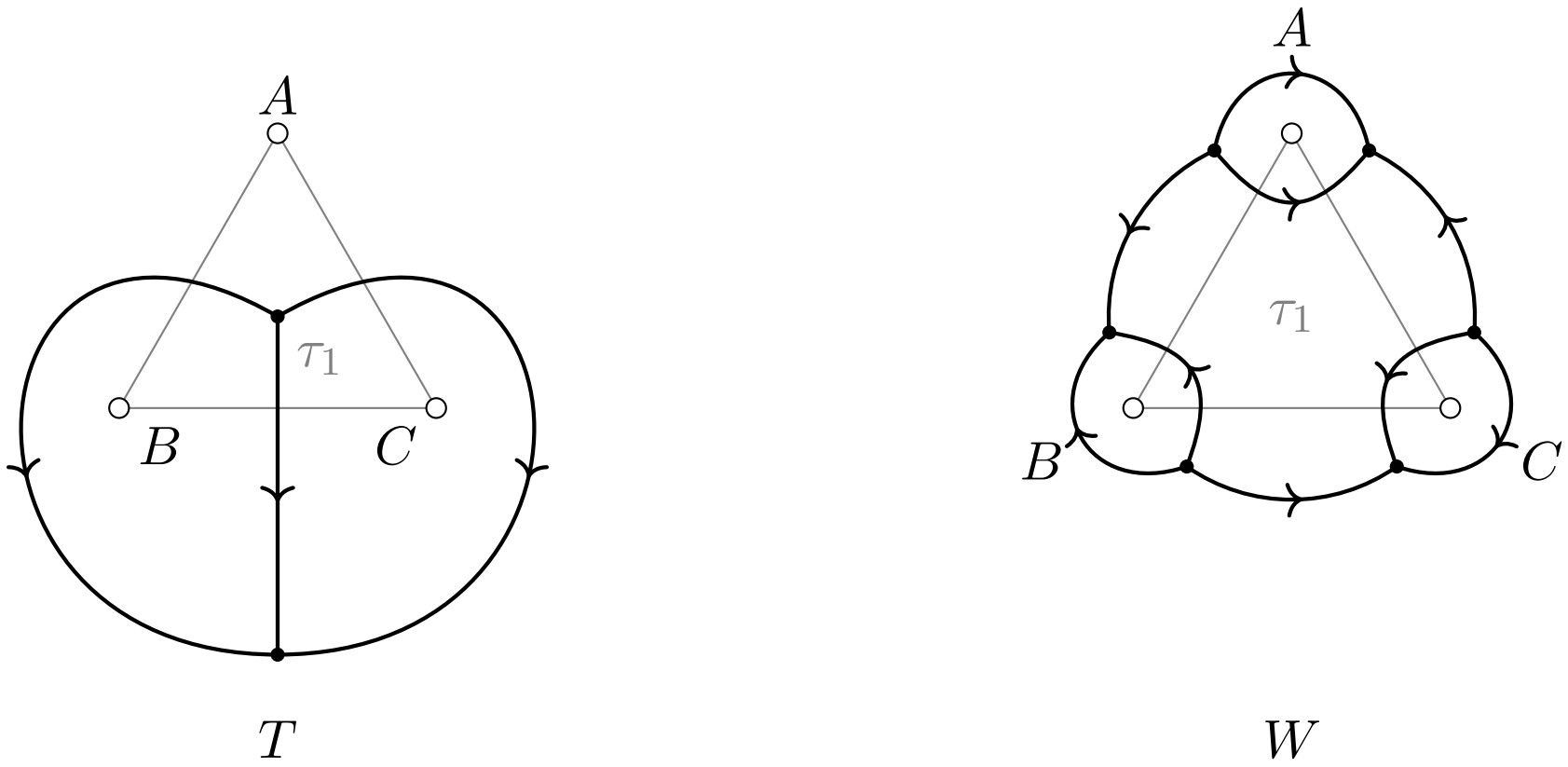
\begin{figure}[htpb]
\centering
\begin{tikzpicture}[scale=1.0, marr/.style={postaction={decorate}, decoration={markings, mark=at position 0.55 with {\arrow{>}}}}]
\begin{scope}[xshift=-3.6cm]
\coordinate (A) at (90:1.3); \coordinate (B) at (210:1.3); \coordinate (C) at (330:1.3);
\draw[gray] (A) -- (B) -- (C) -- cycle;
\draw[thick, marr] (0,0) -- (0,-2.4);
\draw[thick, marr] (0,0) .. controls (150:2.6) and (-2.6,-2.4) .. (0,-2.4);
\draw[thick, marr] (0,0) .. controls (30:2.6) and (2.6,-2.4) .. (0,-2.4);
\fill (0,0) circle (0.05) (0,-2.4) circle (0.05);
\draw[fill=white] (A) circle (0.07) (B) circle (0.07) (C) circle (0.07);
\node[above] at (A) {$A$}; \node[below right] at (B) {$B$}; \node[below left] at (C) {$C$};
\node[gray] at (0.3,-0.3) {$\tau_1$};
\node at (0,-3.0) {$T$};
\end{scope}
\begin{scope}[xshift=3.6cm]
\coordinate (A) at (90:1.3); \coordinate (B) at (210:1.3); \coordinate (C) at (330:1.3);
\draw[gray] (A) -- (B) -- (C) -- cycle;
\foreach \t in {90,210,330} {
  \draw[thick, marr] (\t+25:1.3) arc (\t+25:\t+95:1.3);
  \draw[thick, marr] (\t+25:1.3) .. controls (\t+12:0.7) and (\t-12:0.7) .. (\t-25:1.3);
  \draw[thick, marr] (\t+25:1.3) .. controls (\t+12:1.95) and (\t-12:1.95) .. (\t-25:1.3);
  \fill (\t+25:1.3) circle (0.05) (\t-25:1.3) circle (0.05);
}
\draw[fill=white] (A) circle (0.07) (B) circle (0.07) (C) circle (0.07);
\node at (90:2.05) {$A$}; \node at (210:2.05) {$B$}; \node at (330:2.05) {$C$};
\node[gray] at (0,0) {$\tau_1$};
\node at (0,-3.0) {$W$};
\end{scope}
\end{tikzpicture}
\caption{The $3$-web diagrams $T$ and $W$ on $S_{0,3}$, drawn in the plane; the sphere is the plane together with the point at infinity, which lies in the face $\tau_2$. The edges of $\Delta$ are gray.}
\label{fig-SL3S03}
\end{figure}

The surface $S_{0,3}$ has a unique ideal triangulation $\Delta$ with three ideal vertices. It has three edges, connecting the three pairs of punctures, and two faces $\tau_1, \tau_2$. We assume that $A, B, C$ are in the counterclockwise order on the boundary of $\tau_1$, see Figure \ref{fig-SL3S03}. For two different punctures $x,y$ let $xy \in \vD$ be the edge connecting $x$ and $y$, with the orientation from $x$ to $y$. Thus $\tau_1$ is on the left of $AB, BC, CA$. We identify $\BZ^V$ with $\BZ^8$ using the order
\[ V= ( AB, \ AC, \ BA, \ BC, \ CA, \ CB, \ \tau_1, \ \tau_2).\]
The Hilbert basis of $\Lambda$ has $s=10$ elements. The corresponding elements of $B(\Sigma)$ are the following $3$-web diagrams.
\begin{itemize}
\item $a_+, b_+, c_+$: the loops around $A, B, C$ respectively, with the counterclockwise orientation, i.e. the puncture is on the left of the loop; and $a_-, b_-, c_-$: the same loops with the clockwise orientation.
\item $T$: the $3$-web diagram with one source, lying in $\tau_1$, one sink, lying in $\tau_2$, and three edges, each intersecting exactly one edge of $\Delta$ at one point; and $T'$, which is $T$ with the reverse orientation.
\item $W$: the $3$-web diagram with six vertices, consisting of three bigons, each surrounding one puncture, and three edges, going from the bigon surrounding $A$ to the bigon surrounding $B$, from the bigon surrounding $B$ to the bigon surrounding $C$, and from the bigon surrounding $C$ to the bigon surrounding $A$; and $W'$, which is $W$ with the reverse orientation.
\end{itemize}
See Figure \ref{fig-SL3S03}. Their coordinates and degrees are given in Table \ref{tab-SL3S03}.

\begin{table}[htpb]
\centering
\begin{tabular}{c|c|c}
$\al$ & $\varkappa(\al)$ & $L_1(\varkappa(\al))$ \\ \hline
$a_+$ & $(1,1,2,0,2,0,2,2)$ & $10$ \\
$b_+$ & $(2,0,1,1,0,2,2,2)$ & $10$ \\
$c_+$ & $(0,2,0,2,1,1,2,2)$ & $10$ \\
$a_-$ & $(2,2,1,0,1,0,1,1)$ & $8$ \\
$b_-$ & $(1,0,2,2,0,1,1,1)$ & $8$ \\
$c_-$ & $(0,1,0,1,2,2,1,1)$ & $8$ \\
$T$ & $(2,1,1,2,2,1,3,3)$ & $15$ \\
$T'$ & $(1,2,2,1,1,2,3,3)$ & $15$ \\
$W$ & $(3,3,3,3,3,3,6,3)$ & $27$ \\
$W'$ & $(3,3,3,3,3,3,3,6)$ & $27$
\end{tabular}
\caption{The Hilbert basis of $\Lambda(S_{0,3}, \Delta)$.}
\label{tab-SL3S03}
\end{table}

We enumerate the Hilbert basis $\bbe_1, \dots, \bbe_{10}$ in the order of Table \ref{tab-SL3S03}. Let $P_{ij} = \la \bbe_i, \bbe_j \ra_Q$. The only non-zero values of $P_{ij}$ are
\[ P_{7,9} = P_{8,10} = -18, \quad P_{7,10} = P_{8,9} = 18,\]
and their negatives $P_{ji}$. A minimal generating set of kernel pairs has $t=2$ elements, which come from the identities
\be
\bbe_7 + \bbe_8 = \bbe_1 + \bbe_2 + \bbe_3, \qquad \bbe_9 + \bbe_{10} = \bbe_4 + \bbe_5 + \bbe_6 + \bbe_7 + \bbe_8.
\label{e-S03ker}
\ee
Hence the presentation of Theorem \ref{t-pres} has $10$ generators and $\binom{10}{2} + 2 = 47$ relations. Among the $45$ pair relations, there are $39$ involving at least one of the six loops. Since each of the loops can be isotoped off any $3$-web diagram, the loops are central, and these $39$ relations are
\be
x y = yx \quad \text{for} \ x \in \{a_\pm, b_\pm, c_\pm\}, \ y \in \{a_\pm, b_\pm, c_\pm, T, T', W, W'\}.
\label{e-S03central}
\ee
The remaining $6$ pair relations and the $2$ lattice relations are given below.

\subsubsection{The skein relations} Recall that the algebra $\Sp$ is defined by the relations \eqref{e-FS1}--\eqref{e-FS3} of Subsection \ref{ss-defSL3}. We call the crossing on the left hand side of the first relation of \eqref{e-FS3} {\em positive}, and the one of the second relation {\em negative}; thus a crossing is positive if the lower strand goes from the right to the left of the upper strand. With these relations the leading terms of all the relations below agree with those predicted by Theorem \ref{t-C-SL3}.

\subsubsection{The relations} Let $[2] = q + q^{-1}$ and $[3] = q^2 + 1 + q^{-2}$. We use the following elements of the commutative polynomial ring $\BZ[a_\pm, b_\pm, c_\pm]$:
\begin{align*}
\Pi_\pm &= a_\pm b_\pm c_\pm, \qquad \Theta = a_+ a_- + b_+ b_- + c_+ c_-, \qquad E = a_+a_-b_+b_- + a_+a_-c_+c_- + b_+b_-c_+c_-,\\
X &= a_+ c_- + a_- b_+ + b_- c_+, \qquad Y = a_+ b_- + a_- c_+ + b_+ c_-,\\
U &= a_+a_-b_+c_- + a_+b_-c_+c_- + a_-b_+b_-c_+ + a_+^2 c_+ + b_+^2 a_+ + c_+^2 b_+ + a_-^2 b_- + b_-^2 c_- + c_-^2 a_-,\\
U' &= a_+a_-b_-c_+ + a_-b_+c_+c_- + a_+b_+b_-c_- + a_-^2 c_- + b_-^2 a_- + c_-^2 b_- + a_+^2 b_+ + b_+^2 c_+ + c_+^2 a_+,\\
N &= a_+^2b_+^2c_- + a_+^2b_-c_+^2 + a_-b_+^2c_+^2 + a_+b_-^2c_-^2 + a_-^2b_+c_-^2 + a_-^2b_-^2c_+,\\
K &= a_+^3 + a_-^3 + b_+^3 + b_-^3 + c_+^3 + c_-^3.
\end{align*}
Note that $U'$ is obtained from $U$ by exchanging $a_+ \leftrightarrow a_-$, $b_+ \leftrightarrow b_-$, $c_+ \leftrightarrow c_-$. The six relations of type \eqref{eRel1} not listed in \eqref{e-S03central} are
\begin{align}
T T' - T' T &= -(q-q^{-1}) (W - W'), \label{e-S03r1}\\
T W - q^{-2}\, W T &= (q^2 - q^{-4}) \left( T'^2 - [2]\, T - Y\right) + (q- q^{-3})\, X T' + (1- q^{-2})\, U, \label{e-S03r2}\\
T W' - q^{2}\, W' T &= -(q^4 - q^{-2}) \left( T'^2 - [2]\, T - Y\right) - (q^3- q^{-1})\, X T' - (q^2-1)\, U, \label{e-S03r3}\\
T' W - q^{2}\, W T' &= -(q^4 - q^{-2}) \left( T^2 - [2]\, T' - X\right) - (q^3- q^{-1})\, Y T - (q^2-1)\, U', \label{e-S03r4}\\
T' W' - q^{-2}\, W' T' &= (q^2 - q^{-4}) \left( T^2 - [2]\, T' - X\right) + (q- q^{-3})\, Y T + (1- q^{-2})\, U', \label{e-S03r5}\\
W W' - W' W &= (q^3 - q^{-3}) (T^3 - T'^3) + (q^2 - q^{-2}) (Y T^2 - X T'^2) \notag\\
& \quad + (q - q^{-1}) (U' T - U T') - (q^3 - q^{-3}) (X T - Y T'). \label{e-S03r6}
\end{align}
The two lattice relations, corresponding to \eqref{e-S03ker}, are
\begin{align}
T T' &= \Pi_+ + \Pi_- + \Theta + q^{-1}\, W + q\, W' + [3], \label{e-S03r7}\\
W W' &= q^3\, T^3 + q^{-3}\, T'^3 + q^2\, Y T^2 + q^{-2}\, X T'^2 + q\, U' T + q^{-1}\, U T' \notag\\
& \quad - (2 q^3 + q^{-3})\, X T - (q^3 + 2 q^{-3})\, Y T' \notag\\
& \quad - (q^5 + q^3 + q + q^{-1} + q^{-3} + q^{-5}) (W + W') + Z, \label{e-S03r8}
\end{align}
where
\begin{align*}
Z &= \Pi_+ \Pi_- + \Theta (\Pi_+ + \Pi_-) + N - (q^2 + q^{-2})\, X Y + 3 E + K \\
& \quad - (2 q^4 + q^2 - 3 + q^{-2} + 2 q^{-4}) (\Pi_+ + \Pi_-) \\
& \quad - (2 q^4 + q^2 + 3 + q^{-2} + 2 q^{-4})\, \Theta - (2 q^6 + q^4 + 2 q^2 - 1 + 2 q^{-2} + q^{-4} + 2 q^{-6}).
\end{align*}
Thus the $SL_3$-skein algebra of $S_{0,3}$ is the $R$-algebra generated by $a_\pm, b_\pm, c_\pm, T, T', W, W'$ subject to the relations \eqref{e-S03central} and \eqref{e-S03r1}--\eqref{e-S03r8}.

\brem (a) The relations are given in terms of the $3$-web diagrams $\al_i = \varkappa^{-1}(\bbe_i)= C(\bbe_i)$. The factors $q^{\mp 2}$ on the left hand sides of \eqref{e-S03r2}--\eqref{e-S03r5} are $\hq^{\, 2 P_{ij}}$, as $\hq^{\, 36}= q^2$.

(b) In \eqref{e-S03r7} the term of highest degree on the right hand side is $\Pi_+ = a_+ b_+ c_+$, of degree $30$, corresponding to the first identity of \eqref{e-S03ker}. In \eqref{e-S03r8} the degree of both sides is $54$, and the only term of degree $54$ on the right hand side is $\Pi_+ \Pi_-$. By \eqref{e-S03r7} the element $\Pi_+ \Pi_- - \Pi_- T T'$ is a polynomial of degree less than $54$ in the generators. Hence \eqref{e-S03r8} is equivalent, modulo \eqref{e-S03r7} and \eqref{e-S03central}, to a relation of the form \eqref{eRel2} corresponding to the second identity of \eqref{e-S03ker}.

(c) All the coefficients of the relations are in $\BZ[q^{\pm 1}]$.

(d) The rotation $A \to B \to C \to A$ of $S_{0,3}$ fixes $T, T', W, W'$ and permutes the loops cyclically; it preserves each of the relations. The reversing of the orientation of all the $3$-webs exchanges $T \leftrightarrow T'$, $W \leftrightarrow W'$, $a_+ \leftrightarrow a_-$, $b_+ \leftrightarrow b_-$, $c_+ \leftrightarrow c_-$; it exchanges \eqref{e-S03r2} with \eqref{e-S03r5}, \eqref{e-S03r3} with \eqref{e-S03r4}, preserves \eqref{e-S03r1} and \eqref{e-S03r6}, and maps \eqref{e-S03r7} and \eqref{e-S03r8} to relations which follow from \eqref{e-S03r1}, \eqref{e-S03r6}, \eqref{e-S03r7}, and \eqref{e-S03r8}.
\erem

\brem \label{r-S03check} The right hand sides of \eqref{e-S03r1}--\eqref{e-S03r8} were obtained by a computer calculation: each product on the left hand side was drawn as a diagram with crossings and was reduced to a linear combination of non-elliptic $3$-web diagrams using the relations \eqref{e-FS1}--\eqref{e-FS3}, and the result was then expressed as a polynomial in the generators. Each product was computed from two different diagrams, with different numbers of crossings, and the two results coincide. The relations have not been verified by hand. The fact that the above relations form a complete set of relations follows from Theorems \ref{t-pres} and \ref{t-C-SL3}.
\erem

\bibliographystyle{alpha}
\bibliography{refs}

@article{Le18,
  author  = {L{\^e}, Thang T. Q.},
  title   = {Triangular decomposition of skein algebras},
  journal = {Quantum Topol.},
  volume  = {9},
  year    = {2018},
  number  = {3},
  pages   = {591--632}
}

@article{LY22,
  author  = {L{\^e}, Thang T. Q. and Yu, Tao},
  title   = {Quantum traces and embeddings of stated skein algebras into quantum tori},
  journal = {Selecta Math. (N.S.)},
  volume  = {28},
  year    = {2022},
  number  = {4},
  pages   = {Paper No. 66}
}

@article{BP00,
  author  = {Bullock, Doug and Przytycki, J{\'o}zef H.},
  title   = {Multiplicative structure of {K}auffman bracket skein module quantizations},
  journal = {Proc. Amer. Math. Soc.},
  volume  = {128},
  year    = {2000},
  number  = {3},
  pages   = {923--931}
}

@misc{4ti2,
  author = {Stillman, Mike and Yu, Josephine and Petrovi{\'c}, Sonja},
  title  = {{FourTiTwo}: Interface to 4ti2. {V}ersion~1.0},
  year   = {2018},
  note   = {Available at \texttt{https://github.com/Macaulay2/M2/tree/stable/M2/Macaulay2/packages}}
}

@misc{Normaliz,
  author = {Bruns, W. and Ichim, B. and S{\"o}ger, C. and von der Ohe, U.},
  title  = {Normaliz. {A}lgorithms for rational cones and affine monoids},
  note   = {Available at \texttt{https://www.normaliz.uni-osnabrueck.de}}
}

@article{Przy91,
  author  = {Przytycki, J{\'o}zef H.},
  title   = {Skein modules of {$3$}-manifolds},
  journal = {Bull. Polish Acad. Sci. Math.},
  volume  = {39},
  year    = {1991},
  number  = {1-2},
  pages   = {91--100}
}

@article{PS00,
  author  = {Przytycki, J{\'o}zef H. and Sikora, Adam S.},
  title   = {On skein algebras and {${\rm Sl}_2({\bf C})$}-character varieties},
  journal = {Topology},
  volume  = {39},
  year    = {2000},
  number  = {1},
  pages   = {115--148}
}

@book{MR01,
  author    = {McConnell, J. C. and Robson, J. C.},
  title     = {Noncommutative {N}oetherian rings},
  series    = {Graduate Studies in Mathematics},
  volume    = {30},
  edition   = {Revised},
  publisher = {American Mathematical Society},
  address   = {Providence, RI},
  year      = {2001}
}

@article{BW11,
  author  = {Bonahon, Francis and Wong, Helen},
  title   = {Quantum traces for representations of surface groups in {$\mathrm{SL}_2(\mathbb{C})$}},
  journal = {Geom. Topol.},
  volume  = {15},
  year    = {2011},
  number  = {3},
  pages   = {1569--1615}
}

@article{Mul16,
  author  = {Muller, Greg},
  title   = {Skein and cluster algebras of marked surfaces},
  journal = {Quantum Topol.},
  volume  = {7},
  year    = {2016},
  number  = {3},
  pages   = {435--503}
}

@misc{Chen24,
  author = {Chen, Haimiao},
  title  = {Presentations of {K}auffman bracket skein algebras of planar surfaces},
  year   = {2024},
  note   = {Preprint, arXiv:2401.00898}
}

@article{CL26,
  author  = {Cooke, Juliet and Lacabanne, Abel},
  title   = {Higher rank {A}skey--{W}ilson algebras as skein algebras},
  journal = {Ann. Inst. Fourier (Grenoble)},
  volume  = {76},
  year    = {2026},
  number  = {3},
  pages   = {1055--1117}
}

@misc{Chen26,
  author = {Chen, Haimiao},
  title  = {Presentations of skein algebras of genus 2},
  year   = {2026},
  note   = {Preprint, arXiv:2609.05032}
}

@article{Chen25,
  author  = {Chen, Haimiao},
  title   = {Kauffman bracket skein algebra of the 4-holed disk},
  journal = {J. Pure Appl. Algebra},
  volume  = {229},
  year    = {2025},
  number  = {9},
  pages   = {Paper No. 108049}
}

@article{Kor23,
  author  = {Korinman, Julien},
  title   = {Finite presentations for stated skein algebras and lattice gauge field theory},
  journal = {Algebr. Geom. Topol.},
  volume  = {23},
  year    = {2023},
  number  = {3},
  pages   = {1249--1302}
}

@incollection{Kir97,
  author    = {Kirby, Rob},
  title     = {Problems in low-dimensional topology},
  booktitle = {Geometric topology ({A}thens, {GA}, 1993)},
  series    = {AMS/IP Stud. Adv. Math.},
  volume    = {2.2},
  pages     = {35--473},
  publisher = {Amer. Math. Soc., Providence, RI},
  year      = {1997}
}

@article{Przy99,
  author  = {Przytycki, J{\'o}zef H.},
  title   = {Fundamentals of {K}auffman bracket skein modules},
  journal = {Kobe J. Math.},
  volume  = {16},
  year    = {1999},
  number  = {1},
  pages   = {45--66}
}

@article{LS24,
  author  = {L{\^e}, Thang T. Q. and Sikora, Adam S.},
  title   = {Stated {${\rm SL}(n)$}-skein modules and algebras},
  journal = {J. Topol.},
  volume  = {17},
  year    = {2024},
  number  = {3},
  pages   = {Paper No. e12350}
}

@book{BG09,
  author    = {Bruns, W. and Gubeladze, J.},
  title     = {Polytopes, rings, and {$K$}-theory},
  series    = {Springer Monographs in Mathematics},
  publisher = {Springer},
  address   = {Dordrecht},
  year      = {2009}
}

@article{BKL,
  author  = {Bloomquist, Wade and Karuo, Hiroaki and L{\^e}, Thang T. Q.},
  title   = {Degenerations of skein algebras and quantum traces},
  journal = {Trans. Amer. Math. Soc.},
  volume  = {378},
  year    = {2025},
  number  = {9},
  pages   = {6049--6108}
}

@article{RY14,
  author  = {Roger, Julien and Yang, Tian},
  title   = {The skein algebra of arcs and links and the decorated {T}eichm{\"u}ller space},
  journal = {J. Differential Geom.},
  volume  = {96},
  year    = {2014},
  number  = {1},
  pages   = {95--140}
}

@misc{LY23,
  author = {L{\^e}, Thang T. Q. and Yu, Tao},
  title  = {Quantum traces for {$SL_n$}-skein algebras},
  year   = {2023},
  note   = {Preprint, arXiv:2303.08082}
}

@article{FS22,
  author  = {Frohman, Charles and Sikora, Adam S.},
  title   = {{$SU(3)$}-skein algebras and webs on surfaces},
  journal = {Math. Z.},
  volume  = {300},
  year    = {2022},
  number  = {1},
  pages   = {33--56}
}

@article{DS24,
  author  = {Douglas, Daniel C. and Sun, Zhe},
  title   = {Tropical {F}ock--{G}oncharov coordinates for {$\mathrm{SL}_3$}-webs on surfaces {I}: construction},
  journal = {Forum Math. Sigma},
  volume  = {12},
  year    = {2024},
  pages   = {Paper No. e5}
}

@misc{Kim20,
  author = {Kim, Hyun Kyu},
  title  = {{${\rm SL}_3$}-laminations as bases for {${\rm PGL}_3$} cluster varieties for surfaces},
  year   = {2020},
  note   = {Preprint, arXiv:2011.14765}
}

@article{Tur88,
  author  = {Turaev, V. G.},
  title   = {The {C}onway and {K}auffman modules of a solid torus},
  journal = {Zap. Nauchn. Sem. Leningrad. Otdel. Mat. Inst. Steklov. (LOMI)},
  volume  = {167},
  year    = {1988},
  pages   = {79--89},
  note    = {English translation: J. Soviet Math. 52 (1990), 2799--2805}
}

@book{Mat07,
  author    = {Matveev, Sergei},
  title     = {Algorithmic topology and classification of 3-manifolds},
  series    = {Algorithms and Computation in Mathematics},
  volume    = {9},
  edition   = {Second},
  publisher = {Springer},
  address   = {Berlin},
  year      = {2007}
}

@article{FST08,
  author  = {Fomin, Sergey and Shapiro, Michael and Thurston, Dylan},
  title   = {Cluster algebras and triangulated surfaces. {P}art {I}: {C}luster complexes},
  journal = {Acta Math.},
  volume  = {201},
  year    = {2008},
  number  = {1},
  pages   = {83--146}
}

@article{GSV05,
  author  = {Gekhtman, Michael and Shapiro, Michael and Vainshtein, Alek},
  title   = {Cluster algebras and {W}eil-{P}etersson forms},
  journal = {Duke Math. J.},
  volume  = {127},
  year    = {2005},
  number  = {2},
  pages   = {291--311}
}

@incollection{FG07,
  author    = {Fock, Vladimir V. and Goncharov, Alexander B.},
  title     = {Dual {T}eichm{\"u}ller and lamination spaces},
  booktitle = {Handbook of {T}eichm{\"u}ller theory. {V}ol. {I}},
  series    = {IRMA Lect. Math. Theor. Phys.},
  volume    = {11},
  pages     = {647--684},
  publisher = {Eur. Math. Soc., Z{\"u}rich},
  year      = {2007}
}

@article{FKL19,
  author  = {Frohman, Charles and Kania-Bartoszynska, Joanna and L{\^e}, Thang},
  title   = {Unicity for representations of the {K}auffman bracket skein algebra},
  journal = {Invent. Math.},
  volume  = {215},
  year    = {2019},
  number  = {2},
  pages   = {609--650}
}
\end{document}